\documentclass[preprint,11pt,authoryear]{elsarticle}
\usepackage[margin=2.5cm]{geometry}

\usepackage{lineno,hyperref}
\modulolinenumbers[5]

\usepackage{amssymb}
\usepackage{amsmath}
\usepackage{bm}

\usepackage{comment}
\usepackage{algorithm}
\usepackage{algpseudocode}
\usepackage{xcolor}
\usepackage{soul}
\sethlcolor{yellow}
\soulregister\cite7
\soulregister\citep7
\soulregister\citet7
\soulregister\ref7
\soulregister\eqref7
\usepackage{upgreek}
\newcommand{\vardelta}{\updelta}
\newif\ifrevhl
\revhltrue

\usepackage[breakable]{tcolorbox}
\ifrevhl
\newtcolorbox{revblock}[1][]{breakable, colback=yellow!35,
  colframe=yellow!35, boxrule=0pt, sharp corners, left=2pt, right=2pt,
  top=0pt, bottom=0pt, boxsep=0pt, before skip=4pt, after skip=4pt, #1}
\else

\fi
\usepackage{relsize}
\usepackage{multirow}
\usepackage{subcaption}
\usepackage{enumitem}
\usepackage{float}

\newcommand{\seff}{\ensuremath{\sigma_{\mathrm{eff}}}}
\newcommand{\drr}{\ensuremath{\Delta R / R_0}}
\newcommand{\Rtot}{\ensuremath{R_{\mathrm{tot}}}}
\newcommand{\Rmat}{\ensuremath{R_{\mathrm{mat}}}}
\newcommand{\Rgeo}{\ensuremath{R_{\mathrm{geo}}}}

\journal{Computer Methods in Applied Mechanics and Engineering}

\begin{document}

\begin{frontmatter}



\title{Identifying Void-Driven Conductivity Degradation via Differentiable Electro-Thermo-Mechanical Model Updating}


\author[ethz,inspire]{Rui Barreira\corref{cor1}}
\cortext[cor1]{Corresponding author}
\ead{rbarreira@ethz.ch}

\author[ethz,inspire]{Nils Koltzenburg}  

\author[dyconex]{Selcuk Mentese} 

\author[dyconex]{Robin Wieland} 

\author[dyconex]{Uwe Kramer} 

\author[dyconex]{Aathuran Rajeswaran} 

\author[inspire]{Bekim Berisha} 



\affiliation[ethz]{organization={Chair of Artificial Intelligence in Mechanics and Manufacturing, 
        Department of Mechanical and Process Engineering, ETH Zurich},
            country={Switzerland}}
            
            
\affiliation[inspire]{organization={Inspire AG},
            city={Zurich},
            country={Switzerland}}

\affiliation[dyconex]{organization={Dyconex AG},
            city={Zurich},
            country={Switzerland}}

\begin{abstract}
Micromechanical damage in ductile metals raises their electrical resistance, a signal measurable \textit{in situ} and without interrupting the loading during testing. Turning it into a quantitative statement about the material requires the constitutive link between damage and conduction, an effective-conductivity law, which is neither directly measurable nor universal across materials. This work presents a differentiable finite element model updating (FEMU) framework for the coupled electro-thermo-mechanical problem that identifies the effective conductivity as a function of the void volume fraction, and, when unknown, the initial porosity and the intact conductivity, from a global resistance history. The unknown law is parameterized by classical analytical forms or by neural networks, whose parameters are updated by backpropagating the resistance misfit through the coupled finite element solve. Since the observable is a single global scalar per load increment, we first address the question of identifiability: A closed-form sensitivity shows that the resistance informs the law only at porosities that carry Joule dissipation and that the relative resistance rise is insensitive to the intact conductivity, with the Cram\'er--Rao bound predicting the precision of a single identification.
Synthetic experiments on standard specimens establish that a known functional form is recovered with the predicted noise-proportional scatter, that an unknown form is identified only over the dissipation interval of the specimen, and that the initial porosity offsets with the remaining degrees of freedom during optimization. 
The framework is finally deployed onto printed circuit boards under thermal cycling, for which experimental data are available, where the identified laws are recovered fully within the experimental scatter.

\end{abstract}

\begin{graphicalabstract}
\includegraphics[width=\linewidth]{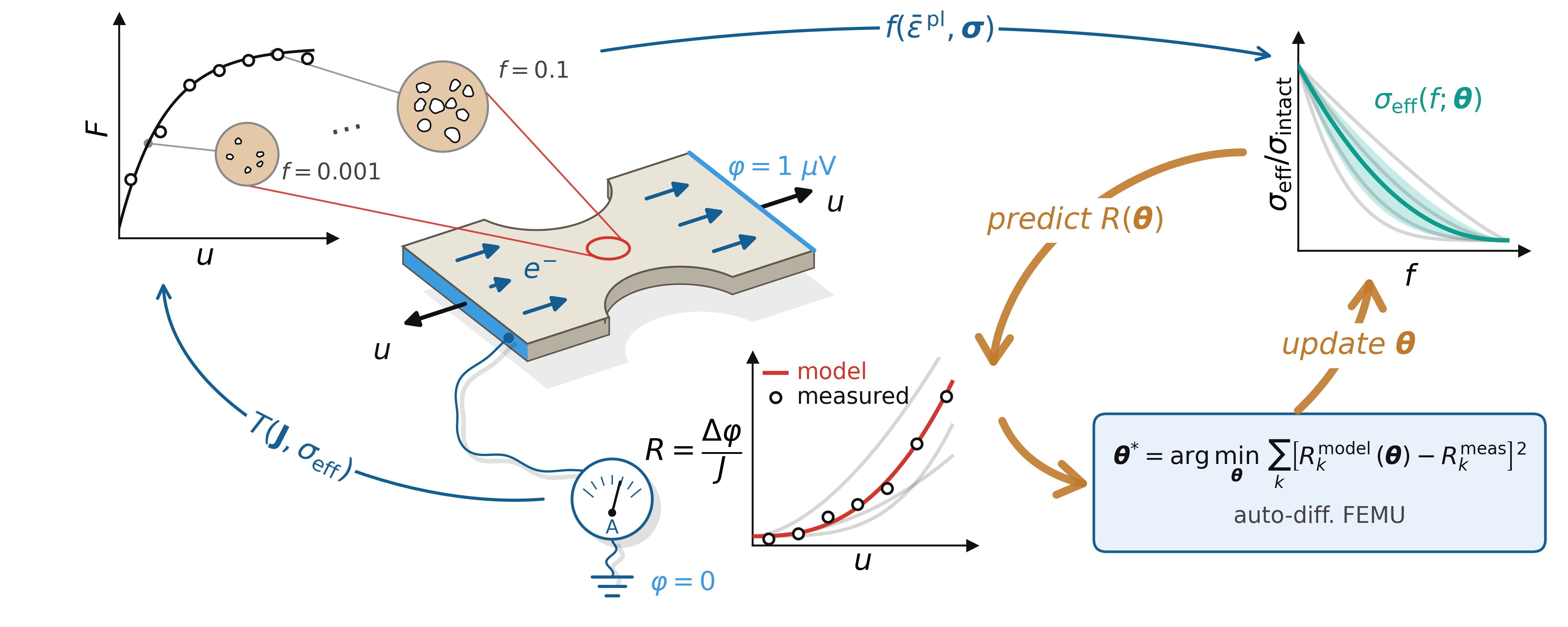}
\end{graphicalabstract}

\begin{highlights}
\item Differentiable FEMU infers local damage from global resistance.

\item Multiphysics coupled model links macro resistance to local void growth.

\item Discovery of analytical and NN-based effective conductivity laws.

\end{highlights}

\begin{keyword}


Finite Element Model Updating \sep Material discovery \sep Electro-thermomechanical behavior \sep Constitutive modelling \sep Void damage \sep Conductivity degradation
\end{keyword}

\end{frontmatter}

\section*{Nomenclature}
\label{sec:nomenclature}
\addcontentsline{toc}{section}{Nomenclature}

\noindent\textbf{Field and state variables}
\begin{tabbing}
\hspace{2.6cm}\= \kill
$\mathbf{u}$ \> displacement field \\
$\boldsymbol{\sigma}$ \> Cauchy stress; $\bm{s}$ its deviator \\
$\sigma_\mathrm{eq}$, $\sigma_h$ \> von Mises equivalent stress and
hydrostatic stress \\
$\sigma_y$, $\varepsilon_y$ \> flow stress of the matrix and its
equivalent plastic strain \\
$\boldsymbol{\varepsilon}$ \> total strain, split into
$\boldsymbol{\varepsilon}^{\mathrm{e}}$,
$\boldsymbol{\varepsilon}^{\mathrm{p}}$ and
$\boldsymbol{\varepsilon}^{\theta}$ \\
$\bar{\varepsilon}^{\,\mathrm{pl}}$ \> equivalent plastic strain \\
$\varepsilon$ \> elongation of the specimen \\
$f$ \> void volume fraction (porosity), $V_{\mathrm{v}}/V$ [-] \\
$f_{\min}$, $f_{\max}$ \> smallest and largest porosity a specimen
holds \\
$f_{99\%}$, $f_{90\%}$ \> porosity below which $99\%$ resp. $90\%$
of the volume stays \\
$f_{\mathrm{d}}^{-}$, $f_{\mathrm{d}}^{+}$ \> dissipation interval: $1$st and $99$th percentile of the porosity weighted by $p_{e,k}$ \\
$\bar{f}_0$ \> volume-weighted mean of a drawn initial porosity
field \\
$T$, $T_0$ \> temperature and reference temperature \\
$\varphi$, $\mathbf{J}$ \> electric potential and current density \\
\end{tabbing}

\noindent\textbf{Observable}
\begin{tabbing}
\hspace{2.6cm}\= \kill
$\Rtot$ \> resistance on the deformed configuration \\
$\Rmat$, $\Rgeo$ \> its material and geometric contributions \\
$R_0$ \> resistance of the undamaged specimen \\
$\drr$ \> normalized resistance drift \\
$\bar{R}$ \> mean of the noiseless resistance curve \\
$\Delta \varphi$, $I$ \> applied potential difference and terminal
current \\
$N$, $k$ \> number of recorded increments and their index \\
\end{tabbing}

\noindent\textbf{Conductivity law}
\begin{tabbing}
\hspace{2.6cm}\= \kill
$\seff(f)$ \> effective conductivity, the function identified \\
$\sigma_{\mathrm{intact}}$ \> conductivity of the
void-free copper \\
$m$ \> exponent of the power law
$\seff/\sigma_{\mathrm{intact}} = (1-f)^m$ \\
$a$, $b$ \> coefficients of the variable-exponent family
$(1-f)^{a+bf}$ \\
$f_{\mathrm{p}}$, $t$ \> percolation threshold and exponent of the
Bruggeman family \\
$\mathcal{N}$, $c$ \> network output and offset of the monotone
parameterization \\
$\boldsymbol{\theta}$ \> free parameters of the law \\
\end{tabbing}

\noindent\textbf{Porous plasticity}
\begin{tabbing}
\hspace{2.6cm}\= \kill
$f_0$ \> initial porosity; $f_0^{\mathrm{eff}}$ its effective
value for a heterogeneous coupon \\
$q_1$, $q_2$, $q_3$ \> GTN yield-surface coefficients \\
$f_c$, $f_F$ \> porosity at coalescence and at failure \\
$f_N$, $\varepsilon_N$, $s_N$ \> nucleation intensity, mean strain
and spread \\
$c_1$, $c_2$, $n_1$, $n_2$ \> Hockett--Sherby hardening
coefficients \\
\end{tabbing}

\noindent\textbf{Identification and error measures}
\begin{tabbing}
\hspace{2.6cm}\= \kill
$\Tilde{(\cdot)}$ \> identified value of a quantity, against its
generating truth \\
$J$ \> least-squares objective of the identification \\
$\mathbf{K}$, $\hat{\mathbf{K}}_e$ \> conductance matrix and its element contribution at unit conductivity \\
$\mathbf{N}$, $\boldsymbol{\phi}$, $\boldsymbol{\phi}_e$ \> element shape functions, nodal potentials, and those of element $e$ \\
$P$, $p_{e,k}$ \> Joule power, Eq. \eqref{eq:joule_power}, and share released in element $e$ \\
$g$ \> scaled gradient used by the convergence test \\
$s$ \> relative noise level; the noise has standard deviation
$s\,\bar{R}$ \\
$NRMSE$ \> curve misfit, Eq. \eqref{eq:femu_objective} \\
$d_{\seff}$ \> largest relative deviation of the identified law
from the truth, Eq. \eqref{eq:law_deviation} \\
$d_{\mathrm{tr}}$ \> transfer error on a held-out specimen,
Eq. \eqref{eq:transfer_error} \\
$\delta_m$ \> linearized standard deviation of the recovered
exponent \\
$\Delta\sigma_{\mathrm{rel}} $ \> relative range of the law sampled by a specimen,
Table \ref{tab:probed_range} \\
$\eta_0$, $\eta_{\mathrm{end}}$ \> first and last learning rate of
the schedule \\
\end{tabbing}

\clearpage
\section{Introduction}

Ductile metals are known to accumulate micromechanical damage over their service lifetime. Identifying the presence of damage is still a challenge to this day, with one sign being an increase in the metal's electrical resistance. As a damage measure, the resistance is attractive because of how it is obtained: at the terminals, \textit{in situ}, without interrupting the loading, and integrating the state of the entire conducting volume. Turning this signal into a quantitative statement about the material, however, requires the constitutive link between damage and conduction, an effective-conductivity law, which is neither directly measurable nor universal. This work, thus, asks whether that law can be identified from a measurable resistance history alone and, more importantly, what a single scalar history can and cannot determine about it. To answer this, a differentiable model-updating framework built on a coupled electro-thermo-mechanical forward model is developed, verified on synthetic data, and applied to a 
reliability test for which experimental data are available.

The use of electrical resistance as a fatigue and damage indicator is well established in the literature, e.g., \cite{NobileSaponaro2021} use resistance-change measurements to track crack initiation and the progression of fatigue damage in metallic specimens in real time, without interrupting the test. 
Herein, the conductivity degradation is attributed to the void volume fraction alone: other contributions to resistivity change -- dislocation density, grain-boundary evolution, microcracking -- are not considered explicitly \citep{VanDerVoort1971, Lu2004, Tian2014, Cho2021}. The attribution is defensible for materials whose ductile damage is void dominated, e.g., cast or chemically deposited metals. 
For the class of materials we focus on, plastic-strain accumulation drives void growth, e.g., through the Rice--Tracey--Huang void-growth model \citep{RiceTracey1969, Huang1991}, and the conductivity is tied to the porosity through a 
closed-form law.

Such closed-form porosity-to-conductivity relations are the classical modeling device for porous and damaged metals -- the Voigt and Reuss bounds, the tighter Hashin--Shtrikman bounds \citep{HashinShtrikman1962}, Maxwell--Garnett and Bruggeman effective-medium forms, and the power-law and percolation resistivity models compiled for sintered metallic compacts \citep{Montes2008, MontesTernero2025}, alongside early porosity--resistivity measurements and fits for porous metals \citep{KohFortini1971, Uray1984}. Their common feature is a fixed functional shape with one or two material-specific parameters. In saturated porous rocks, for instance, the conductivity--porosity relation is described by Archie's power law, whose exponent varies from formation to formation and admits no universal value \citep{Archie1942, cai2017electrical}; whereas for porous metals, structure-dependent correction factors are required and each proposed relation holds only over a limited porosity range \citep{liu1999relationship}.

An alternative to prescribing the functional form is to learn it from data. Learning constitutive descriptions directly from the measured response of a structure dates back to the neural-network material models of \cite{ghaboussi1991knowledge, ghaboussi1998autoprogressive}, and has since matured into a broad data-driven paradigm for material modeling \citep{fuhg2024review, dornheim2024neural}. A recurring difficulty is that the constitutive quantity of interest is rarely measured directly; the accessible data are usually integral responses of a boundary-value problem. This led to finite element model updating (FEMU) techniques, wherein the unknown law is embedded in a forward model, the predicted observable is compared with the measurement, and the law parameters are updated to minimize the discrepancy \citep{Avril2008}. The resulting objectives are typically non-convex, and a long-standing line handles them with gradient-free search \citep{Zohdi2022genetic, Zohdi2003genetic}. Several approaches exist, with, e.g., the EUCLID family addressing hyperelasticity by identifying a neural-network strain-energy function from full-field displacements and global reaction forces alone, without stress labels, using the balance of linear momentum as the supervisory constraint \citep{Thakolkaran2022}. It was later extended to sparse constitutive discovery with convex networks \citep{Alheit2026}. A complementary line embeds the trainable constitutive model inside the finite element solver itself and differentiates through the discretized physics: ADE-FEMU trains a constitutive neural network end-to-end through a differentiable finite element solve, obtaining both the Newton tangent stiffness and the loss gradients by automatic differentiation \citep{Knipper2026}, a capability enabled by differentiable solvers such as JAX-FEM \citep{Xue2023} and its extension to the inverse identification of finite-strain anisotropic plasticity \citep{Sharma2026}. Related constructions embed neural networks in the element residual to accelerate continuum-damage solvers (I-FENN) \citep{Pantidis2023}.

Full-field methods -- the virtual fields method and the EUCLID family -- exploit interior kinematic measurements, enforcing the balance of linear momentum on measured displacement fields, thereby identifying constitutive laws without actually solving a boundary-value problem \citep{Thakolkaran2022, ferreira2025automatically}. In this work, however, no interior field is measurable, only a single global scalar per increment, the electrical resistance of the complete specimen. Equilibrium-based identification is therefore inapplicable.

Overall these developments share two features relevant here, namely the learned law is identified from indirect measurements, and the identification is made tractable by differentiating through the governing equations. 
Constitutive learning for coupled physics, e.g., physics-augmented neural networks in finite-strain thermo-electro-mechanics \citep{Ortigosa2025} and convex networks for thermoelasticity \citep{Holthusen2026}, calibrates energy and dissipation potentials on material-point data and does not address conduction. To the authors' knowledge, no prior work learns an electrical constitutive law, an effective-conductivity-versus-damage relation, by differentiating through an electrical finite element solve, nor uses a measured resistance-degradation curve as the training signal. Models of resistance increase, conversely, continue to rely on fixed analytical conductivity laws \citep{KohFortini1971, Fellner2016, Barreira2026}.

\begin{figure}[H]
  \centering
  \includegraphics[width=\linewidth]{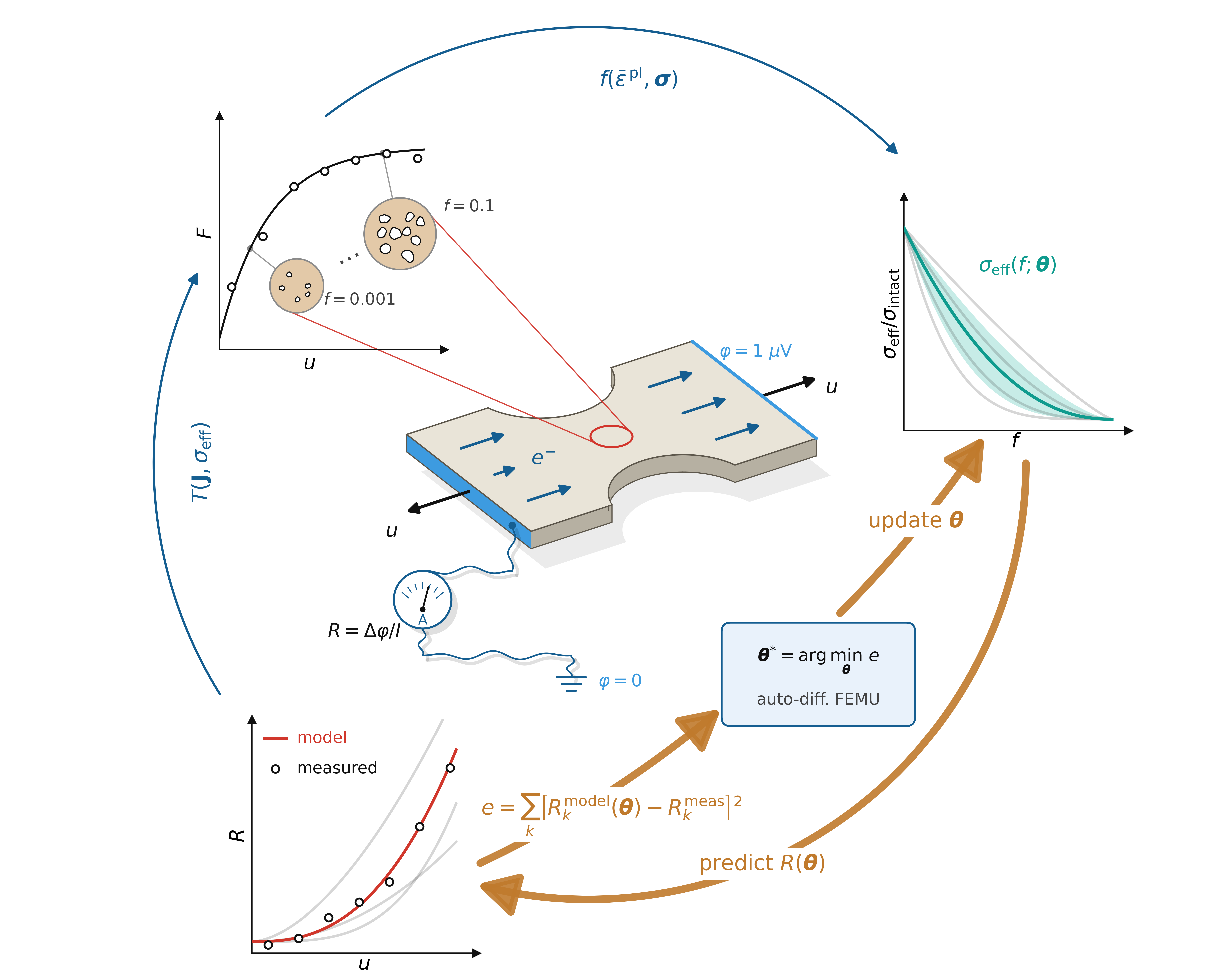}
  \caption{The identification in one picture. A notched coupon is loaded in tension between its two end faces, which carry a difference in electric potential, and both observables are recorded against the same end displacement: the force, and the resistance obtained from the current the imposed potential difference drives. The conductivity--damage law $\seff(f; \boldsymbol{\theta})$ is identified by minimizing the misfit between the predicted and the measured resistance, with sensitivities taken through the coupled solve by automatic differentiation. Grey curves show iterations before convergence.}
  \label{fig:method_overview}
\end{figure}

In this work, we develop a differentiable FEMU framework for the general coupled electro-thermo-mechanical problem (Figure \ref{fig:method_overview}), and use it to identify the effective-conductivity evolution $\seff(f)$, and, when unknown, the initial porosity and the intact conductivity of a metallic conductor, directly from global resistance data. The unknowns are updated by predicting the resistance history from the void field of the coupled forward model and backpropagating the mismatch with the measured curve through a differentiable coupled finite element solve. The framework places no restriction on the sensing regime, viz. at high current, the electrical problem feeds back into the thermal and mechanical fields through Joule heating, while, at low voltage, the coupling reduces to one-way. The only observable is the electrical resistance, a global, homogenized, integral functional of the local conductivity, thereby restricting what can be recovered from a single experiment. Hence, this work tackles the central question of identifiability, including against noise and specimen geometry, showing that both analytical and neural network-based constitutive models for the void-driven conductivity degradation can be retrieved from a scalar resistance history, which we probe with synthetic data on a canonical specimen and later on real experimental measurements. The sensitivity of the macroscopic scalar resistance to the constitutive behavior is also analysed.

Concretely, this work contributes the following:
\begin{enumerate}[label=(\roman*), leftmargin=2.2em]
  \item a differentiable FEMU framework that identifies effective-conductivity laws, analytical or neural network-based, from a scalar resistance history, with adjoint sensitivities through the coupled electro-thermo-mechanical solve;
  \item a closed-form sensitivity of the resistance to the conductivity law and identifiability bounds;
  \item a synthetic verification of these predictions on standard specimens, covering known and unknown functional forms, measurement noise, varying magnitudes and initial porosities, and transfer across geometries;
  \item an application to printed circuit boards under thermal cycling, for which measured resistance histories are available.
\end{enumerate}

The manuscript is organized as follows. Section \ref{sec:forward_model} introduces the constitutive models for the mechanical, thermal, and electrical behavior alongside the respective governing equations and their coupling as void-growth-driven conductivity degradation. Subsequently, Section \ref{sec:inverse_problem} poses the identification as a finite element model updating problem for a constitutive function, describing the parametric models involved, the error metrics, and the solution algorithms. Section \ref{sec:identifiability} then analyzes what a scalar resistance history can determine about the law before any fit is attempted. This is followed by Section \ref{sec:synthetic_verification}, which validates the developed framework with synthetic data over several complementary experiments. In Section \ref{sec:application}, the framework is applied to the prediction of the resistance increase of printed circuit boards, for which actual industrial experimental data are available. Finally, Section \ref{sec:conclusion} draws conclusions and limitations of this work, and identifies relevant future work.

\clearpage
\section{Coupled electro-thermo-mechanical forward model}
\label{sec:forward_model}

\begin{figure}[H]
  \centering
  \begin{subfigure}[t]{0.32\linewidth}
    \includegraphics[width=\linewidth]{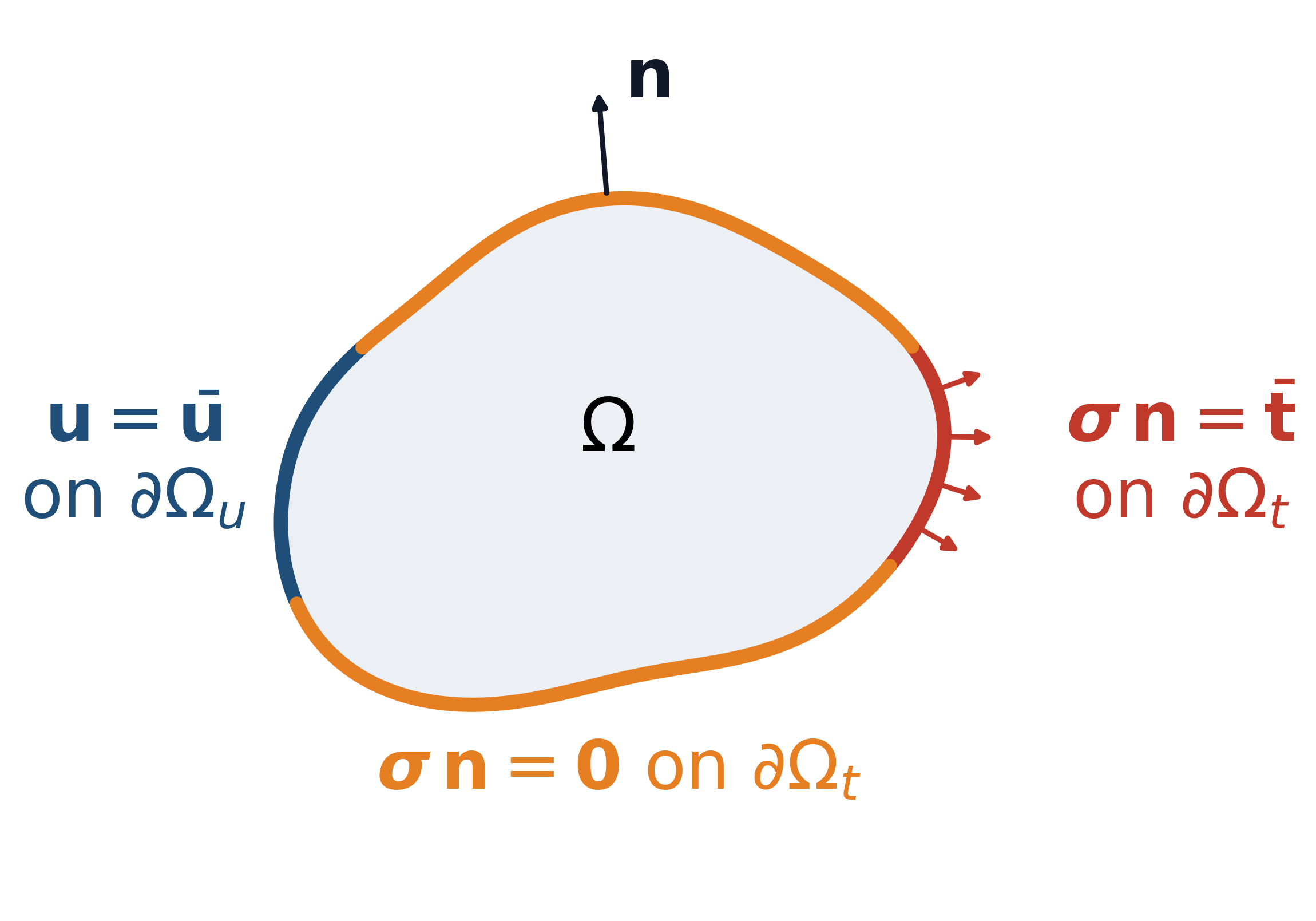}
    \caption{}
    \label{fig:domain_mechanical}
  \end{subfigure}
  \hfill
  \begin{subfigure}[t]{0.32\linewidth}
    \includegraphics[width=\linewidth]{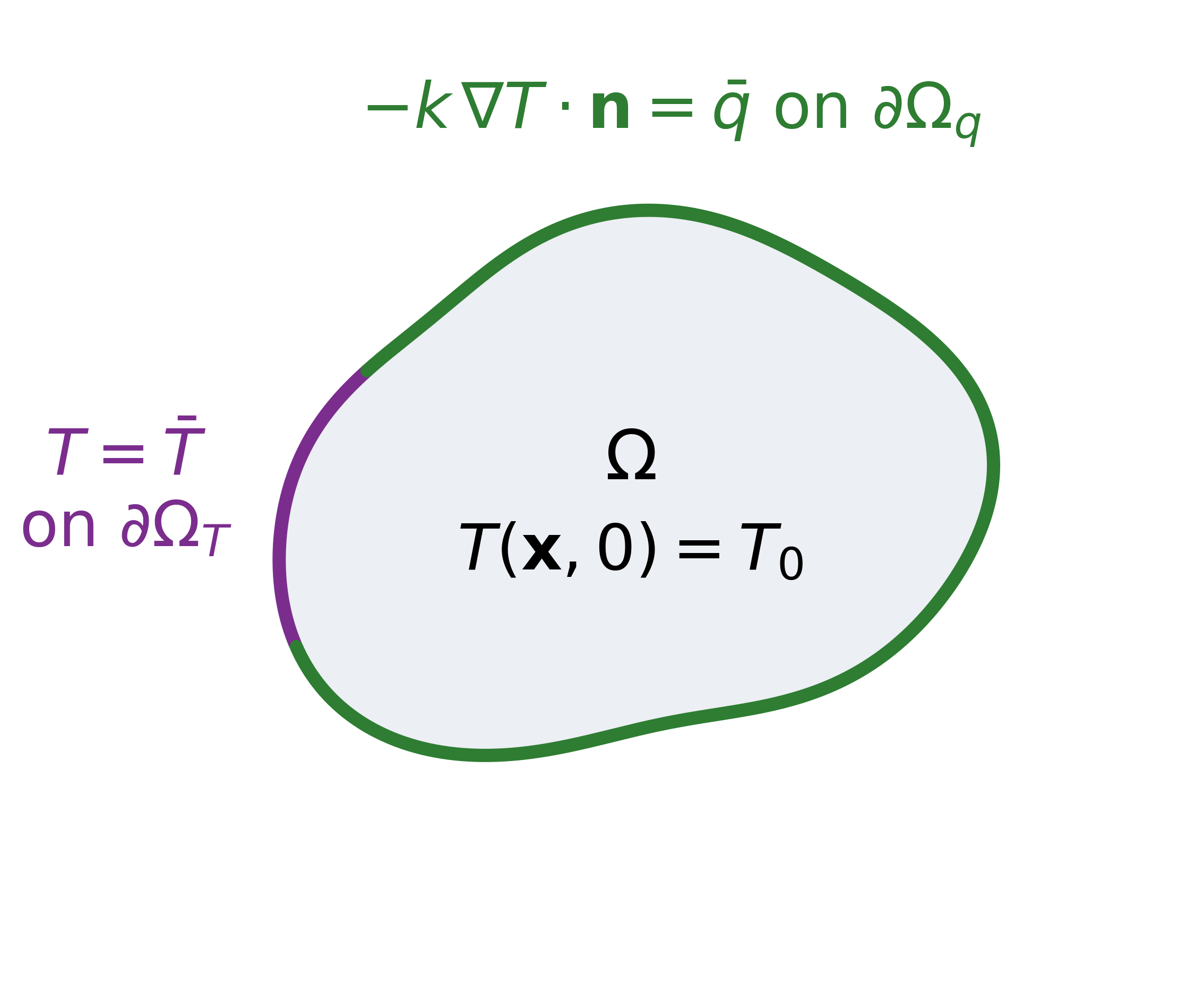}
    \caption{}
    \label{fig:domain_thermal}
  \end{subfigure}
  \hfill
  \begin{subfigure}[t]{0.32\linewidth}
    \includegraphics[width=\linewidth]{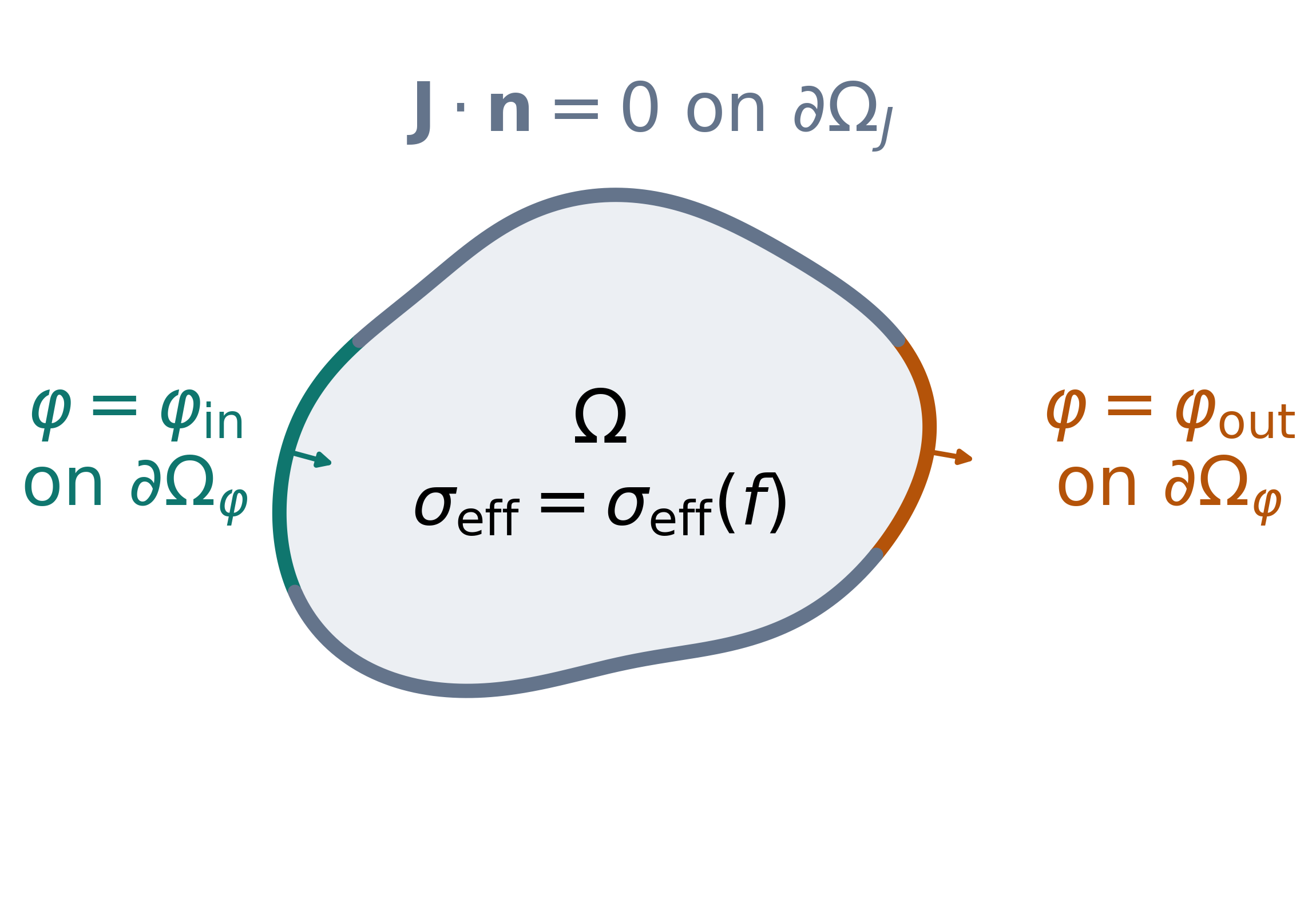}
    \caption{}
    \label{fig:domain_electrical}
  \end{subfigure}
  \caption{The three field problems on the conductor domain $\Omega$: (a) mechanical problem, (b) thermal problem, and (c) electrical problem.}
  \label{fig:domain_sketches}
\end{figure}

The governing equations couple three field problems posed on the conductor domain $\Omega \subset \mathbb{R}^3$ (Figure \ref{fig:domain_sketches}), namely quasi-static mechanical equilibrium, transient heat conduction, and steady-state electrical conduction. 

\subsection{Mechanical problem}
\label{sec:mechanical}

Mechanical equilibrium is enforced quasi-statically, neglecting body forces and inertia. The balance of linear momentum reads
\begin{equation}
\nabla \cdot \boldsymbol{\sigma} = \mathbf{0} \quad \text{in } \Omega ,
\end{equation}
where $\boldsymbol{\sigma}$ is the Cauchy stress, subject to imposed displacements $\mathbf{u} = \Bar{\mathbf{u}}$ on the boundary part $\partial\Omega_u$ and to tractions $\boldsymbol{\sigma}\,\mathbf{n} = \Bar{\mathbf{t}}$, with $\mathbf{n}$ the outward unit normal, on the complementary part $\partial\Omega_{\mathrm{t}}$ (Figure \ref{fig:domain_mechanical}). A finite-strain formulation is employed to account for geometrically nonlinearities, such that equilibrium is prescribed on the deformed configuration, and the deformation gradient is carried across increments.

The strain increment over $[t_n,\, t_{n+1}]$ is evaluated corotationally. Thus, the relative deformation gradient of the increment is split into an incremental rotation, $\Delta\mathbf{R}$, and an incremental stretch, $\Delta\mathbf{U}$
\begin{equation}
\Delta\mathbf{F} = \mathbf{F}_{n+1}\,\mathbf{F}_{n}^{-1}
= \Delta\mathbf{R}\,\Delta\mathbf{U} ,
\qquad
\Delta\boldsymbol{\varepsilon} = \ln \Delta\mathbf{U} ,
\qquad
\boldsymbol{\sigma}_{n} \leftarrow
\Delta\mathbf{R}\,\boldsymbol{\sigma}_{n}\,
\Delta\mathbf{R}^{\top} ,
\label{eq:corotational}
\end{equation}
the stored stress being carried into the current deformed configuration by $\Delta\mathbf{R}$, so that the update is objective. 
Additionally, the strain increment decomposes additively into elastic, plastic, and thermal parts
\begin{equation}
\Delta\boldsymbol{\varepsilon}
= \Delta\boldsymbol{\varepsilon}^{\mathrm{e}}
+ \Delta\boldsymbol{\varepsilon}^{\mathrm{p}}
+ \Delta\boldsymbol{\varepsilon}^{\mathrm{\theta}} ,
\qquad
\Delta\boldsymbol{\varepsilon}^{\mathrm{\theta}}
= \alpha\,\Delta T ,
\end{equation}
where $\alpha$ is the thermal-expansion coefficient and $T$ the temperature, and the elastic part is related to the stress by linear isotropic elasticity, $\Delta\boldsymbol{\sigma} = \mathbb{C}(E, \nu) : \Delta\boldsymbol{\varepsilon}^{\mathrm{e}}$. The mechanical problem is closed by an elastoplastic constitutive model, defined by a yield function, hardening law, and a dissipation potential/flow rule. The framework is general and accepts any such formulation; throughout this work, a porous-plasticity model, detailed next, is employed. Table \ref{tab:mechanical_problem} summarizes the problem.

\begin{table}[H]
  \centering
  \caption{The mechanical problem: solved field, boundary data, and inputs from the other fields.}
  \label{tab:mechanical_problem}
  \begin{tabular}{p{0.28\linewidth}p{0.26\linewidth}p{0.34\linewidth}}
    \hline
    \textbf{Fields} & \textbf{Boundary data} & \textbf{External inputs} \\
    \hline
    Displacement $\mathbf{u}$ & $\mathbf{u} = \Bar{\mathbf{u}}$ on $\partial\Omega_u$ & Temperature $T$ with $\Delta\boldsymbol{\varepsilon}^{\mathrm{\theta}} = \boldsymbol{\alpha}\,\Delta T$ \\
    State variables: $\boldsymbol{\sigma}$, $\boldsymbol{\varepsilon}^{\mathrm{p}}$, $f$ & 
    $\boldsymbol{\sigma}\,\mathbf{n} = \Bar{\mathbf{t}}$ on $\partial\Omega_{\mathrm{t}}$ \\
    \hline
  \end{tabular}
\end{table}

\label{sec:gtn}

Throughout, the porosity, or void volume fraction, is a dimensionless local field, $f(\mathbf{x}, t) = V_{\mathrm{v}}/V \in [0, 1)$, denoting the volume of voids $V_{\mathrm{v}}$ per unit current volume $V$ of a material point. The identification framework places no restriction on the model that governs it: any evolution law returning $f(\mathbf{x}, t)$ along the loading history can drive the conductivity decay, irrespective of whether the void growth softens the mechanical response -- coupled formulation -- or is merely another field derived from the mechanical response with no influence on the response to the next loading increment -- decoupled formulation. An example of the latter is the Rice--Tracey--Huang  \citep{RiceTracey1969, Huang1991} void growth model employed in \cite{Barreira2026}, which grows the porosity as a post-processed function of the plastic strain with no feedback on the yield surface. Herein, however, we adopt the coupled formulation, specifically the Gurson--Tvergaard--Needleman (GTN) porous-plasticity model \citep{Gurson1977, TvergaardNeedleman1984}, the most widely used member of the continuum ductile-damage family \citep{Besson2010}, where the porosity enters the yield condition directly, softening the mechanical response as voids grow. This coupling matters where the law $\seff(f)$ is probed most severely, such as regions where plastic strain localizes.

The GTN yield surface is written in terms of the macroscopic Cauchy stress $\bm{\sigma}$ and the void volume fraction $f$
\begin{equation}
    \Phi = \left( \frac{\sigma_\mathrm{eq}}{\sigma_{\mathrm{y}}} \right)^{2} + 2 q_1 f \cosh\!\left( \frac{3 q_2 \sigma_{\mathrm{h}}}{2 \sigma_{\mathrm{y}}} \right) - \left( 1 + q_3 f^{2} \right) = 0 ,
    \label{eq:gtn_yield}
\end{equation}
where $\sigma_\mathrm{eq} = \sqrt{\tfrac{3}{2}\,\bm{s}:\bm{s}}$ is the macroscopic von Mises effective stress, $\bm{s}$ the deviatoric stress, $\sigma_{\mathrm{h}} = \tfrac{1}{3}\,\mathrm{tr}(\bm{\sigma})$ the hydrostatic stress, and $\sigma_{\mathrm{y}}$ the flow stress of the dense matrix. The coefficients $q_1$, $q_2$ and $q_3$ \citep{Tvergaard1981, Tvergaard1982} control the influence of the porosity on the yield surface, and setting $q_1 = q_2 = q_3 = 1$ recovers the original Gurson model \cite{Gurson1977}. We adopt the standard values $q_1=1.5$, $q_2=1.0$ and $q_3=q_1^2$ introduced by \cite{Tvergaard1981}. 
Also, note that, in the dense limit $f \rightarrow 0$, Eq. \eqref{eq:gtn_yield} reduces to $J_2$ plasticity.

Plastic flow is given by an associated flow rule herein, $\mathrm{d}\bm{\varepsilon}^{\mathrm{p}} = \mathrm{d}\lambda\, \partial \Phi / \partial \bm{\sigma}$, with the plastic multiplier $\mathrm{d}\lambda$ determined by the classical complementary conditions during plastic loading, $ {\mathrm{d}\lambda \ge 0}, {\Phi \le 0}$, ${\Phi\mathrm{d}\lambda = 0}$.

The plastic behavior becomes fully defined once the matrix hardening is specified; the framework restricts its form no more than that of the void evolution, and any formulation, e.g., Swift--Voce, can be employed. Throughout this work, we employ the Hockett--Sherby law
\begin{equation}
  \sigma_{\mathrm{y}} = c_1 - \left(c_1 - c_2\right)
  e^{-n_1 \varepsilon_{\mathrm{y}}^{\,n_2}},
  \label{eq:hockett_sherby}
\end{equation}
where $\varepsilon_{\mathrm{y}}$ is the equivalent plastic strain of the matrix, $c_2$ and $c_1$ are the initial and saturation flow stresses, and $n_1$ and $n_2$ set the rate and the shape of the approach to saturation.

The porosity evolves as the sum of growth and nucleation contributions
\begin{equation}
    \mathrm{d}f = \mathrm{d}f_\mathrm{growth}
    + \mathrm{d}f_\mathrm{nucleation} .
    \label{eq:void_total}
\end{equation}
The former follows from the plastic incompressibility of the matrix material, and a change in porosity is set by the volumetric part of the plastic strain increment, the factor $(1 - f)$ following from $f$ being referred to the current volume,
\begin{equation}
    \mathrm{d}f_\mathrm{growth}
    = (1 - f)\, \mathrm{tr} (\mathrm{d}\bm{\varepsilon}^{\mathrm{p}}),
    \label{eq:void_growth}
\end{equation}
with $\mathrm{tr} (\mathrm{d}\bm{\varepsilon}^{\mathrm{p}})$ being the trace of the plastic strain increment. Strain-controlled nucleation is assumed to be driven by the equivalent plastic strain of the matrix $\varepsilon_{\mathrm{y}}$ through the normal-distribution intensity \citep{ChuNeedleman1980}
\begin{equation}
    \mathrm{d}f_\mathrm{nucleation} = A\, \mathrm{d}\varepsilon_{\mathrm{y}} , \text{where }
    A = \frac{f_{\mathrm{N}}}{s_{\mathrm{N}} \sqrt{2\pi}}\,
    \exp\!\left[ -\frac{1}{2}
        \left( \frac{\varepsilon_{\mathrm{y}} - \varepsilon_{\mathrm{N}}}{s_{\mathrm{N}}}
        \right)^{2} \right] ,
    \label{eq:void_nucleation}
\end{equation}
where $f_{\mathrm{N}}$ is the volume fraction of nucleating particles, $\varepsilon_{\mathrm{N}}$ the mean nucleation strain, and $s_{\mathrm{N}}$ its standard deviation. The matrix flow stress $\sigma_{\mathrm{y}}$ and $\varepsilon_{\mathrm{y}}$ are linked to the macroscopic response through the plastic-work equivalence:
\begin{equation}
(1 - f)\,\sigma_{\mathrm{y}}\,\mathrm{d}\varepsilon_{\mathrm{y}} = \bm{\sigma} : \mathrm{d}\bm{\varepsilon}^{\mathrm{p}}.   
\end{equation} The coefficients of Eqs. \eqref{eq:gtn_yield}--\eqref{eq:void_nucleation} are held fixed throughout this work and are not identified, as that falls outside the scope of our contribution. The reader is referred to the procedures of \cite{ElKhatib2023} for that.

\subsection{Thermal problem}
\label{sec:thermal}

Transient heat conduction is formulated as
\begin{equation}
\rho\,c_{p}\,\frac{\partial T}{\partial t} = \nabla \cdot \left(k\,\nabla T\right) + q ,
\end{equation}
where $\rho$ is the mass density, $c_{p}$ the specific heat, $k$ the thermal conductivity, and $q$ a volumetric heat source, which (in the fully coupled setting) combines the Joule dissipation of the electrical problem with the plastic dissipation of the mechanical deformation, $q_{\mathrm{p}} = \beta\,\bm{\sigma} : \dot{\bm{\varepsilon}}^{\mathrm{p}}$, with $\beta$ the Taylor--Quinney coefficient. For the quasi-static loading rates considered in this work, the heat released by plastic dissipation is negligible.

The boundary of the domain carries a prescribed temperature $T = \Bar{T}$ on $\partial\Omega_{\mathrm{T}}$ and a prescribed flux $k\,\nabla T \cdot \mathbf{n} = -\Bar{q}$ on the remainder $\partial\Omega_{\mathrm{q}}$, with $\Bar{q} = 0$ on insulated surfaces; the problem is completed by an initial temperature field $T(\mathbf{x}, 0) = T_0(\mathbf{x})$ (Figure \ref{fig:domain_thermal}) and summarized in Table \ref{tab:thermal_problem}.

\begin{table}[H]
  \centering
  \caption{The thermal problem: solved field, boundary and initial data, and inputs from the other fields.}
  \label{tab:thermal_problem}
  \begin{tabular}{p{0.20\linewidth}p{0.30\linewidth}p{0.38\linewidth}}
    \hline
    \textbf{Fields} & \textbf{Boundary and inital data} & \textbf{External inputs} \\
    \hline
    Temperature $T$ & $T = \Bar{T}$ on $\partial\Omega_{\mathrm{T}}$ &  Joule dissipation $q = \seff\,\nabla\varphi \cdot \nabla\varphi$ \\
    & $k\,\nabla T \cdot \mathbf{n} = -\Bar{q}$ on $\partial\Omega_{\mathrm{q}}$ & Plastic dissipation $q_{\mathrm{p}} = \beta\,\bm{\sigma} : \dot{\bm{\varepsilon}}^{\mathrm{p}} \ll 1 $ \\
    &$T(\mathbf{x}, 0) = T_0(\mathbf{x})$ & \\
    \hline
  \end{tabular}
\end{table}

\subsection{Electrical problem}
\label{sec:electrical}
\label{sec:rtot_decomposition}

The diffusion of an electrical potential over $\Omega$ is a steady-state problem. Starting from charge conservation and Ohm's law, it can be formulated as the equilibrium
\begin{equation}
\nabla \cdot \left(\seff\,\nabla \varphi\right) = 0 ,
\qquad
\mathbf{J} = -\,\seff\,\nabla \varphi ,
\end{equation}
where $\varphi$ is the electric potential being solved for, $\mathbf{J}$ the current density, and $\seff$ the scalar effective electrical conductivity. At the boundary, voltage difference $\Delta \varphi$ is imposed between two terminal surfaces at $\varphi = \varphi_{\mathrm{in}}$ and $\varphi = \varphi_{\mathrm{out}}$, forming the region $\partial\Omega_\varphi$, while very other surface, $\partial\Omega_J$, is insulated, $\mathbf{J} \cdot \mathbf{n} = 0$ (Figure \ref{fig:domain_electrical} and Table \ref{tab:electrical_problem}).

\begin{table}[H]
  \centering
  \caption{The electrical problem: solved field, boundary data,
  and inputs from the other fields.}
  \label{tab:electrical_problem}
  \begin{tabular}{p{0.28\linewidth}p{0.30\linewidth}p{0.30\linewidth}}
    \hline
    \textbf{Fields} & \textbf{Boundary data} & \textbf{External inputs} \\
    \hline
    Potential $\varphi$  & $\varphi = \varphi_{\mathrm{in}}$, $\varphi = \varphi_{\mathrm{out}}$ on $\partial\Omega_\varphi$ & Porosity $f$ and $\seff(f)$ \\
    
    & $\mathbf{J} \cdot \mathbf{n} = 0$ on $\partial\Omega_J$ & Deformed configuration \\
    \hline
  \end{tabular}
\end{table}

In the scope of the coupled problem, the mechanical fields affect the electrical diffusion problem on both the geometric and material levels. First, since a finite-strain formulation is adopted, the electrical problem is posed on the evolving deformed configuration, accounting for geometrical changes. At the material point level, the conductivity is a function of the local void volume fraction $f$ (the scalar damage variable)
\begin{equation}
\seff = \seff(f) ,
\end{equation}
whose identification is the objective of this work. This discovery is performed from a scalar macroscopic observable, the electrical resistance $R$
\begin{equation}
\label{eq:resistance}
R = \frac{\Delta \varphi}{I} = \frac{1}{\sigma_{eff}(f)}\frac{L}{A},
\end{equation}
where $I = \int_{\partial\Omega_\varphi} \mathbf{J} \cdot \mathbf{n}\, \mathrm{d}A$ is the current driven by the imposed voltage difference $\Delta \varphi$, $L$ is the conductor's length and $A$ its area. Along a general tensile loading path, two mechanisms raise the measured $R$. On the one hand, the conductivity of the material degrades as voids grow, $\sigma_{eff}(f)\downarrow$, and, on the other hand, the conducting geometry changes as the specimen elongates, $L\uparrow$ and thins, $A\downarrow$. Both phenomena act simultaneously, and both are strongest where plastic strain localizes, such that void growth and cross-section reduction concentrate in the same elements.

At this point, since $R$ is evaluated in the deformed configuration, we denote it by $\Rtot$ and introduce $\Rgeo$, as the geometric contribution, from the change in length and cross-sectional area of the conductor, and $\Rmat$ as the material-level contribution through $\seff(f)$. The two independent contributions are separated numerically by evaluating the electrical solve above in three configurations,
\begin{equation}
  \Rtot = R\bigl[\mathrm{deformed},\, \seff(f)\bigr], \quad
  \Rmat = R\bigl[\mathrm{reference},\, \seff(f)\bigr], \quad
  \Rgeo = R\bigl[\mathrm{deformed},\, \sigma_{\mathrm{intact}}\bigr].
  \label{eq:rtot_decomposition}
\end{equation}
Generally, no factorization to separate both geometric and material contributions is possible, whether additive or multiplicative. A notable exception is the case of a specimen of uniform gauge section, such as a uniaxial testing specimen, wherein the decomposition is multiplicative and the material term can be recovered from the measurement by factoring out a computable geometric factor. On any other standard notched geometry, however, this factorization is no longer valid, since void growth and thinning are inhomogeneous prohibiting the computation of a geometric (correction) factor. This decomposition is quantified in \ref{app:rtot_decomposition} for three standard testing specimens. 

Thus, since $\Rmat$ is not directly measurable experimentally, the identification process fits $\Rtot$ directly: the forward model evaluates the electrical solve on the deformed configuration and accounts for $\Rgeo$ exactly, instead of removing it approximately. Also, the steeper the law, the more the measured signal is dominated by the material term (\ref{app:rtot_decomposition}). All verification experiments of Section \ref{sec:synthetic_verification} fit $\Rtot$ throughout.

\subsection{Reducing field coupling: low-voltage sensing}
\label{sec:one_way_coupling}

When performing standard mechanical tests, a voltage is applied for sensing, e.g., resistance measurement, and should be kept as low as possible. Since the Joule heat source is $q = |\mathbf{J}|^2 / \seff$, and the current density scales as $|\mathbf{J}| \sim \seff \, \Delta \varphi / L$ over a conduction length $L$, i.e.,
\begin{equation}
    q \sim \seff \left( \frac{\Delta \varphi}{L} \right)^{2} .
    \label{eq:joule_scaling}
\end{equation}
A low $\Delta \varphi$ leads to negligible Joule heating, such that the electrical problem feeds back into neither the thermal nor the mechanical problem. Indeed, with $q \approx 0$, the temperature field is governed entirely by its boundary data, viz. prescribed fluxes $\bar{q}(\mathbf{x}, t)$ or temperatures $\bar{T}(\mathbf{x}, t)$.

Thus, a low sensing voltage breaks the two-way coupling loop allowing the simplification to a one-way chain, in which each increment over $[t_{n}, t_{n+1}]$ is solved in a staggered sequence: (i) The temperature $T_{n+1}$ is set from the imposed thermal boundary conditions; (ii) the mechanical problem is advanced to obtain the updated displacement, stress, plastic strain, and void fraction; (iii) the conductivity $\seff(f_{n+1})$ is evaluated element-wise; and (iv) the electrical problem is solved for $\Rtot$. The coupled state carried across increments comprises the temperature, displacement, stress, plastic strain, and void fraction, $\{\,T,\ \mathbf{u},\ \boldsymbol{\sigma},\ \boldsymbol{\varepsilon}^{\mathrm{p}},\ f\,\}$, with $\Rtot$ as a macroscopic output computed from the local states.

\subsection{Effective conductivity as a damage variable}
\label{sec:sigma_law}

\begin{figure}[H]
  \centering
  \includegraphics[width=0.48\linewidth]{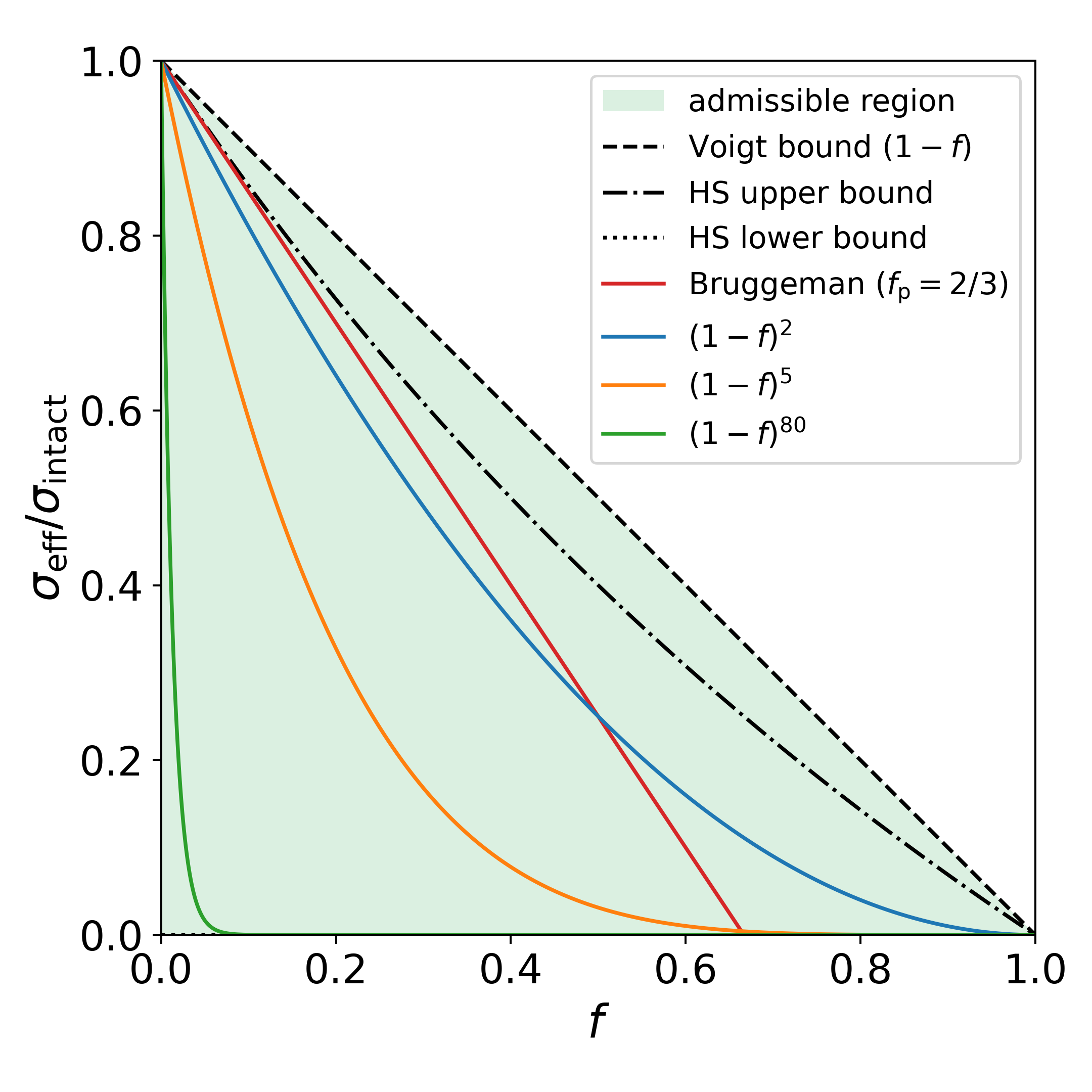}
  \caption{The admissible set of effective-conductivity laws (shaded), delimited by the constraints of Eq. \eqref{eq:sigma_constraints}. The Hashin--Shtrikman (HS)
  bounds, the symmetric Bruggeman law with its percolation threshold at $f_{\mathrm{p}} = 2/3$, and the power-law family at three exponents are particular members; the Reuss and the HS lower bounds are identically zero.}
  \label{fig:admissible_laws}
\end{figure}

The local void volume fraction is the single damage variable of the mechanical problem. Given its physical meaning, we treat the voided material as a two-phase composite of conductive matrix (conductivity $\sigma_{\mathrm{intact}}$) and insulating voids (zero conductivity), so that any admissible effective-conductivity law must satisfy
\begin{equation}
    \seff(0) = \sigma_{\mathrm{intact}}, \qquad \seff(1) = 0, \qquad \frac{\mathrm{d}\seff}{\mathrm{d}f} \leq 0, \qquad 0 \leq \seff(f) \leq \sigma_{\mathrm{intact}} (1 - f),
    \label{eq:sigma_constraints}
\end{equation}
where the upper bound is the Voigt limit of the two-phase composite \citep{Barreira2026, cai2017electrical}. Fixed one- and two-parameter laws -- the power law $\seff = \sigma_{\mathrm{intact}}(1-f)^m$, the variable-exponent law $\seff = \sigma_{\mathrm{intact}}(1-f)^{a+bf}$, whose exponent grows with the porosity, and the Maxwell--Garnett, Bruggeman and Hashin--Shtrikman forms -- are particular members of this admissible set (Figure \ref{fig:admissible_laws}). The relation is material- and structure-specific, and we treat the functional form itself as the unknown, subject only to Eq. \eqref{eq:sigma_constraints}.

$\Rtot$ as defined in Eq. \eqref{eq:resistance} is therefore a homogenized functional of the conductivity field: the sensing solve integrates $\seff(f(\mathbf{x}))$ over the entire conductor, weighted by the local current density. A single resistance history $\Rtot(t)$ therefore constrains the law $\seff(f)$ only through this integral, which defines the inverse problem tackled throughout this work.

\clearpage
\section{Inverse problem: FEMU for a constitutive function}
\label{sec:inverse_problem}

The coupled electrical-thermal-mechanical problem has been posed in a continuum setting in Section \ref{sec:forward_model}. For the identification of the constitutive model, 
we move to a discrete setting posed on $\Omega_{\mathrm{h}}$, the discretized counterpart of the domain $\Omega$, with the fields approximated in the corresponding finite element spaces, so that every forward evaluation is a FEM solve on $\Omega_{\mathrm{h}}$. This allows to frame the constitutive model identification as FEMU, with the parameters of the constitutive formulation as the unknowns, the resistance history as the observable, and the entire pipeline implemented in \textit{PyTorch}, so that the misfit is differentiable end-to-end with respect to the law parameters. The identification is organized as follows: A parametric form is chosen for the unknown constitutive function, an optimizer is selected, the model is discovered by minimizing the mismatch between prediction and measurement, and, finally, the discovered model is assessed on held-out validation data. Below, we detail each of these steps.

\subsection{Choice of parametric model}
\label{sec:femu_model}

The identification framework is indifferent to the choice of the employed constitutive law. In this work, the material models for the mechanical and thermal subproblems are not discovered, only the conductivity law $\seff(f)$ is identified. Hence, any candidate $\seff(f; \boldsymbol{\theta})$, provided it is differentiable with respect to its parameters $\boldsymbol{\theta}$, should be identifiable (see Section 4). The parametric candidate models may be distinguished by capacity and admissibility. Regarding the former, we note that, while a fixed analytical family carries only a few scalar coefficients and admits only fixed curve shapes, a general approximator, such, a neural network, carries hundreds or thousands of parameters and can represent essentially any smooth curve, at the price of being able to capture features of the data that carry no information about the true behavior (overfitting). Any admissible network must satisfy the constraints of Eq. \eqref{eq:sigma_constraints}, whether imposed by design or data-driven. Enforcing them by construction is a prior that removes candidates that no two-phase composite can realize and whose effect on the recoverable laws is analyzed in Section \ref{sec:exp3}.

\subsection{Selection of optimizer}
\label{sec:femu_optimizer}

All parameters are updated by gradient-based optimization, with the gradients recovered by automatic differentiation at the cost of one adjoint solve per experimentally recorded time step. Adam \citep{kingma2014adam} is selected as the default optimizer with the learning rate decaying geometrically over the epoch budget; for problems with two unknowns, the L-BFGS optimizer \citep{broyden1970convergence, fletcher1970new, goldfarb1970family, shanno1970conditioning} with a strong-Wolfe line search \citep{wolfe1969convergence} is preferred. Parameters that span orders of magnitude are stepped in logarithmic coordinates, while network weights are updated linearly. Every fit retains its best iterate rather than its last, and stops early once the scaled gradient has fallen to $10^{-5}$ of the value at the initial optimizer epoch.

\subsection{Model discovery}
\label{sec:femu_discovery}

The parameters of the identified model are obtained by minimizing the normalized root mean squared error (NRMSE) of the resistance
\begin{equation}
    J(\boldsymbol{\theta}) = \frac{R M S E\left(R_k(\boldsymbol{\theta})\right)}{M A V\left(R_k^{\mathrm{exp}}\right)} = \frac{\sqrt{\frac{1}{n}\sum_{k=1}^n \left[ R_k(\boldsymbol{\theta}) - R_k^{\mathrm{exp}} \right]^2} }{\frac{1}{n}\sum_{k=1}^n |R_k^{\mathrm{exp}}|},
    \label{eq:femu_objective}
\end{equation}
adapted from \cite{ferreira2025automatically}, where $n$ is the number of time steps, RMSE the root mean squared error, and MAV the mean absolute value. Minimizing Eq. \eqref{eq:femu_objective} by the gradient-based optimizers of Section \ref{sec:femu_optimizer} requires two ingredients per recorded time step: the predicted resistance $R_k(\boldsymbol{\theta})$ and its gradient with respect to the unknowns. Both are supplied by the electrical solve, as detailed next.

The discretized sensing problem behind each $R_k(\boldsymbol{\theta})$ is a symmetric positive-definite linear system $\mathbf{K}(\boldsymbol{\theta})\, \boldsymbol{\phi} = \mathbf{b}$, where $\mathbf{K}$ is the assembled conductance operator, with the conductivity of every element entering it through $\seff(f; \boldsymbol{\theta})$, $\boldsymbol{\phi}$ collects the nodal potentials, the discrete counterpart of the field $\varphi$ of Section \ref{sec:electrical}, and $\mathbf{b}$ carries the prescribed terminal potentials. The operator is assembled from element contributions, $\mathbf{K} = \sum_e \sigma_e \hat{\mathbf{K}}_e$, with $\sigma_e = \seff(f_e; \boldsymbol{\theta})$ and $\hat{\mathbf{K}}_e = \int_{\Omega_e} \nabla\mathbf{N}^{\top} \nabla\mathbf{N}\, \mathrm{d}V$ the conductance matrix of element $e$ at unit conductivity, $\mathbf{N}$ collecting its shape functions and $\boldsymbol{\phi}_e$ the potentials at its nodes, so that $\varphi = \mathbf{N}\boldsymbol{\phi}_e$ and $\nabla\varphi = \nabla\mathbf{N}\,\boldsymbol{\phi}_e$ within the element. The quadratic form
\begin{equation}
\begin{aligned}
  P = \boldsymbol{\phi}^{\top} \mathbf{K} \boldsymbol{\phi}
    &= \sum_e \sigma_e\, \boldsymbol{\phi}_e^{\top} \hat{\mathbf{K}}_e \boldsymbol{\phi}_e
     = \sum_e \sigma_e\, \boldsymbol{\phi}_e^{\top} \left( \int_{\Omega_e} \nabla\mathbf{N}^{\top} \nabla\mathbf{N} \, \mathrm{d}V \right) \boldsymbol{\phi}_e \\
    &= \sum_e \sigma_e \int_{\Omega_e} (\nabla\mathbf{N}\boldsymbol{\phi}_e)^{\top} (\nabla\mathbf{N}\boldsymbol{\phi}_e) \, \mathrm{d}V \\
    &= \sum_e \sigma_e \int_{\Omega_e} |\nabla \varphi|^2 \, \mathrm{d}V
\end{aligned}
  \label{eq:joule_power}
\end{equation}
is the Joule power dissipated in the conductor, the integral of the heat density $\mathbf{J}\cdot(-\nabla\varphi) = \seff |\nabla\varphi|^2$. As $P = \Delta\varphi\, I$, the resistance of Eq. \eqref{eq:resistance} follows as $R = (\Delta\varphi)^2 / P$.

The system is solved by sparse Cholesky factorization; since the unknowns change the values of the operator but not its sparsity pattern, the symbolic factorization is computed once and reused across all time and optimization steps. 

The gradient comes from the same factorized operator. Differentiating the solution mapping by the implicit function theorem yields for any scalar loss $J$:
\begin{equation}
    \frac{\partial J}{\partial \boldsymbol{\theta}}
    = - \boldsymbol{\lambda}^{\top}
    \frac{\partial \mathbf{K}}{\partial \boldsymbol{\theta}}\,
    \boldsymbol{\phi},
    \qquad
    \mathbf{K}\,\boldsymbol{\lambda}
    = \frac{\partial J}{\partial \boldsymbol{\phi}},
    \label{eq:adjoint}
\end{equation}
where $\boldsymbol{\lambda}$ is the adjoint state, obtained from one solve with the already-factorized operator per backward pass. This adjoint is implemented as a custom reverse-mode rule, so the sensitivities of the resistance with respect to the network parameters carry no finite-difference error and no per-parameter cost. The gradient of Eq. \eqref{eq:femu_objective} is accumulated timestep-wise through Eq. \eqref{eq:adjoint} to ensure peak memory is independent of the number of recorded instants.

In a general setting, the conductivity law $\seff(f)$ needs not be the only unknown: the intact conductivity $\sigma_{\mathrm{intact}}$ and the initial porosity $f_0$ may also enter the forward map and be appended to $\boldsymbol{\theta}$ and identified jointly with $\seff(f)$. The choice determines the computational cost of an optimization step. Since the void field is frozen when $f_0$ is known (Section \ref{sec:one_way_coupling}), one electrical solve per recorded time step is then the entire forward cost as the mechanical fields (including the porosity distribution and history) can be computed once upfront. If, however, $f_0$ is among the unknowns, this no longer holds and the void history depends on it, so every parameter update changes the mechanical solution and the porous-plastic loading path must be re-solved inside the optimization loop. The derivative of the void history with respect to $f_0$ is taken by a forward finite difference at a relative step of $10^{-3}$, at the cost of one additional coupled forward solve per optimization step, and the dependence of the deformed geometry on $f_0$ is neglected in it.

Algorithm \ref{alg:femu} summarizes the identification pipeline: Each iteration evaluates the resistance history through Algorithm \ref{alg:electrical} on the void-field history produced by the forward coupled solve of Algorithm \ref{alg:forward}.

\begin{algorithm}[H]
    \caption{FEMU identification of $\seff(f)$ from a scalar resistance history.}
    \label{alg:femu}
    \begin{algorithmic}[1]
        \Require $\Omega_{\mathrm{h}}$; $\Bar{u}$; $\Bar{t}$; $\Bar{T}$; $\bar{q}$; $\Delta\varphi$; elasto-plastic material model including GTN parameters; thermal expansion coefficient $\alpha$; $\{R_k^{\mathrm{exp}}\}_{k = 1\dots n}$; law
        formulation $\seff(\,\cdot\,; \boldsymbol{\theta})$; $\boldsymbol{\theta}_0$; learning rate $\eta$ and decay $\gamma$; tolerance $\epsilon$; ($\sigma_{\mathrm{intact}}$, $f_0$)
        \State compute the symbolic factorization of the sensing operator
               \Comment{sparsity pattern fixed}
        \State $\boldsymbol{\theta} \gets \boldsymbol{\theta}_0$;\quad $J^{*} \gets \infty$
        \For{epoch $= 0, 1, 2, \dots$}
          \State $\{f_k\}_{k =1\dots n} \gets$ Algorithm \ref{alg:forward}$(f_0(\boldsymbol{\theta}))$ \Comment{frozen when $f_0$ is known and fixed} \For{$k =1\dots n$}
          \State $R_k(\boldsymbol{\theta}) \gets$ Algorithm \ref{alg:electrical}$(f_k, \boldsymbol{\theta})$
          \EndFor
          \State $J(\boldsymbol{\theta}) \gets NRMSE\left(R_k(\boldsymbol{\theta})\right)$ \Comment{Eq. \eqref{eq:femu_objective}}
          \State $\nabla_{\boldsymbol{\theta}} J \gets$ Eq. \eqref{eq:adjoint} \Comment{one adjoint solve per $k =1\dots n$; through Algorithm \ref{alg:forward} when $f_0 \in \boldsymbol{\theta}$}
          \State $\boldsymbol{\theta} \gets \mathrm{Adam}(\boldsymbol{\theta}, \nabla_{\boldsymbol{\theta}} J, \eta)$;\quad $\eta \gets \gamma \eta$
          \If{$J(\boldsymbol{\theta}) < J^{*}$} $(\boldsymbol{\theta}^{*}, J^{*}) \gets (\boldsymbol{\theta}, J)$ \EndIf
          \If{$\lVert \nabla_{\boldsymbol{\theta}} J \rVert \leq \epsilon\, \lVert \nabla_{\boldsymbol{\theta}} J \rVert_{\mathrm{epoch}\,0}$} \textbf{break} \EndIf
        \EndFor
        \Ensure identified law
        $\seff(\,\cdot\,; \boldsymbol{\theta}^{*})$
    \end{algorithmic}
\end{algorithm}

\begin{algorithm}[H]
    \caption{Forward coupled solve: void-field history.}
    \label{alg:forward}
    \begin{algorithmic}[1]
        \Require $\Omega_{\mathrm{h}}$;  $\Bar{u}$; $\Bar{t}$; $\Bar{T}$; $\bar{q}$; $\Delta\varphi$; elasto-plastic material model including GTN parameters; thermal expansion coefficient $\alpha$; initial porosity $f_0$
        \State $\{T, \mathbf{u}, \boldsymbol{\sigma}, \boldsymbol{\varepsilon}^{\mathrm{p}}, f\} \gets \{T_0, \mathbf{0}, \mathbf{0}, \mathbf{0}, f_0\}$
        \For{each increment $[t_n, t_{n+1}]$}
          \State $T_{n+1} \gets$ thermal solve under $\Bar{T}(t_{n+1})$ and $\bar{q}(t_{n+1})$, or $\mathbf{u} = \Bar{\mathbf{u}}(t_{n+1})$ \Comment{imposed load}
          \State $\Delta\boldsymbol{\varepsilon}^{\theta} \gets \alpha\, \Delta T$
          \Repeat \Comment{Newton on equilibrium}
            \State $(\boldsymbol{\sigma}, \boldsymbol{\varepsilon}^{\mathrm{p}}, f) \gets$ GTN return mapping, Eqs. \eqref{eq:gtn_yield}, \eqref{eq:void_growth}, \eqref{eq:void_nucleation} \Comment{per quadrature point}
            \State $\mathbf{u} \gets \mathbf{u} + \Delta\mathbf{u}$ from the assembled residual $\mathbf{r}$
          \Until{$\lVert \mathbf{r} \rVert \leq$ tolerance}
          \If{$t_{n+1} \in \{1\dots n\}$} $f_k \gets f(\mathbf{x}, t_{n+1})$ \Comment{element-averaged} \EndIf
        \EndFor
        \Ensure void-field history $\{f_k\}_{k =1\dots n}$
    \end{algorithmic}
\end{algorithm}

\begin{algorithm}[H]
    \caption{Conductivity update and differentiable resistance computation.}
    \label{alg:electrical}
    \begin{algorithmic}[1]
        \Require $f_k$; parameters $\boldsymbol{\theta}$; cached symbolic factorization
        \State $\sigma_e \gets \seff(f_e; \boldsymbol{\theta})$ \Comment{per element; Section~\ref{sec:femu_model}}
        \State assemble $\mathbf{K}(\boldsymbol{\theta})$;\quad $\phi \gets \varphi_{\mathrm{in}},\, \varphi_{\mathrm{out}}$ on $\partial\Omega_\varphi$ \Comment{terminal node sets}
        \State $\boldsymbol{\phi} \gets \mathbf{K}^{-1} \mathbf{b}$ \Comment{sparse Cholesky, cached symbolic factorization}
        \State $P \gets \boldsymbol{\phi}^{\top} \mathbf{K} \boldsymbol{\phi}$;\quad $I \gets P / \Delta \varphi$;\quad  $R_k \gets \Delta \varphi / I$ \Comment{Eq. \eqref{eq:resistance}}
        \Ensure $R_k(\boldsymbol{\theta})$, with Eq. \eqref{eq:adjoint} registered for the backward pass
    \end{algorithmic}
\end{algorithm}

\clearpage
\section[Identifiability]{Identifiability}
\label{sec:identifiability}

This section states what a global scalar resistance output can determine about the conductivity law before any identification is attempted. Three assumptions are made explicit, since the scope of every result in the sequel depends on them:
\begin{enumerate}[leftmargin=1.6em]
  \item Porosity is the damage mechanism. The conductivity degradation is attributed to the void volume fraction alone, through the scalar law $\seff(f)$ of Section \ref{sec:sigma_law}; other contributions to the resistivity change are not represented.
  \item The porosity field is supplied by the forward model. $f(\mathbf{x}, t)$ follows from the porous-plasticity evolution of Section \ref{sec:gtn} with parameters taken from the literature. The analysis below holds the initial porosity $f_0$ at its generating value; its release is studied empirically in Sections \ref{sec:exp6} and \ref{sec:exp7}.
  \item The identified object is a function, not a field. The inverse problem returns the constitutive relation $\seff(f)$, a scalar function of one scalar argument, evaluated pointwise on the porosity field. Recovering a spatial field from a single boundary scalar would be hopeless, whereas recovering a one-dimensional function from a global observable is generally ill-posed, but can be quantified.
\end{enumerate}

The observable is $\Rtot$ throughout, i.e., the electrical solve is evaluated on the deformed configuration and the geometric contribution of Eq. \eqref{eq:rtot_decomposition}, quantified in \ref{app:rtot_decomposition}, is part of every sensitivity below. 

\subsection[Closed-form sensitivity of the resistance]{Closed-form sensitivity of the resistance}
\label{sec:closed_form_sensitivity}

With the element decomposition of $\mathbf{K}$ and the Joule power of Eq. \eqref{eq:joule_power} (Section \ref{sec:femu_discovery}), evaluated on the deformed configuration with $\sigma_e = \seff(f_{e,k}; \boldsymbol{\theta})$ at step $k$, the resistance and the share of the dissipation released in element $e$ are
\begin{equation}
  R_k = \frac{(\Delta\varphi)^2}{P_k}, \qquad
  p_{e,k} = \frac{\sigma_e}{P_k} \int_{\Omega_e} |\nabla \varphi_k|^2 \, \mathrm{d}V, \qquad
  \sum_e p_{e,k} = 1 ,
  \label{eq:dissipation_fraction}
\end{equation}
where $p_{e,k}$ is the fraction of the Joule dissipation of step $k$ released in element $e$. Differentiating $P_k$ with respect to $\sigma_e$ gives
\begin{equation}
\begin{aligned}
  \frac{\partial P_k}{\partial \sigma_e}
  &= \left( \frac{\partial \boldsymbol{\phi}_k}{\partial \sigma_e} \right)^{\!\top} \mathbf{K} \boldsymbol{\phi}_k
   + \boldsymbol{\phi}_k^{\top} \frac{\partial \mathbf{K}}{\partial \sigma_e} \boldsymbol{\phi}_k
   + \boldsymbol{\phi}_k^{\top} \mathbf{K} \frac{\partial \boldsymbol{\phi}_k}{\partial \sigma_e} \\
  &= \boldsymbol{\phi}_{e,k}^{\top} \hat{\mathbf{K}}_e \boldsymbol{\phi}_{e,k}
   + \underbrace{2 \left( \frac{\partial \boldsymbol{\phi}_k}{\partial \sigma_e} \right)^{\!\top}
     \mathbf{K} \boldsymbol{\phi}_k}_{=\,0}
   = \int_{\Omega_e} |\nabla \varphi_k|^2 \, \mathrm{d}V ,
\end{aligned}
  \label{eq:dP_dsigma}
\end{equation}
where $\partial \mathbf{K}/\partial \sigma_e$ contributes $\boldsymbol{\phi}_{e,k}^{\top} \hat{\mathbf{K}}_e \boldsymbol{\phi}_{e,k}$ by Eq. \eqref{eq:joule_power}, and the symmetry of $\mathbf{K}$ merges the two terms carrying the readjustment of the potential. The underbraced term vanishes: $\mathbf{K}\boldsymbol{\phi}_k$ collects the nodal currents, which are zero at the free nodes, whereas $\partial \boldsymbol{\phi}_k / \partial \sigma_e$ is zero at the terminal nodes, where the potential is prescribed. Since the potential minimizes the dissipated power for the prescribed terminal values, only the explicit change of the conductance matters to first order. Together with Eq. \eqref{eq:dissipation_fraction}, the logarithmic derivative of the resistance with respect to an element conductivity (see also \ref{app:closed_form_derivation}) follows as 
\begin{equation}
  \frac{\partial \ln R_k}{\partial \ln \sigma_e} = -\,p_{e,k}.
\label{eq:element_sensitivity}
\end{equation}
Since $\boldsymbol{\theta}$ affects the resistance only through the element conductivities $\sigma_e = \seff(f_{e,k}; \boldsymbol{\theta})$, the porosities $f_{e,k}$ being fixed by the frozen void field, the chain rule over all elements gives
\begin{equation}
\begin{aligned}
  \frac{\partial \ln R_k}{\partial \boldsymbol{\theta}}
  &= \sum_e
    \underbrace{\frac{\partial \ln R_k}{\partial \ln \sigma_e}}_{\text{experiment}}
    \underbrace{\frac{\partial \ln \seff(f_{e,k}; \boldsymbol{\theta})}{\partial \boldsymbol{\theta}}}_{\text{law}}
  = -\sum_e p_{e,k}\,
    \frac{\partial \ln \seff(f_{e,k}; \boldsymbol{\theta})}{\partial \boldsymbol{\theta}} .
\end{aligned}
  \label{eq:closed_form_sensitivity}
\end{equation}
The first factor, $-p_{e,k}$, depends only on the experiment, i.e., the geometry, the loading, the porosity field, and the boundary conditions; it quantifies which elements the measurement sees and how informative they are, regardless of the conductivity law. The second factor depends only on the parameterization of the law, i.e., on how it responds to its parameters at a given porosity. Introducing the dissipation-weighted porosity density of step $k$, $\rho_k(f) = \sum_e p_{e,k}\, \vardelta(f - f_{e,k})$, $\vardelta$ denoting the Dirac delta, and integrating over the porosity domain $f \in [0, 1]$, the sum over elements becomes an integral over porosity,
\begin{equation}
  \frac{\partial \ln R_k}{\partial \boldsymbol{\theta}}
  = -\int_0^1 \rho_k(f)\,
    \frac{\partial \ln \seff(f; \boldsymbol{\theta})}{\partial \boldsymbol{\theta}}
    \,\mathrm{d}f .
  \label{eq:kernel_sensitivity}
\end{equation}
The sensitivity of the measured resistance to any law parameter, $\frac{\partial \ln R_k}{\partial \boldsymbol{\theta}}$, is thus a dissipation-weighted average, $\int_0^1 \rho_k(f)\, (\cdot)\, \mathrm{d}f$, of the sensitivity of the law over the porosity states the specimen holds. 
Two consequences follow. First, the law enters the observable only at porosities that carry dissipation; values of $\seff$ elsewhere are not considered in the discovery. Second, since $\rho_k$ integrates to one at every step, a longer curve adds information on the shape of the law only insofar as its kernel moves to other porosities. In particular, a specimen whose dissipation sits at a single porosity throughout the load path, as a uniformly deformed one, determines a single value of the law, regardless of many steps its curve records; resolving the shape of the law requires the dissipation to be spread over different porosities, either within a step or across the load path.

\begin{figure}[H]
  \centering
  \begin{subfigure}{0.49\linewidth}
    \centering
    \includegraphics[width=\linewidth]{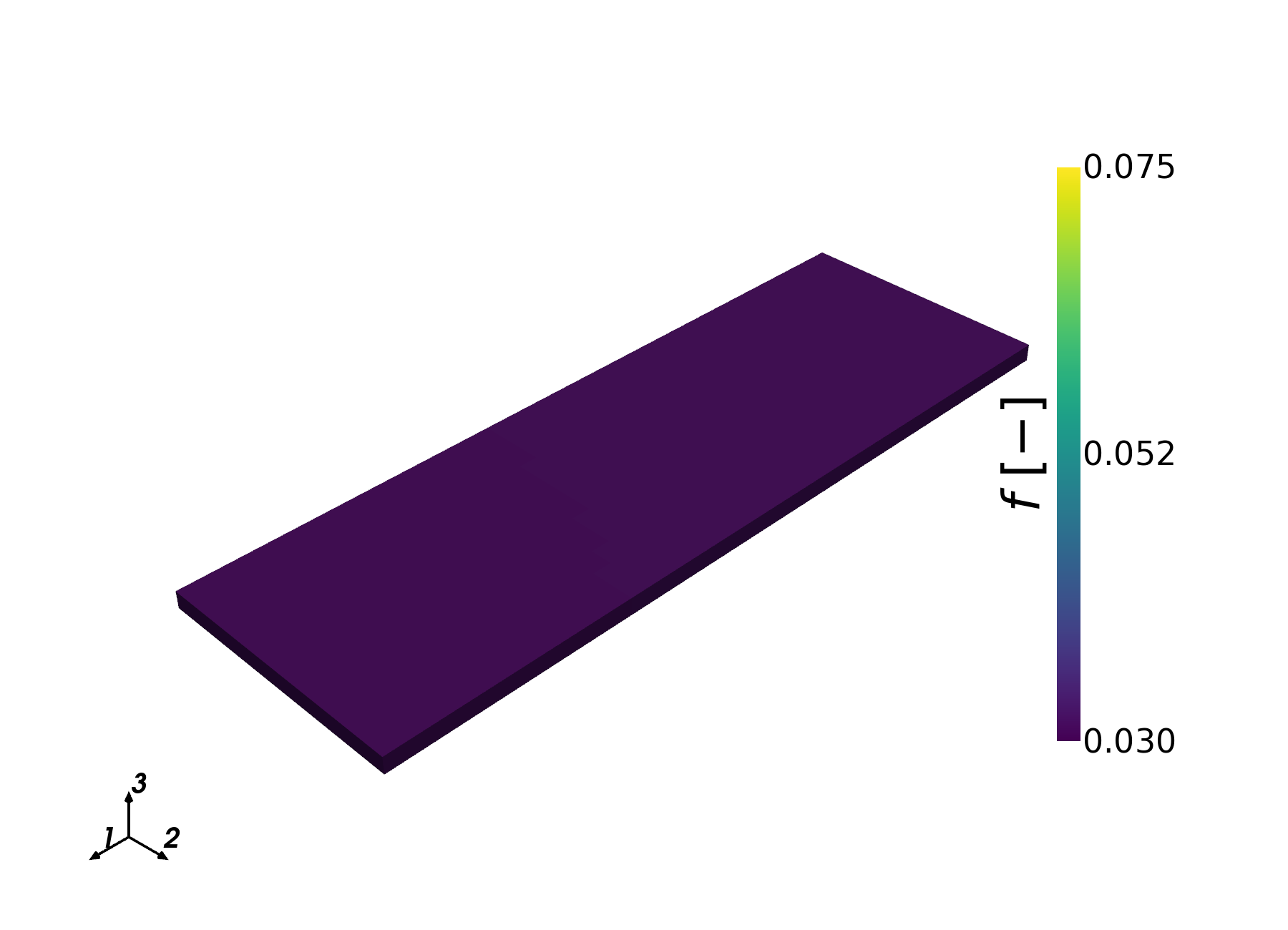}
    \caption{}
    \label{fig:void_ut}
  \end{subfigure}
  \hfill
  \begin{subfigure}{0.49\linewidth}
    \centering
    \includegraphics[width=\linewidth]{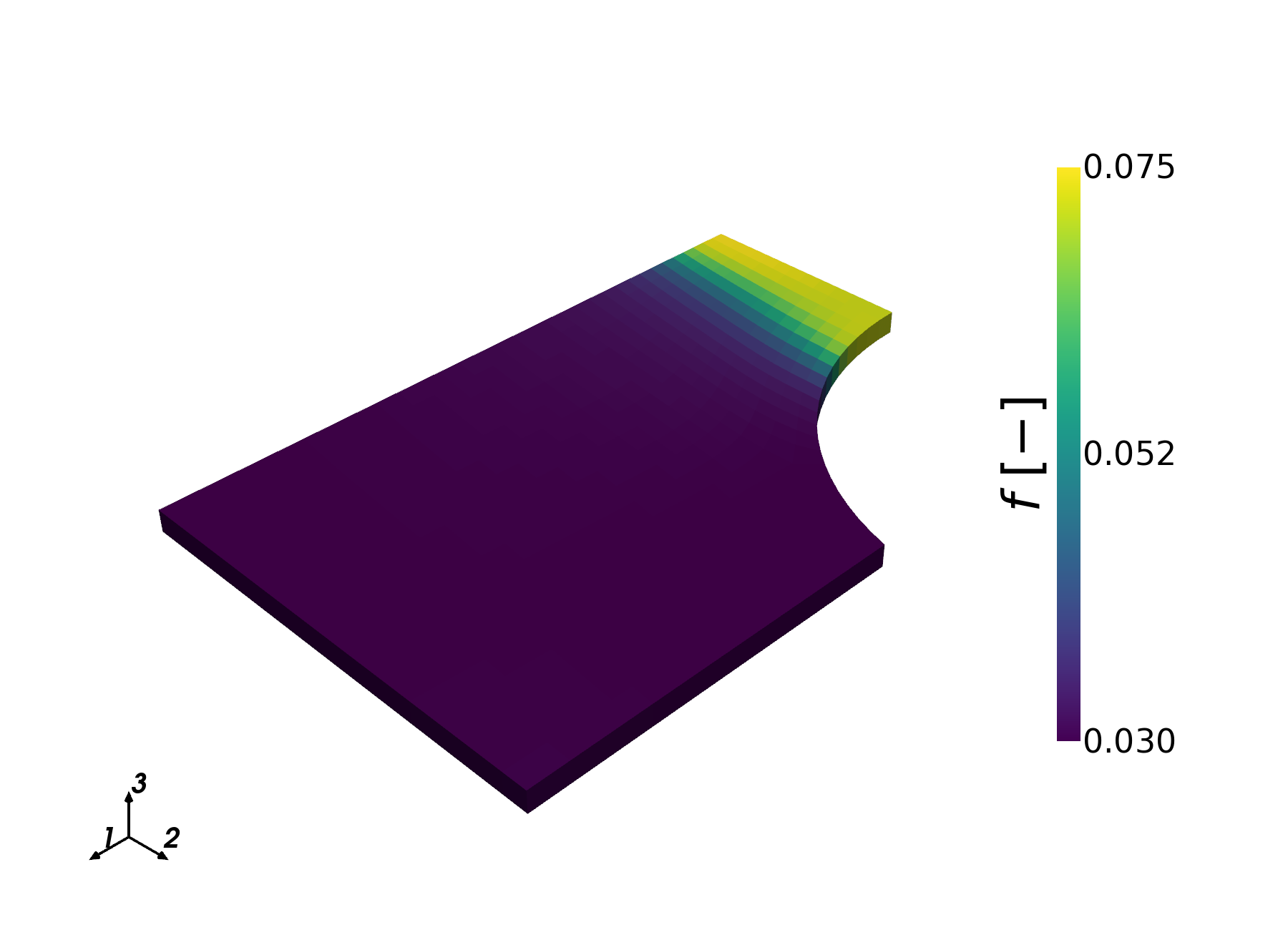}
    \caption{}
    \label{fig:void_nt6}
  \end{subfigure}
  \caption{Void volume fraction at $6\%$ elongation on the computational domain of (a) UT and (b) NT6. The UT specimen remains homogeneous, so all of its material collapses to one point of $\seff(f)$ per time step. The notched geometry develops a gradient from the grips to the notch, reaching $f=0.140$
  in the elements at the notch root; colour scale clipped at $f = 0.075$ for better visualization.}
  \label{fig:specimen_void}
\end{figure}

This analysis allows us to identify a suitable target geometry for the identification process before any fit is attempted. Table \ref{tab:probed_range} compares, at $6\%$ elongation, three standard tensile specimens, namely, an unnotched uniaxial specimen (UT) and two notched specimens (NT20 and NT6), NT6 carrying the sharper notch. Two porosity ranges characterize each specimen: the volume interval $[f_{\min}, f_{99\%}]$, where $99\%$ of the material lies, and the dissipation interval, where $99\%$ of the Joule dissipation is released. By the consequence reported above, only the latter governs the identification: porous material that carries no current does not enter the resistance. On the UT specimen, the deformation remains uniform (Figure \ref{fig:void_ut}) and the dissipation is carried at a single porosity, $f \approx 0.03$, throughout the loading path. On the notched specimens, the porosity localizes at the notch as the load increases (Figure \ref{fig:void_nt6}), and the dissipation extends to higher porosities, up to $f \approx 0.115$ on NT6. Hence, only the notched geometries are suitable targets for discovery of the conductivity law. 

\begin{table}[H]
  \centering
  \caption{Porosity interval and sampled range of the conductivity law at $6\%$ elongation on the three specimens, with $\seff/\sigma_{\mathrm{intact}} = (1-f)^{80}$. $\Delta\sigma_{\mathrm{rel}} = [\seff(f_{\min}) - \seff(f_{\max})]/\sigma_{\mathrm{intact}}$ is the range of the law the specimen samples. The active volume is the fraction of the specimen volume whose porosity grew by more than $1\%$ above the initial $f_0$, and $f_{99\%}$ the porosity below which $99\%$ of the specimen volume stays. The dissipation interval spans the $1$st to $99$th percentile of the porosity distribution weighted by the dissipation shares $p_{e,k}$.}
  \label{tab:probed_range}
  \small
  \begin{tabular}{lcccccc}
    \hline
    specimen  & $f$ interval &
    $f_{\max}/f_{\min}$ & $\Delta\sigma_{\mathrm{rel}}$ & active vol. & $f_{99\%}$ & dissipation interval \\
    \hline
    UT   & $[0.0308,\,0.0309]$ & $1.003$ & $0.0007$ & $100.0\%$ &
    $0.0309$ & $[0.0309,\,0.0309]$ \\
    NT20 & $[0.0300,\,0.0621]$ & $2.071$ & $0.0815$ & $34.0\%$ & $0.0539$ & $[0.0300,\,0.0621]$ \\
    NT6  & $[0.0300,\,0.1400]$ & $4.667$ & $0.0874$ & $21.3\%$ &
    $0.0902$ & $[0.0300,\,0.1153]$ \\
    \hline
  \end{tabular}
\end{table}

\subsection[Precision of the identified parameters]{Precision of the identified parameters}
\label{sec:fisher}

The sensitivities of Eq. \eqref{eq:closed_form_sensitivity} state how the resistance responds to the parameters; to describe how noisy data affects the parameters, we resort to the Fisher information. 
For homoscedastic Gaussian noise of standard deviation $s\bar{R}$, the residuals normalized by the mean of the curve, $r_k = (R_k - R_k^{\mathrm{exp}})/\bar{R}$, carry noise of standard deviation $s$, and the Fisher information follows from their sensitivities $\mathbf{S}$ as
\begin{equation}
\begin{gathered}
  \mathbf{F} = \frac{1}{s^2}\, \mathbf{S}^{\top} \mathbf{S} , \qquad
  S_{k,i} = \frac{\partial r_k}{\partial \ln \theta_i}
          = w_k \frac{\partial \ln R_k}{\partial \ln \theta_i} , \qquad
  w_k = \frac{R_k}{\bar{R}} ,
\end{gathered}
  \label{eq:fisher}
\end{equation}
with the parameters $\boldsymbol{\theta}$ taken in logarithmic coordinates.

Additionally, the inverse of $\mathbf{F}$ is the Cram\'er--Rao bound and bounds from below the covariance of any unbiased estimate, $\mathrm{Cov}(\ln\Tilde{\boldsymbol{\theta}}) \succeq \mathbf{F}^{-1}$, i.e., it is the best precision the experiment can deliver independent of the optimizer chosen. It follows that the standard deviation of each identified $\ln \theta_i$ is at least $\sqrt{(\mathbf{F}^{-1})_{ii}}$. Since $\mathbf{F}$ follows from forward solves at a trial law, $\log\det\mathbf{F}$ measures the information an experiment carries about the parameters and allows candidate specimens to be compared before any test is run (D-optimality), as in Bayesian optimal experimental design for constitutive laws \citep{Bhattacharya2026}.

\subsection[Scale invariance]{Scale invariance}
\label{sec:structural_results}

For any law of the form $\seff(f) = \sigma_{\mathrm{intact}}\, g(f; \boldsymbol{\theta})$, the intact conductivity scales every $\sigma_e$, and hence $\mathbf{K}$ and $P_k$, by the same factor while leaving $\boldsymbol{\phi}_k$ unchanged, so that $R_k \propto 1/\sigma_{\mathrm{intact}}$ at every step. Equivalently, with $\sum_e p_{e,k} = 1$, Eq. \eqref{eq:closed_form_sensitivity} gives $\partial \ln R_k / \partial \ln \sigma_{\mathrm{intact}} = -1$. This means that the relative resistance increase $\drr$ is insensitive to the intact conductivity, and only the absolute resistance identifies it, given the geometry. Hence, the intact conductivity can be identified only from the absolute resistance, and only as far as the specimen geometry is known; a fit to the relative drift must take $\sigma_{\mathrm{intact}}$ as given.

\clearpage
\section{Synthetic verification and validation}
\label{sec:synthetic_verification}

In this section, we validate the framework through virtual experiments performed on standard specimens. Synthetic target data, mimicking what would be obtained through actual experiments, are generated with the forward model of Section \ref{sec:forward_model}, so the true law is known by construction and every calibrated constitutive model is judged against it. The fitting is performed on noisy data throughout, assuming different known quantities, and across model classes, including conventional analytical models, purely data-driven neural networks, and neural networks with physical constraints. Most experiments verify a prediction of Section \ref{sec:identifiability}, whereas others lie outside that analysis, by, e.g., releasing the initial porosity. Per-experiment setups and secondary tables and figures are collected in \ref{app:experiment_configurations}.

\subsection{Synthetic data generation}
\label{sec:verification_setup}

The general procedure to generate the ground truth is explained in the following; specific parameter choices are listed in the respective sections that address the corresponding model discovery. Following Section \ref{sec:closed_form_sensitivity}, a notched (NT6) specimen is tensioned in the synthetic experiments. 
Its notch spreads the Joule dissipation over a wide porosity interval, whereas the UT specimen carries it at a single porosity (Figure \ref{fig:specimen_void}, Table \ref{tab:probed_range}). Furthermore, by the information measure of Section \ref{sec:fisher}, it is the most informative single specimen (Table \ref{tab:identifiability}, computed at $s = 3\times10^{-2}$ -- another noise level shifts all values by the same amount and leaves the ranking unchanged). The law sampled per load increment is shown in Figure \ref{fig:law_sampling}.
The UT geometry is also considered in Section \ref{sec:exp9}.

\begin{table}[H]
  \centering
  \caption{Information content per specimen set: $\log\det\mathbf{F}$ of the variable-exponent law $(1-f)^{a+bf}$ of Section \ref{sec:sigma_law}, in the coordinates $(\ln a, b)$ at $s = 3\times10^{-2}$, by which the sets are ordered from the most to the least informative.}
  \label{tab:identifiability}
  \setlength{\tabcolsep}{4pt}
  \begin{tabular}{lc}
    \hline
    set & $\log\det\mathbf{F}_{(a,b)}$ \\
    \hline
    UT + NT20 + NT6 & $12.81$ \\
    NT6 & $10.57$ \\
    UT + NT20 & $9.93$ \\
    NT20 & $8.56$ \\
    UT & $0.38$ \\
    \hline
  \end{tabular}
\end{table}

\begin{figure}[H]
  \centering
  \begin{subfigure}{\linewidth}
    \centering
    \includegraphics[width=0.49\linewidth]
      {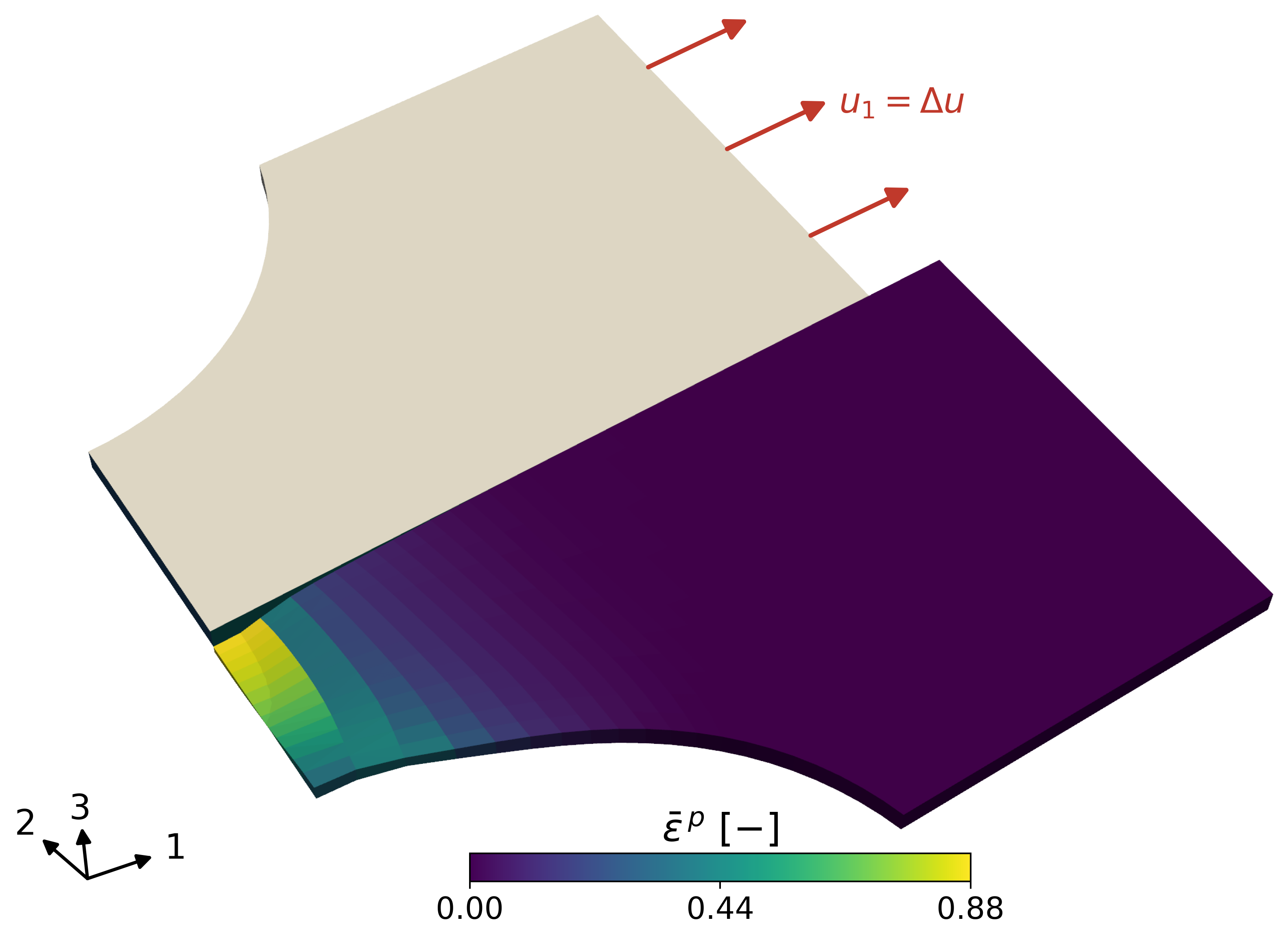}
    \caption{}
    \label{fig:bc_mechanical}
  \end{subfigure}
  \\[0.6em]
  \begin{subfigure}{0.49\linewidth}
    \centering
    \includegraphics[width=\linewidth]
      {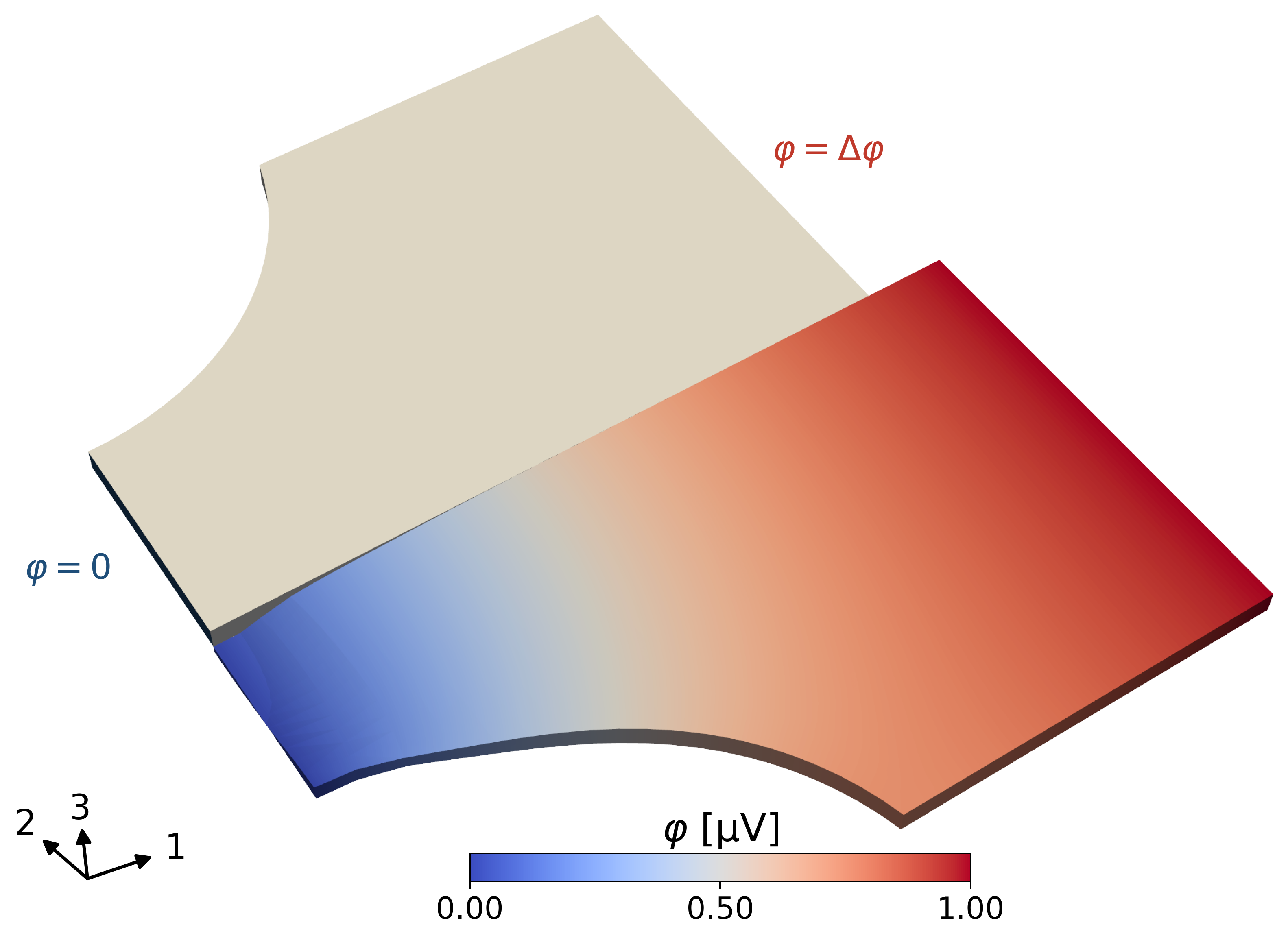}
    \caption{}
    \label{fig:bc_electrical}
  \end{subfigure}
  \hfill
  \begin{subfigure}{0.49\linewidth}
    \centering
    \includegraphics[width=\linewidth]
      {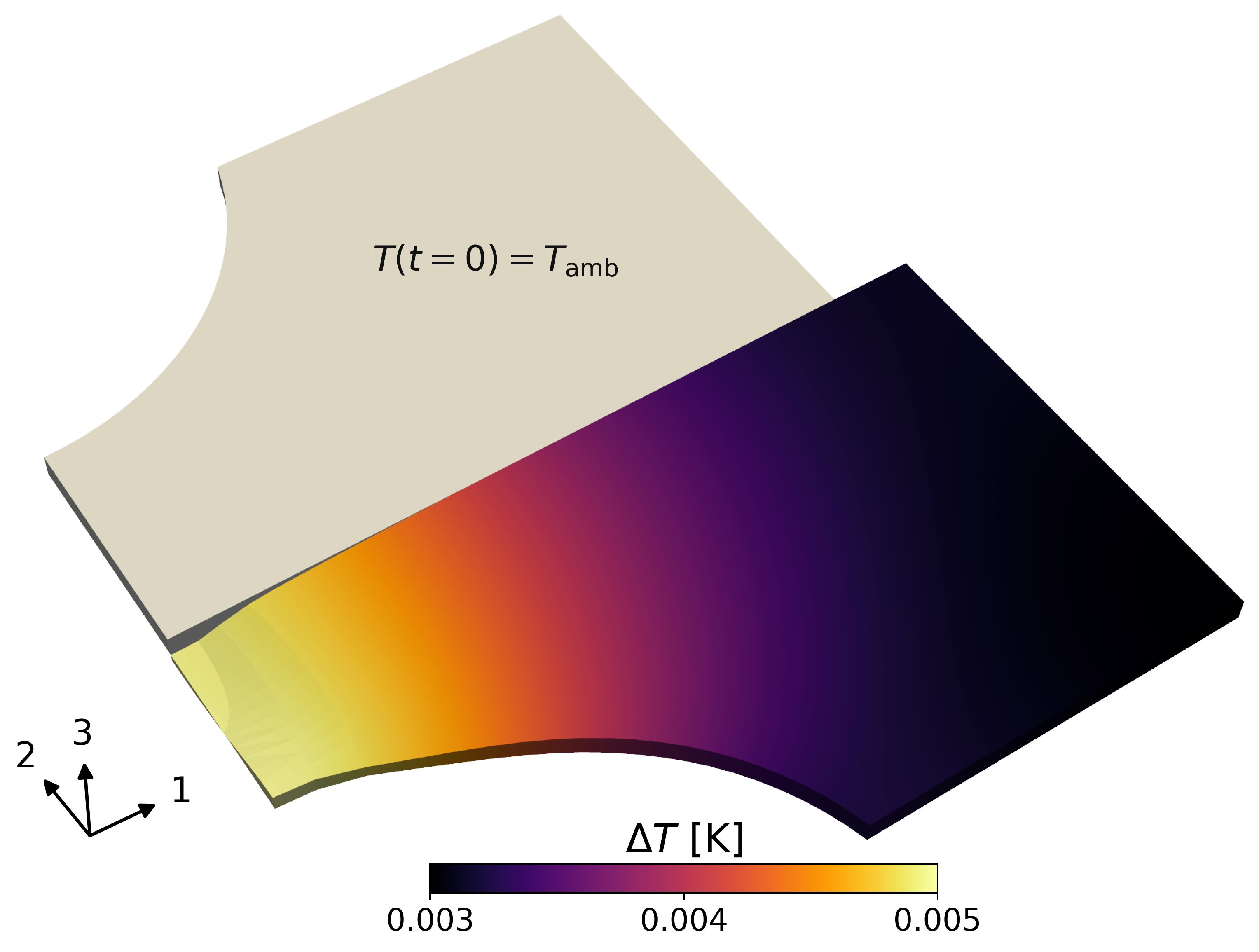}
    \caption{}
    \label{fig:bc_thermal}
  \end{subfigure}
  \caption{Boundary conditions and relevant fields for the electrical, thermal, and mechanical problems.
  The reference configuration is shown in grey beside the deformed configuration at $6\%$ elongation, with displacements magnified $2\times$ to allow for better visualization. (a) shows the equivalent
  plastic strain field, reaching 0.88 at the notch, where it localizes; (b) is coloured by the electric potential field, and (c) shows the (negligible) temperature rise due to Joule heating.}
  \label{fig:specimen_bc}
\end{figure}

To minimize computational costs, we exploit the three symmetry planes of the geometry and simulate an octant of the specimen with $512$ hexahedral elements. Mechanically, each symmetry plane carries its own vanishing displacement component, i.e. the translations are fully fixed at the center node as it lies on all three symmetry planes, and the grip carries the prescribed axial displacement $\Delta u$ (Figure \ref{fig:bc_mechanical}); the loading is reported throughout as the elongation 
\begin{equation}
    \varepsilon = \Delta u / L_0,
\end{equation}
with $L_0$ the reference length of the modelled domain along the loading axis. Electrically, the notch mid-plane carries $\varphi = 0$, while a positive potential $\Delta \varphi = 10^{-6}\,$V (Figure \ref{fig:bc_electrical}) is imposed at the grip, and every other surface is insulated ($\boldsymbol{J}\cdot\boldsymbol{n}=0$); the resistance follows from the resulting current along the 1-direction. Thermally, the coupon starts at ambient temperature and every surface is insulated (Figure \ref{fig:bc_thermal}), so any temperature change stems directly from the Joule heating of the electrical current, which, for the current intensities here employed, is of the order of 10$^{-3}$ K and can, thus, be safely neglected.

We adopt the material and damage parameters listed in Table \ref{tab:sec5_material}, representative of electrodeposited copper \citep{Barreira2026}, a material known to exhibit porosity. All properties are held fixed throughout Section \ref{sec:synthetic_verification}, except the intact conductivity in Section \ref{sec:exp4}, as well as the initial porosity, released in Sections \ref{sec:exp6}, \ref{sec:exp7}, and \ref{sec:exp8}. Void growth is assumed to follow Eq. \eqref{eq:void_growth}, starting from a uniform initial porosity $f_0 = 3\times10^{-2}$ unless it is released as an unknown (Sections \ref{sec:exp6} and \ref{sec:exp7}) or drawn per element (Section \ref{sec:exp8}).

\begin{table}[H]
  \centering
  \caption{Material and damage parameters of the synthetic
  specimens.}
  \label{tab:sec5_material}
  \begin{tabular}{llll}
    \hline
    & parameter & value & source \\
    \hline
    \multirow{2}{*}{Elasticity} & $E$ & $120$\,GPa & \multirow{2}{*}{---} \\
    & $\nu$ & $0.34$ & \\
    \hline
    \multirow{4}{*}{Hardening} & $c_1$ & $395.8$\,MPa & \multirow{4}{*}{\citep{Barreira2026}} \\
    & $c_2$ & $197.4$\,MPa & \\
    & $n_1$ & $2.68$ & \\
    & $n_2$ & $0.665$ & \\
    \hline
    \multirow{3}{*}{Yield surface} & $q_1$ & $1.5$ & \multirow{3}{*}{\citep{Tvergaard1981, Tvergaard1982}} \\
    & $q_2$ & $1.0$ & \\
    & $q_3$ & $q_1^{2} = 2.25$ & \\
    \hline
    \multirow{3}{*}{Nucleation} & $f_N$ & $0.04$ & \multirow{3}{*}{\citep{ChuNeedleman1980}} \\
    & $\varepsilon_N$ & $0.3$ & \\
    & $s_N$ & $0.1$ & \\
    \hline
    \multirow{2}{*}{Coalescence} & $f_c$ & $0.15$ & \multirow{2}{*}{\citep{TvergaardNeedleman1984}} \\
    & $f_F$ & $0.25$ & \\
    \hline
    Initial porosity & $f_0$ & $0.03$ & \citep{Hsieh2025} \\
    \hline
    Conductivity & $\sigma_{\mathrm{intact}}$ & $6.0 \times 10^{7}$\,S/m & \citep{Barreira2026} \\
    \hline
  \end{tabular}
\end{table}

We fit the total resistance $\Rtot$ as in a real experimental scenario. %
For the NT6 case, the specimen is close to equipotential away from the notch (see Figure \ref{fig:bc_electrical}) and the entire potential drop develops in the notch, which is also where the porosity grows (Figure \ref{fig:void_nt6}) and the cross-section thins, creating electrical-mechanical feedback on the resistance measurement. 

The ground truth is drawn from the analytical family of Section \ref{sec:sigma_law}, ensuring physical plausibility, with the power law
\begin{equation}
  \frac{\seff}{\sigma_{\mathrm{intact}}} = \left(1 - f\right)^{m} ,
  \label{eq:power_law_m}
\end{equation}
so that the true coefficients are known exactly and the recovered law can be compared against a closed form featuring a steep, nonlinear resistance increase.

Table \ref{tab:verification_programme} summarizes the virtual experiments of the following sections. Each experiment releases one additional unknown or removes one assumption with respect to its predecessors, so that every loss of accuracy is attributable to a single cause and the framework faces increasingly more difficult problems. The optimizer, learning-rate and discretization settings of each experiment are listed in \ref{app:experiment_configurations}.

\begin{table}[H]
  \centering
  \caption{Synthetic experiments. All experiments fit the experimental observable $\Rtot$, and finite-strain kinematics are considered for the mechanical behavior.}
  \label{tab:verification_programme}
  \small
  \setlength{\tabcolsep}{4pt}
  \begin{tabular}{cllp{5.2cm}}
    \hline
    Section & Target & Data & Objective \\
    \hline
    \ref{sec:exp2} & coefficient & noisy curves, five targets & noise robustness \\
    \ref{sec:exp5} & coefficient & $100$ noise realizations & uncertainty quantification \\
    \ref{sec:exp3} & model formulation & noisy curves & unknown functional
    form \\
    \ref{sec:exp4} & coefficient, $\sigma_{\mathrm{intact}}$ & noisy curves & released magnitude \\
    \ref{sec:exp6} & coefficient, $f_0$ & noisy curves & released initial porosity \\
    \ref{sec:exp7} & model formulation, $f_0$ & noisy curves & released porosity, unknown
    form \\
    \ref{sec:exp8} & $\tilde{f}_0^{\mathrm{eff}}$ per coupon & heterogeneous ensemble &
    effect of heterogeneity \\
    \ref{sec:exp9} & model formulation & noisy curves on UT, UT \& NT20 & transfer across geometries \\
    \hline
  \end{tabular}
\end{table}

\subsection{Prediction performance}
\label{sec:femu_performance}

A discovered constitutive law is judged on two complementary objectives, namely how closely the resistance history is reproduced and on how far the recovered function deviates from the truth over an interval of porosity. For the former, the objective value (NRMSE), defined in Eq. \ref{eq:femu_objective}, is reported. Being dimensionless, it applies to noiseless and noisy data alike: an optimal fit of data carrying relative noise $s$ would achieve $NRMSE \simeq s$. The optimization targets the minimization of this quantity, and, on its own, it reports only that the fit converged; a law can reproduce the curve and still be wrong against a known ground truth if the specimen holds little material to support the discovery. This is especially true if the specimen probes the constitutive function in a very narrow range of porosity as discussed above.

To judge how closely the fitted constitutive model has been recovered by fitting the measured $\Rtot$, the relative law deviation is employed, defined as
\begin{equation}
  d_{\seff} = \max_{f \in [f_{\mathrm{d}}^{-},\, f_{\mathrm{d}}^{+}]}
  \frac{\left| \Tilde{\sigma}_{\mathrm{eff}}(f)
  - \seff^{\mathrm{true}}(f) \right|}
  {\seff^{\mathrm{true}}(f)} ,
  \label{eq:law_deviation}
\end{equation}
where $[f_{\mathrm{d}}^{-}, f_{\mathrm{d}}^{+}]$ is the dissipation interval of Table \ref{tab:probed_range}, i.e., the $1$st to $99$th percentile of the porosity distribution weighted by the Joule dissipation shares $p_{e,k}$ at the last step of the fitted load path, evaluated with the ground-truth law, and $\tilde{(\cdot)}$ denotes fitted quantities. 
Its lower end coincides with $f_{\min}$, since no data fix the conductivity law below the smallest porosity the specimen holds, and beyond its upper end less than $1\%$ of the dissipation is released, so that the data hardly constrain the law there. For NT6 at $6\%$ elongation, the interval is $[0.030, 0.115]$; for fits that release the initial porosity (Sections \ref{sec:exp6} and \ref{sec:exp7}), the interval of the target, i.e., of the true $f_0$, is used, namely $[f_0, 0.079]$, $[f_0, 0.080]$, $[f_0, 0.091]$ and $[f_0, 0.116]$ for $f_0 = 10^{-4}$, $10^{-3}$, $10^{-2}$ and $3\times10^{-2}$. Unlike the $NRMSE$, whose optimum is $s$, this error metric carries no noise term: It vanishes only for an exact recovery and grows with the noise level for an optimal fit, and compares different functional formulations, independently of their number of parameters, to the ground truth over the probed region. However, it does not assess whether enough data are available to  recover the ground truth in a range beyond the experimentally observed one, as this would not be a fair evaluation due to the (un-)restricted behavior of the different functional formulations outside of the calibration range. Additionally, since its definition requires a known ground truth, it can only be computed for virtual experiments.

\subsection[Known functional form]{Known functional form}
\label{sec:known_form}

With the functional form known and $f_0$ and $\sigma_{\mathrm{intact}}$ fixed, the problem reduces to identifying the conductivity evolution law; for the case of a single coefficient $m$, the Fisher information of Eq. \eqref{eq:fisher} becomes a scalar. Section \ref{sec:fisher} then predicts an estimate centred on the truth with a standard deviation equal to the Cram\'er--Rao bound $\delta_m$, scaling linearly with the noise level $s$. Section \ref{sec:exp2} tests the scaling over five noise levels and Section \ref{sec:exp5} the bound itself over one hundred realizations.

\subsubsection{Robustness to measurement noise}
\label{sec:exp2}

This section demonstrates the feasibility of the presented framework and quantifies the impact of measurement noise, as expected of experimental measurements, on the fitting quality. Homoscedastic Gaussian noise of standard deviation $s\,\bar{R}$, where $\bar{R}$ is the mean of the noiseless reference resistance curve over the load path, is added to the noiseless reference curves. Since $s\,\bar{R}$ is constant while $R$ rises, the low-porosity part of the curve is the noisiest in relative terms. This way, and as most material points feature low porosity values, we ensure the noise will have a representative effect on the quality of the fitting. 

\paragraph{\textbf{Setup}} Five relative noise levels $s \in \{10^{-3}, 10^{-2}, 3\times10^{-2}, 10^{-1}, 2\times10^{-1}\}$, with three realizations each, are applied to the curves of $m \in \{2, 5, 80, 100\}$, and one fit is run per curve (settings in \ref{app:exp2}).

\paragraph{\textbf{Results}} Overall, the framework successfully recovered the ground truth exponents across the different coefficient values $m$ and noise levels (Table \ref{tab:exp2_recovery}). The mean recovered exponent resembles the truth at every noise level. The standard deviation around the mean of the recovered exponent grows in proportion to the noise level (Figures \ref{fig:exp2_coeff} and \ref{fig:exp2_lawdev}) and a different behavior is observed between the large ($m=80$ and $m=100$) and the small ($m=2$ and $m=5$) exponents. For the former, the standard deviation remains up to two orders of magnitude smaller than $m$ throughout, reaching $ 0.40$ at $m = 80$ and $s = 0.2$. As expected, $NRMSE \simeq s$ and the recovered law deviates from the truth by less than the applied noise at every level, with $d_{\seff} = (3.7 \pm 1.9)\times10^{-2}$ at $s = 0.2$ at $m = 80$. Scaled linearly in $s$, the Cram\'er--Rao bound of Section \ref{sec:fisher} on $\Rtot$ gives $\delta_m/m$ from $1.2\times10^{-5}$ ($m = 100$, $s = 10^{-3}$) to $0.57$ ($m = 2$, $s = 0.2$), drawn as bands in Figure \ref{fig:exp2_coeff}; for $m = 80$, $\delta_m = 4.55\times10^{-3}$ at $s = 3\times10^{-3}$ becomes $1.5\times10^{-3}$ to $0.30$ over the five levels. Over all twenty pairs $(m, s)$, the sample standard deviations of Table \ref{tab:exp2_recovery} lie between $0.5$ and $1.8$ times $\delta_m$, inside the $95\%$ range $0.16$ to $1.92$ of a standard deviation estimated from three realizations. This confirms the linear growth in $s$ and the ordering in $m$, albeit more realizations would be required to test the bound itself, which Section \ref{sec:exp5} does with one hundred. The largest ratio, $1.8$ for $m = 2$ and $m = 5$ at $s = 0.2$, occurs where $\delta_m/m > 0.2$ and the linearization behind the bound is least accurate. An exemplary trajectory of $\Tilde{m}$ during the optimization is depicted in Figure \ref{fig:exp2_traj}.

For the smaller exponents, the noise carries a comparable signal to that of the actual resistance, such that the true coefficient can no longer be exactly determined, even though $NRMSE \simeq s$ still holds generally. For $m=5$, $\Tilde{m}=5.000$ and $5.006$ are recovered with a scatter of $0.0045$ and $0.034$ at the two lowest noise levels, respectively, deviating further to $\Tilde{m}=5.17$ at $s=0.2$, with a scatter of $2.02$, about $40\%$ of the true coefficient. For $m = 2$, a similar scenario can be observed. The exponent is recovered within $0.4\%$ at $s \le 10^{-2}$, but its scatter increases to $2.01$ at $s = 0.2$, comparable to $m$ itself. Moreover, the recovered mean values start deviating from $m=2$ with $s>10^{-2}$, going up to a relative deviation of $11\%$ for $s=0.2$. Nevertheless, even considering these drifts for the higher noise levels and small exponents, 3 realizations per noise level are sufficient to recover the approximate ground truth across all experiments.

\begin{table}[H]
  \centering
  \caption{Coefficient recovery under homoscedastic Gaussian noise of relative level $s$, three realizations per level, one fit per curve. Each entry is the mean over the three realizations followed by their sample standard deviation ($n = 3$). $NRMSE$ and law deviation $d_{\seff}$ are defined in Section \ref{sec:femu_performance}.}
  \label{tab:exp2_recovery}
  \begin{tabular}{clccc}
    \hline
    case & $s$ &  $\Tilde{m}$ & $NRMSE$ & $d_{\seff}$ \\
    \hline
    $m = 2$ & $10^{-3}$ & $2.0019 \pm 0.0046$ &
    $(9.8 \pm 1.4)\times10^{-4}$ & $(5.0 \pm 1.7)\times10^{-4}$ \\
     & $10^{-2}$ & $2.008 \pm 0.033$ &
    $(8.5 \pm 1.4)\times10^{-3}$ & $(3.2 \pm 1.5)\times10^{-3}$ \\
     & $3\times10^{-2}$ & $1.863 \pm 0.125$ &
    $(3.1 \pm 0.88)\times10^{-2}$ & $(1.7 \pm 1.6)\times10^{-2}$ \\
     & $10^{-1}$ & $1.855 \pm 0.605$ &
    $(1.0 \pm 0.096)\times10^{-1}$ & $(5.3 \pm 4.9)\times10^{-2}$ \\
     & $2\times10^{-1}$ & $2.21 \pm 2.01$ &
    $(2.0 \pm 0.20)\times10^{-1}$ & $(1.9 \pm 1.0)\times10^{-1}$ \\
    \hline
    $m = 5$ & $10^{-3}$ & $5.0000 \pm 0.0045$ &
    $(9.9 \pm 1.4)\times10^{-4}$ &
    $(4.1 \pm 2.2)\times10^{-4}$ \\
     & $10^{-2}$ & $5.006 \pm 0.034$ &
    $(8.5 \pm 1.4)\times10^{-3}$ &
    $(3.3 \pm 1.5)\times10^{-3}$ \\
     & $3\times10^{-2}$ & $4.863 \pm 0.124$ &
    $(3.1 \pm 0.88)\times10^{-2}$ & $(1.7 \pm 1.5)\times10^{-2}$ \\
     & $10^{-1}$ & $4.839 \pm 0.624$ &
    $(1.0 \pm 0.096)\times10^{-1}$ & $(5.4 \pm 5.2)\times10^{-2}$ \\
     & $2\times10^{-1}$ & $5.17 \pm 2.02$ &
    $(2.0 \pm 0.20)\times10^{-1}$ & $(1.9 \pm 1.1)\times10^{-1}$ \\
    \hline
    $m = 80$ & $10^{-3}$ & $80.0004 \pm 0.0011$ &
    $(1.1 \pm 0.13)\times10^{-3}$ & $(8.5 \pm 9.7)\times10^{-5}$ \\
     & $10^{-2}$ & $79.989 \pm 0.019$ &
    $(9.3 \pm 0.31)\times10^{-3}$ & $(1.7 \pm 1.9)\times10^{-3}$ \\
     & $3\times10^{-2}$ & $80.012 \pm 0.027$ &
    $(2.7 \pm 0.17)\times10^{-2}$ & $(3.0 \pm 0.96)\times10^{-3}$ \\
     & $10^{-1}$ & $80.118 \pm 0.145$ &
    $(1.00 \pm 0.030)\times10^{-1}$ & $(1.6 \pm 1.5)\times10^{-2}$ \\
     & $2\times10^{-1}$ & $79.972 \pm 0.397$ &
    $(1.6 \pm 0.18)\times10^{-1}$ & $(3.7 \pm 1.9)\times10^{-2}$ \\
    \hline
    $m = 100$ & $10^{-3}$ & $99.9998 \pm 0.0006$ &
    $(9.9 \pm 1.3)\times10^{-4}$ & $(5.5 \pm 4.9)\times10^{-5}$ \\
     & $10^{-2}$ & $100.002 \pm 0.013$ &
    $(8.4 \pm 1.5)\times10^{-3}$ & $(1.3 \pm 0.23)\times10^{-3}$ \\
     & $3\times10^{-2}$ & $99.974 \pm 0.018$ &
    $(3.1 \pm 0.85)\times10^{-2}$ & $(3.2 \pm 2.2)\times10^{-3}$ \\
     & $10^{-1}$ & $99.980 \pm 0.118$ &
    $(1.0 \pm 0.094)\times10^{-1}$ & $(1.1 \pm 0.48)\times10^{-2}$ \\
     & $2\times10^{-1}$ & $99.989 \pm 0.285$ &
    $(2.0 \pm 0.26)\times10^{-1}$ & $(2.6 \pm 1.5)\times10^{-2}$ \\
    \hline
  \end{tabular}
\end{table}

\subsubsection{Uncertainty quantification of the identified law}
\label{sec:exp5}

This section quantifies the uncertainty of the parameter estimate and whether that uncertainty can be predicted from a single fit without repeating it. The constitutive formulation and the starting value are therefore fixed, at $\seff/\sigma_{\mathrm{intact}} = (1-f)^{m}$ with truth $m = 80$ and start $\Tilde{m}_0 = 20$, and the identification is repeated over $100$ independent noise realizations at $s = 3\times10^{-3}$.

\paragraph{\textbf{Setup}} One fit is run per noise realization, and the Adam optimizer is used with the settings of \ref{app:exp5}. This way, the spread of the ensemble only carries the noise and is not affected by the initialization. Nonetheless, since experimentally obtaining 100 curves is hardly feasible, we show that a first-order estimate of that spread can be directly obtained from a single run. 

Consider a resistance curve discretized into $N$ timesteps,
each carrying noise of standard deviation $s\,\bar{R}$, and let
$\partial R_k / \partial m$ be the sensitivity of the point at $t=t_k$ of the fitted curve
to the exponent, which automatic differentiation returns at the
converged fit. Propagating the noise through the stationarity of
Eq. \eqref{eq:femu_objective} (the $1\times1$ case of the Fisher information of Eq. \eqref{eq:fisher}; derivation in \ref{app:linearised_uncertainty}) gives the standard deviation of the recovered exponent as
\begin{equation}
  \delta_m = \frac{s\,\bar{R}}
  {\left\lVert \partial R / \partial m \right\rVert} ,
  \qquad
  \left\lVert \partial R / \partial m \right\rVert
  = \left[ \sum_{k=1}^{N}
  \left( \frac{\partial R_k}{\partial m} \right)^{2}
  \right]^{1/2}.
  \label{eq:linearised_sigma}
\end{equation}

By Section \ref{sec:fisher}, $\delta_m$ is the Cram\'er--Rao bound of the exponent, i.e., an exponent to which the resistance curve responds strongly is not sensitive to noise, and, thus, a finer discretization of the curve ultimately shrinks the uncertainty. Also, since the estimate is first-order, it costs one gradient evaluation at the converged fit rather than a repetition of the identification.

\begin{figure}[H]
  \centering
  \begin{subfigure}{0.48\linewidth}
    \centering
    \includegraphics[width=\linewidth]{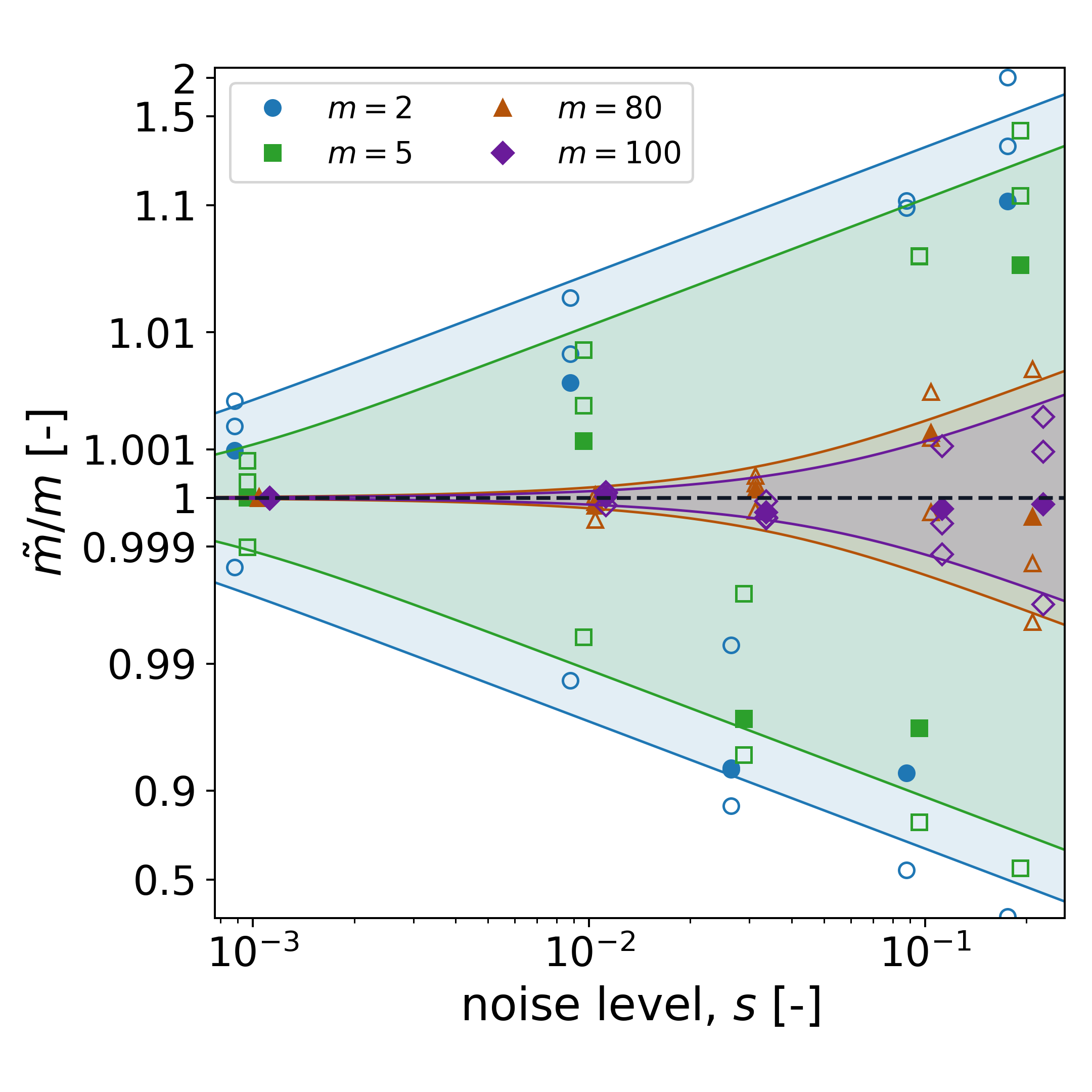}
    \caption{}
    \label{fig:exp2_coeff}
  \end{subfigure}
  \hfill
  \begin{subfigure}{0.48\linewidth}
    \centering
    \includegraphics[width=\linewidth]{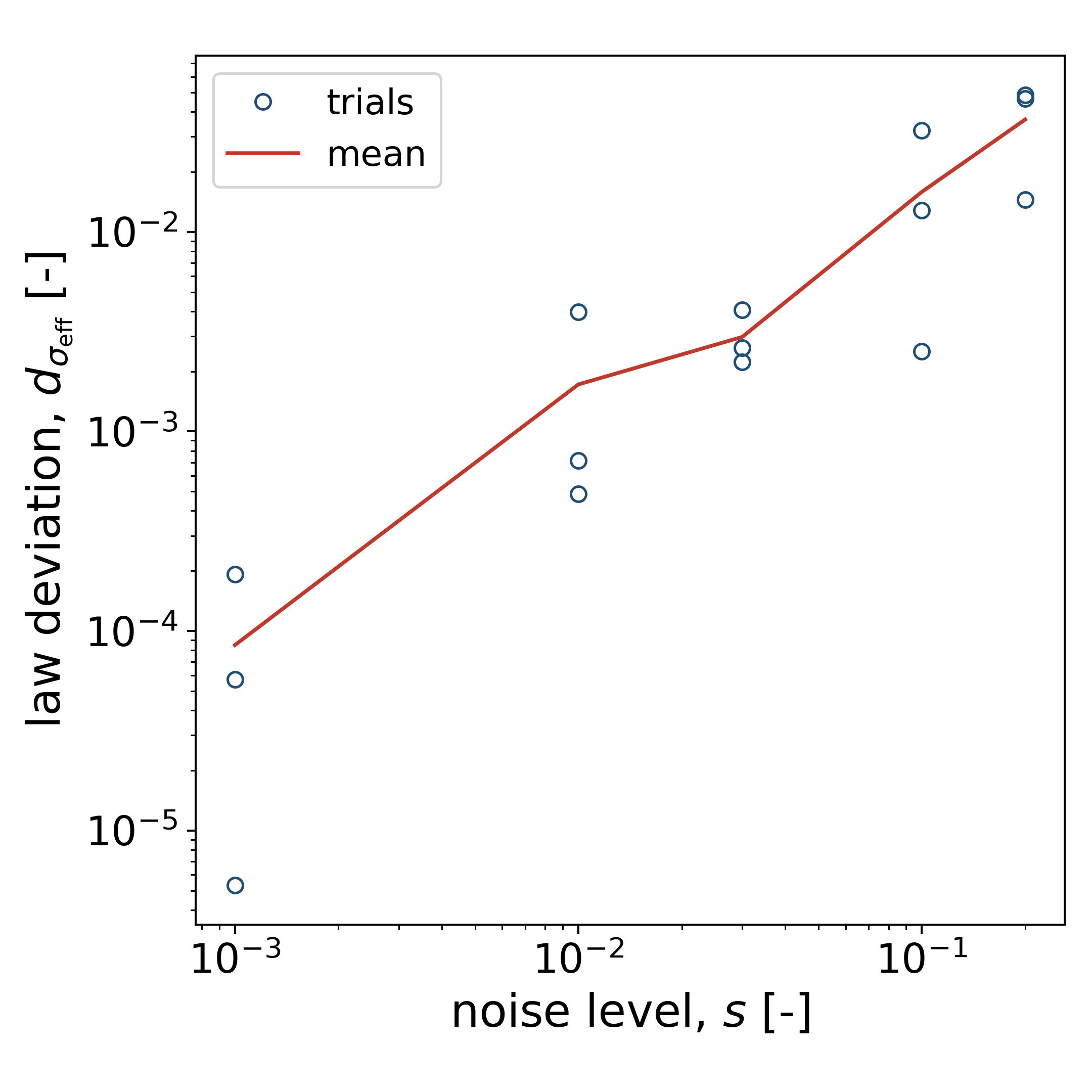}
    \caption{}
    \label{fig:exp2_lawdev}
  \end{subfigure}
  \\[0.6em]
  \begin{subfigure}{0.48\linewidth}
    \centering
    \includegraphics[width=\linewidth]{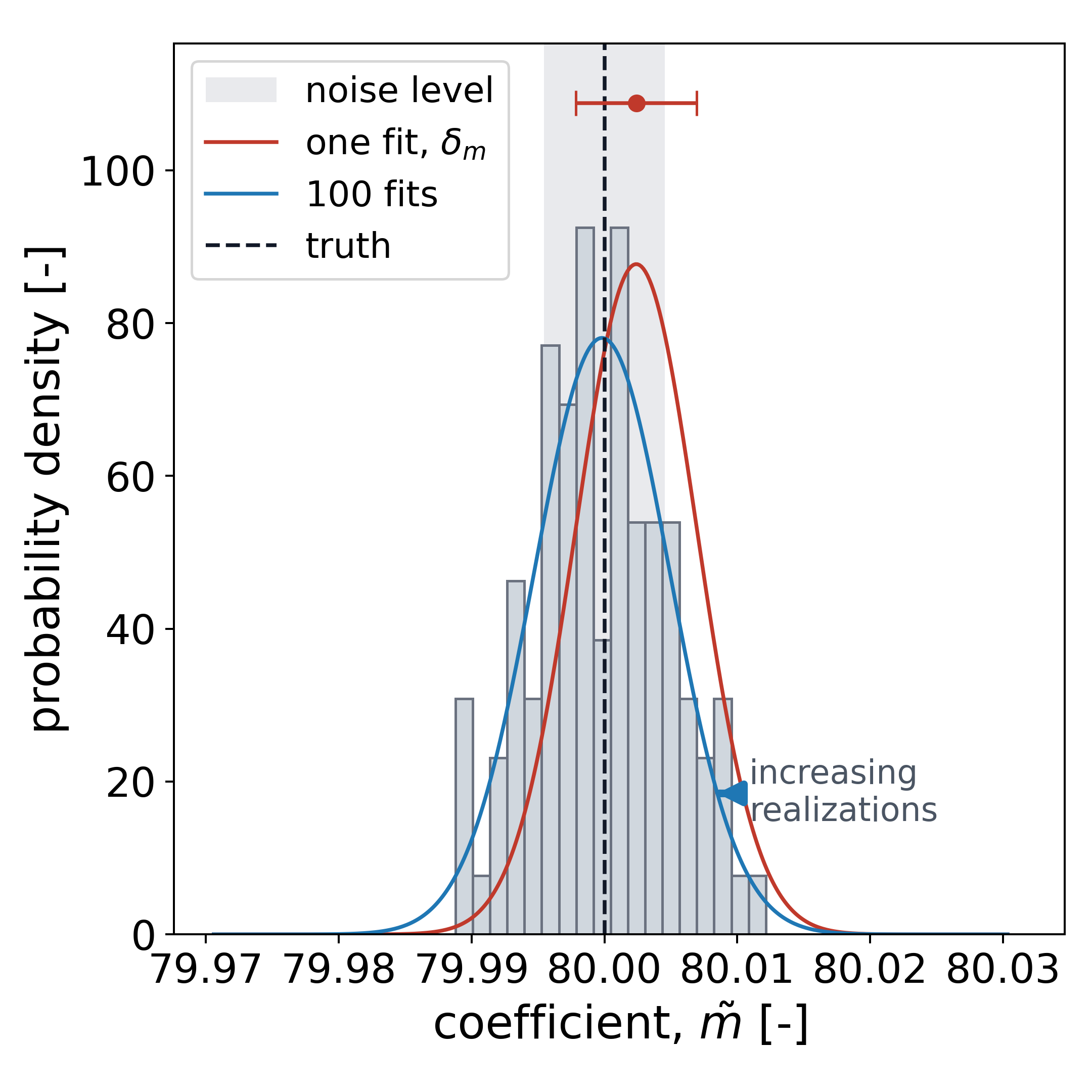}
    \caption{}
    \label{fig:exp5_hist}
  \end{subfigure}
  \hfill
  \begin{subfigure}{0.48\linewidth}
    \centering
    \includegraphics[width=\linewidth]{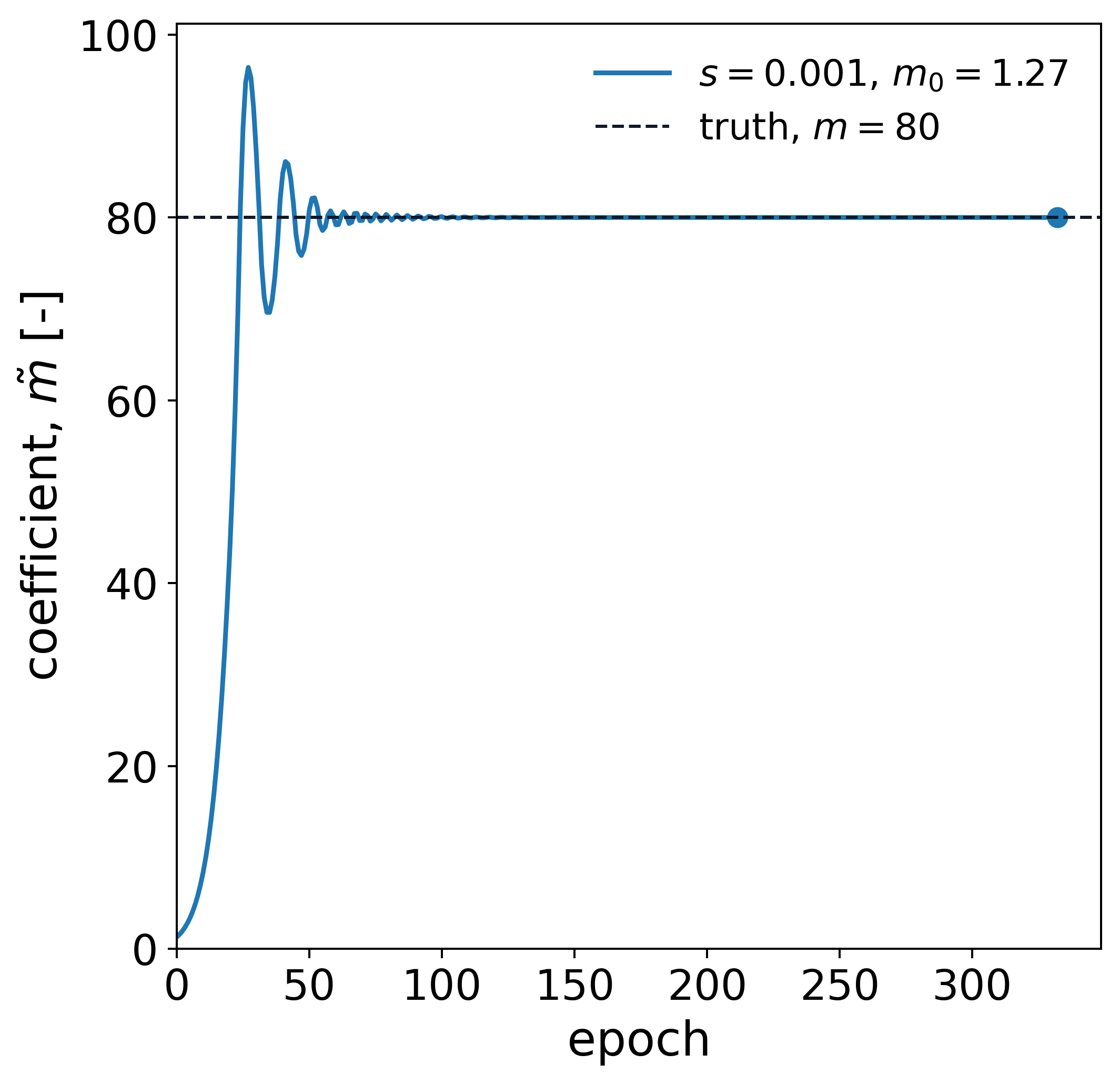}
    \caption{}
    \label{fig:exp2_traj}
  \end{subfigure}
  \caption{Fitting performance: (a) recovered exponent relative to the truth, $\Tilde{m}/m$, versus noise level for $m \in \{2, 5, 80, 100\}$, three realizations per level (open markers) and their mean (filled markers), with the Cram\'er--Rao band $1 \pm \delta_m/m$ of each exponent (shaded, same colour) and the truth as the dashed line; the vertical axis is linear within $10^{-3}$ of the truth and logarithmic beyond; (b) law deviation over the dissipation interval $[f_{\mathrm{d}}^{-}, f_{\mathrm{d}}^{+}] = [0.030, 0.115]$ versus noise level, $m = 80$; (c) uncertainty quantification of Section \ref{sec:exp5}: the $100$ recovered exponents as a histogram, against a single fit, that one measured curve could deliver, shown as \textit{a posteriori} Gaussian distribution with $\delta_m$ (Eq. \eqref{eq:linearised_sigma}) as standard deviation; the truth is the dashed line; (d) recovered exponent versus epoch for one fit at $m = 80$, with the ground truth as the dashed line.}
  \label{fig:exp2_noise}
\end{figure}

\paragraph{\textbf{Results}} Overall, all $100$ fits converge to exponents in the $[79.989,\, 80.012]$ range in $208$ to $341$ epochs from an allowed 600 epoch maximum. The sample standard deviation of the one hundred exponents is $5.1\times10^{-3}$, corresponding to $0.006\%$ of the truth, and the ensemble mean recovers the generating ground truth $m=80$ (Figure \ref{fig:exp5_hist}). The linearized prediction of Eq. \eqref{eq:linearised_sigma}, evaluated at a single fit, gives $\delta_m = 4.5\times10^{-3}$, i.e., approximately the measured scatter and the Cram\'er--Rao bound $\delta_m = 4.55\times10^{-3}$ that Section \ref{sec:fisher} predicts at the truth on NT6 at $s = 3\times10^{-3}$, and $63\%$ of the fits lie within $\delta_m$ of the truth, in line with the $68\%$ standard deviation interval expected of a Gaussian distribution. The recovered laws reach $d_{\seff} = 4.5\times10^{-4}$ at the median and $1.5\times10^{-3}$ at most.

Looking into the spread over the ensemble, we report that the $5$--$95\%$ band widens from $5.0\times10^{-4}$ at $f = 0.030$ to $2.0\times10^{-3}$ at $f = 0.115$, the upper end of the dissipation interval. As anticipated, its width follows the closed-form sensitivity $\frac{\delta \seff}{\seff}=|\ln(1-f)|\,\delta_m$ of the power law ground truth here employed, effectively showing that the ensemble spread can be fully explained by first-order error propagation. The $\delta_m$ of a single fit is, thus, a valid uncertainty statement for the identified law (\ref{app:linearised_uncertainty}), obtained without repeating the identification.

\subsection{Unknown functional form}
\label{sec:exp3}

While previously the conductivity decay model was known \textit{a priori}, herein that assumption is relaxed and the functional form is withheld. By Section \ref{sec:closed_form_sensitivity}, the resistance informs an unknown law only within the dissipation interval of the specimen (Table \ref{tab:probed_range}), and there only through dissipation-weighted averages, so that a parameterization with many free parameters is determined largely by their interplay rather than by the data. Four candidate classes are fitted to noisy realizations of a reference curve with $m = 80$: two analytical families and two neural network formulations. The former are given by:
\begin{itemize}
    \item The variable-exponent law of Section \ref{sec:sigma_law}, $\seff/\sigma_{\mathrm{intact}} = (1-f)^{a+bf}$, which contains the ground truth at $(a, b) = (80, 0)$;
    \item A Bruggeman-percolation model \citep{Bruggeman1935, Kirkpatrick1973}
    \begin{equation}
      \frac{\seff}{\sigma_{\mathrm{intact}}}
      = \langle1 - f/f_{\mathrm{p}}\rangle_{+}^{t} ,
      \label{eq:bruggeman_percolation}
    \end{equation}
    enforcing zero conductivity from the percolation threshold $f_{\mathrm{p}}$ onward with the Macauley brackets ${\langle\cdot\rangle_+=\max(0,\cdot)}$. The ground truth is recovered for $(t, f_{\mathrm{p}})=(80,1)$.
\end{itemize}
Machine-learned models are also tested, represented by a purely data-driven, unconstrained neural network and a monotonic-by-construction network, respectively:
\begin{itemize}
    \item A feed-forward, fully connected neural network with $1153$ free parameters,
    distributed over 2 hidden layers of width $32$ with hyperbolic
    tangent activations and a linear output. Before the first layer, the porosity input is min–max scaled to [-1, 1] over the porosity range of the specimen, and the output is read as $\log\left(\seff/\sigma_{\mathrm{intact}}\right)$ to ensure a positive conductivity as required by the electrical solve;

    \item The monotonicity-enforcing network carries the same two hidden layers of
    width $32$, with softplus activations instead and one additional non-negative scalar, $c$, comprising $1154$ parameters in total. Its output $\mathcal{N}$ is not the conductivity but the negative derivative of its logarithm, read through a softplus and integrated to obtain the conductivity law as
    \begin{equation}
      \log\frac{\seff}{\sigma_{\mathrm{intact}}}
      = -c - \int_{f_{\min}}^{f}
        \mathrm{softplus}\!\left(\mathcal{N}(f')\right) \mathrm{d}f' ,
      \label{eq:monotone_network}
    \end{equation}
    where $\mathrm{softplus}(x) = \ln(1 + \exp x)$ keeps the integrand positive, so that the law can only decay, and $c \ge 0$ holds the ratio at or below the intact value at $f_{\min}$. The integral is evaluated in the normalized coordinate by
    $16$-point Gauss-Legendre quadrature. This ensures the conductivity be decreasing in $f$ without restricting its evolution.
\end{itemize}

\paragraph{\textbf{Setup}} Each candidate is fitted to the three realizations per noise level of Section \ref{sec:exp2} at $m = 80$, from one random start shared by every level and realization (settings in \ref{app:exp3}).

\paragraph{\textbf{Results}} Table \ref{tab:exp3_candidates} reports both quality measures per candidate and noise level, and Figure \ref{fig:exp3_resistance} plots the fitted resistance curves at $s = 3\times10^{-2}$. Two observations follow. First, the curve misfit alone does not discriminate the candidates. The monotonicity-enforcing network reaches $NRMSE \simeq s$, at every level, whereas the variable-exponent family and the unconstrained network do so from $s = 10^{-2}$ upward and stop at $1.6$--$1.8\,s$ at $s = 10^{-3}$ within the budget of \ref{app:exp3}, where the truth itself scores $0.89$--$1.01\,s$ on the same data. The Bruggeman-percolation family, in turn, converges no lower than $NRMSE = 0.15$ at any noise level: Its two coefficients are searched without bounds and the family admits the truth at $(f_{\mathrm{p}}, t) = (1, 80)$, yet all fifteen fits settle at $\Tilde{f}_{\mathrm{p}} = 0.180 \pm 0.007$ and $\Tilde{t} = 11.6 \pm 0.6$, a threshold just above the largest probed porosity, $f = 0.140$, below which the Macauley cutoff returns no gradient. The plateau therefore marks the minimum this parameterization is drawn to, and not a functional form the data exclude.

Second, the law deviation orders the candidate classes differently from the curve misfit. The variable-exponent law, which contains the truth, follows it to $1.0\%$ at $s \le 10^{-2}$ and $6.6$--$10.1\%$ above, and the monotonicity-enforcing network to $7.3\%$ at the lowest noise level and $90.8\%$ at the highest. The Bruggeman form stays near $86\%$ at every noise level, and the unconstrained network above $146\%$, although it reaches the $NRMSE \simeq s$ from $s = 10^{-2}$ upward. This is consistent with Section \ref{sec:closed_form_sensitivity}: each point of the curve constrains only a dissipation-weighted average of the law, so a flexible parameterization can reproduce the curve with a law far from the truth, and the monotonicity constraint removes most of that freedom.

The variable-exponent figures differ by where the fit stops along a flat direction of the objective, rather than by the noise. The Fisher information of Section \ref{sec:fisher} predicts this direction: at the truth $(a, b) = (80, 0)$, its near-null eigenvector has slope $\mathrm{d}b/\mathrm{d}a = -13.1$, i.e., the data fix the exponent $a + bf$ near $f = 1/13.1 = 0.076$, and leave $a$ and $b$ free to compensate one another along it. At $s \le 10^{-2}$, the fits stop near their start, at $\Tilde{b} \approx 2.1$, and at higher noise at $\Tilde{b} = 12$--$23$. In both cases they lie on the predicted direction: the line from the truth to each fit has an average slope of $-13.4$ and $-14.1$, respectively, against the predicted $-13.1$. 

\begin{table}[H]
  \centering
  \caption{Recovery with the functional form withheld, under noise level $s$, three seeded realizations per level and one random start per candidate law, shared by every level and noise realization. Each entry is the mean over the three realizations followed by their sample standard deviation ($n = 3$). Variable exponent and unconstrained network at $s \le 10^{-2}$ with the settings of \ref{app:exp3}.}
  \label{tab:exp3_candidates}
  \begin{tabular}{clcc}
    \hline
    candidate (\#parameters) & $s$ & $NRMSE$ & $d_{\seff}$ \\
    \hline
    variable exponent ($2$) & $10^{-3}$ &
    $(1.70 \pm 0.10)\times10^{-3}$ & $(9.99 \pm 0.16)\times10^{-3}$ \\
     & $10^{-2}$ & $(1.06 \pm 0.19)\times10^{-2}$ & $(1.02 \pm 0.32)\times10^{-2}$ \\
     & $3\times10^{-2}$ &  $(3.06 \pm 0.14)\times10^{-2}$ & $(6.61 \pm 0.02)\times10^{-2}$ \\
     & $10^{-1}$ & $(9.11 \pm 0.71)\times10^{-2}$ & $(6.99 \pm 0.97)\times10^{-2}$ \\
     & $2\times10^{-1}$ & $(1.90 \pm 0.13)\times10^{-1}$ & $(1.01 \pm 0.03)\times10^{-1}$ \\
    \hline
    Bruggeman percolation ($2$) & $10^{-3}$ &
    $(1.58 \pm 0.02)\times10^{-1}$ & $(8.63 \pm 0.05)\times10^{-1}$ \\
     & $10^{-2}$ & $(1.49 \pm 0.07)\times10^{-1}$ & $(8.29 \pm 0.17)\times10^{-1}$ \\
     & $3\times10^{-2}$ &  $(1.71 \pm 0.07)\times10^{-1}$ & $(8.76 \pm 0.12)\times10^{-1}$ \\
     & $10^{-1}$ &  $(1.78 \pm 0.10)\times10^{-1}$ & $(8.81 \pm 0.22)\times10^{-1}$ \\
     & $2\times10^{-1}$ & $(2.44 \pm 0.02)\times10^{-1}$ & $(8.71 \pm 0.21)\times10^{-1}$ \\
    \hline
    unconstrained network ($1153$) & $10^{-3}$ &
    $(1.63 \pm 0.07)\times10^{-3}$ & $1.53 \pm 0.01$ \\
     & $10^{-2}$ & $(9.47 \pm 1.96)\times10^{-3}$ & $1.47 \pm 0.09$ \\
     & $3\times10^{-2}$ &  $(2.44 \pm 0.59)\times10^{-2}$ & $6.95 \pm 2.58$ \\
     & $10^{-1}$ &  $(7.85 \pm 0.36)\times10^{-2}$ & $4.94 \pm 2.91$ \\
     & $2\times10^{-1}$ &  $(1.71 \pm 0.24)\times10^{-1}$ & $3.97 \pm 3.86$ \\
    \hline
    monotonicity-enforcing network ($1154$) & $10^{-3}$ &
    $(1.00 \pm 0.10)\times10^{-3}$ & $(7.28 \pm 0.93)\times10^{-2}$ \\
     & $10^{-2}$ &  $(1.01 \pm 0.20)\times10^{-2}$ & $(1.11 \pm 0.72)\times10^{-1}$ \\
     & $3\times10^{-2}$ &  $(2.51 \pm 0.06)\times10^{-2}$ & $(1.02 \pm 0.64)\times10^{-1}$ \\
     & $10^{-1}$ &  $(8.99 \pm 0.80)\times10^{-2}$ & $(2.66 \pm 2.08)\times10^{-1}$ \\
     & $2\times10^{-1}$ &  $(1.84 \pm 0.17)\times10^{-1}$ & $(9.08 \pm 7.77)\times10^{-1}$ \\
    \hline
  \end{tabular}
\end{table}

\subsection[Compensating parameter pairs]{Compensating parameter pairs}
\label{sec:nonidentifiable}

The Fisher information of Section \ref{sec:fisher} predicts that two unknowns whose sensitivity columns are nearly collinear compensate along a valley of the objective, and for the pair $(m, \sigma_{\mathrm{intact}})$ it predicts the slope of that valley from a single forward solve at the truth. Section \ref{sec:exp4} verifies this trade-off. 
Additionally, the initial porosity enters through the mechanical solve and is held fixed in Section \ref{sec:identifiability}, so how its identification trades with that of the law is examined empirically in Sections \ref{sec:exp6} and \ref{sec:exp7}.

\subsubsection{Releasing the intact conductivity}
\label{sec:exp4}

In this section, the intact conductivity $\sigma_{\mathrm{intact}}$ is added as a second unknown. The goal is now to identify the constitutive behavior, as in Section \ref{sec:exp2}, together with its magnitude. In this section, we assume the constitutive model formulation to be known.

\paragraph{\textbf{Setup}} The noisy NT6 curves of Section \ref{sec:exp2} at $m = 80$ are fitted from $50$ random starts each with L-BFGS (settings in \ref{app:exp4}). A fit is admissible if it reproduces its data to within the noise, $NRMSE \le 1.5\,s$, and the three fits of lowest $NRMSE$ per level are reported, their law deviation being evaluated only afterwards.

\begin{figure}[H]
  \centering
  \includegraphics[width=0.6\linewidth]{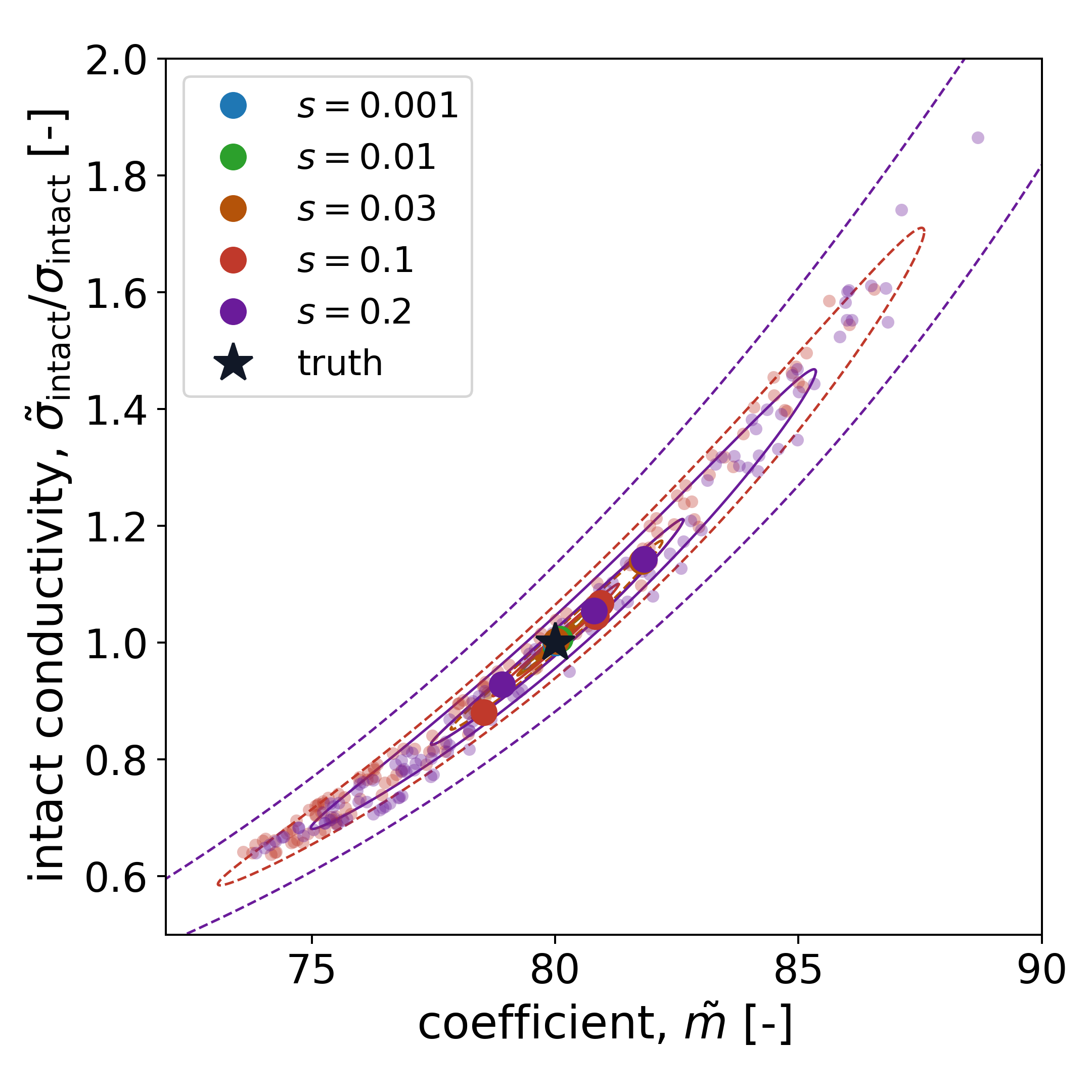}
  \caption{Recovered $(\Tilde{m}, \Tilde{\sigma}_{\mathrm{intact}})$ pairs of the admissible fits (small markers) at the five noise levels, all reaching $NRMSE \le 1.5\,s$, with the three lowest-$NRMSE$ fits of every level as large markers. Solid lines: $1\sigma$ and $2\sigma$ Cram\'er--Rao ellipses of Section \ref{sec:fisher}; dashed lines: linearized admissible region, $NRMSE \le 1.5\,s$, in the color of each noise level; the regions of $s \le 10^{-2}$ are hidden under the star.}
  \label{fig:exp4_pair}
\end{figure}

\paragraph{\textbf{Results}} Every start reaches $NRMSE \le 1.23\,s$ for $s \le 10^{-2}$, and the $50$ starts of each curve end on one pair, their $\Tilde{m}$ within $0.002$ of each other. 
All admissible $(\Tilde{m}, \Tilde{\sigma}_{\mathrm{intact}})$ pairs are shown in Figure \ref{fig:exp4_pair}. For $s \le 10^{-2}$, the recovered values match the truth. We also observe that those of $s \ge 3\times10^{-2}$ populate a single one-dimensional valley, independent of the noise level, such that an increase in the intact conductivity is compensated by a steeper decay, i.e., the higher $\Tilde{\sigma}_{\mathrm{intact}}$, the larger the value of $\Tilde{m}$. The resistance responds almost identically to $m$ and to $\ln\sigma_{\mathrm{intact}}$, leading to the valley predicted in Section \ref{sec:fisher}, obtained from a single forward solve at the truth. The admissible pairs of $s \ge 3\times10^{-2}$ align on a straight line in $(\Tilde{m}, \log \Tilde{\sigma}_{\mathrm{intact}})$ with $R^2 = 0.988$,
also aligned with the Cram\'er--Rao ellipses of Section \ref{sec:fisher}, drawn for each noise level in Figure \ref{fig:exp4_pair}. 
Over the load path, the dissipation-weighted mean of $-\ln(1-f)$ rises from
$0.030$ to $0.079$ as the notch localizes the porosity, separating $m$ from $\sigma_{\mathrm{intact}}$ and giving the valley a finite width. Note that a specimen whose dissipation covers a wider porosity range would narrow the valley.

To first order, the admissibility criterion $NRMSE \le 1.5\,s$ over $N$ steps corresponds to the dashed lines in Figure \ref{fig:exp4_pair}. 
We observe that all admissible pairs of $s \le 10^{-2}$ and most of $s \ge 3\times10^{-2}$, i.e., $95\%$, fall inside the admissible region of their noise level. The three fits of lowest $NRMSE$ per level, selected without reference to the truth, lie on that valley (Figure \ref{fig:exp4_pair}): Their exponents fall within $2.3\%$ of the true value and their intact conductivities within $15\%$ of it (Table \ref{tab:exp4_best}), with $d_{\seff}$ at most $8.6\%$ up to the harshest noise level $s = 0.2$. At $s = 3\times10^{-2}$, the lowest-residual fit returns $(80.02,\, 1.003)$ and a law within $2.4\times10^{-3}$ of the truth. At $s \le 10^{-2}$, the best fit of each realization returns $\Tilde{m} \in [79.88, 80.17]$ and $\Tilde{\sigma}_{\mathrm{intact}}/\sigma_{\mathrm{intact}} \in [0.991, 1.011]$, with $d_{\seff} \le 9.8\times10^{-3}$.

\subsubsection{Releasing the initial porosity}
\label{sec:exp6}

Thus far, the previous sections assume the initial porosity $f_0$ to be fixed and known. Although it can be measured experimentally, it is, generally, not better known \textit{a priori} than the conductivity law: In reality, it depends on the manufacturing conditions and varies between materials. This section therefore seeks to identify $f_0$ jointly with the constitutive behavior, with the functional form of the law fixed so that the added difficulty is attributable to the extra unknown alone. Specifically, we want to assess whether the resistance history suffices to clearly identify the two unknowns at the same time. An initial porosity that is too high and a law that degrades too slowly or vice-versa may offset one another. 
Importantly, we still assume a homogeneous porosity distribution within the specimen for this section. 

\paragraph{\textbf{Setup}} With $f_0$ unknown, each parameter update changes the mechanical solution, so the coupled forward problem is re-solved inside the optimization loop (cf. Figure \ref{fig:method_overview}). Curves generated at $f_0 \in \{10^{-4}, 10^{-3}, 10^{-2}, 3\times10^{-2}\}$ with noise $s \in \{3\times10^{-2}, 10^{-1}, 2\times10^{-1}\}$ are fitted from random starts of $(\Tilde{m}, \Tilde{f}_0)$, and the fit of lowest $NRMSE$ is reported per case (settings in \ref{app:exp6}).

\paragraph{\textbf{Results}} The results are listed in Table \ref{tab:exp6_recovery}, where we observe that the $NRMSE$ increases both with increasing noise level and with increasing $f_0$. For $f_0 \le 10^{-3}$, the exponent ends within $1\%$ of the truth at the two lower noise levels, and the initial porosity within a factor of $1.4$ of its generating value. Interestingly, we observe that a porosity recovered up to a factor of 4.6 away from its generating value still reproduces the curve to $NRMSE\approx s$, provided the exponent adjusts with it: At $(f_0, s) = (10^{-4}, 0.2)$ the reported porosity is approximately 4.6 times above the truth and the exponent still within $0.7\%$ of it (Figure \ref{fig:exp6_case_low_f0}), and at $(10^{-3}, 0.2)$ it is approximately one order of magnitude below the target but with the exponent within $2.7\%$ of its target. In fact, $NRMSE\approx s$ is independent of $s$ or $f_0$ (with the exception of $(3\times10^{-2}, 3\times10^{-2})$ as mentioned below), thereby confirming that a higher initial porosity and a slower law degradation or vice-versa may reproduce the same curve, similarly to the interplay of $m$ and $\sigma_{\mathrm{intact}}$ in Section \ref{sec:exp4}. The two unknowns are, however, not equally determined for all cases considered. At the reference porosity of the previous sections, $f_0 = 3\times10^{-2}$, the reported exponents drift to $71.6$, $76.9$ and $83.5$ for the noise levels $3\times10^{-2},\,10^{-1},\, 2\times10^{-1}$, respectively. In particular, in the first case, the residual sits at about $3\,s$, being the only reported fit that does not overlap with its own measured data (Figure \ref{fig:exp6_case_high_f0}). 
The corresponding trajectory is shown in Figure \ref{fig:exp6_single_path}, displaying oscillations in the parameter space, which indicates an ill-conditioned objective function close to its minimum and possibly an insufficient number of iterations.

\begin{table}[H]
  \centering
  \caption{Recovery of the exponent $m$ and the initial porosity $f_0$, with data generated by
  the ground truth $\seff/\sigma_{\mathrm{intact}} = (1-f)^{80}$. The fit with the lowest $NRMSE$ is reported per case.}
  \label{tab:exp6_recovery}
  \begin{tabular}{cccccccc}
    \hline
    $f_0$ & $s$ & $\Tilde{m}$ & $\Delta m / m$ (\%) &
    $\Tilde{f}_0$ & $\log_{10}(\Tilde{f}_0/f_0)$ &
    $NRMSE$ & $d_{\seff}$ \\
    \hline
    $10^{-4}$ & $3\times10^{-2}$ & $79.87$ & $-0.16$ & $1.0\times10^{-4}$ & $-0.00$ & $0.027$ & $0.010$ \\
     & $10^{-1}$ & $79.57$ & $-0.54$ & $1.4\times10^{-4}$ & $+0.14$ & $0.094$ & $0.036$ \\
     & $2\times10^{-1}$ & $79.43$ & $-0.72$ & $4.6\times10^{-4}$ & $+0.66$ & $0.167$ & $0.048$ \\
    \hline
    $10^{-3}$ & $3\times10^{-2}$ & $80.65$ & $+0.81$ & $7.3\times10^{-4}$ & $-0.13$ & $0.030$ & $0.053$ \\
     & $10^{-1}$ & $80.52$ & $+0.65$ & $7.0\times10^{-4}$ & $-0.15$ & $0.080$ & $0.042$ \\
     & $2\times10^{-1}$ & $82.18$ & $+2.72$ & $1.0\times10^{-4}$ & $-0.99$ & $0.174$ & $0.166$ \\
    \hline
    $10^{-2}$ & $3\times10^{-2}$ & $80.30$ & $+0.37$ & $9.9\times10^{-3}$ & $-0.01$ & $0.030$ & $0.028$ \\
     & $10^{-1}$ & $81.90$ & $+2.38$ & $9.2\times10^{-3}$ & $-0.03$ & $0.094$ & $0.165$ \\
     & $2\times10^{-1}$ & $83.34$ & $+4.17$ & $8.6\times10^{-3}$ & $-0.07$ & $0.180$ & $0.272$ \\
    \hline
    $3\times10^{-2}$ & $3\times10^{-2}$ & $71.57$ & $-10.53$ & $3.6\times10^{-2}$ & $+0.08$ & $0.090$ & $1.817$ \\
     & $10^{-1}$ & $76.88$ & $-3.90$ & $3.2\times10^{-2}$ & $+0.03$ & $0.099$ & $0.468$ \\
     & $2\times10^{-1}$ & $83.53$ & $+4.41$ & $2.8\times10^{-2}$ & $-0.03$ & $0.199$ & $0.352$ \\
    \hline
  \end{tabular}
\end{table}

\begin{figure}[H]
  \centering
  \includegraphics[width=0.56\linewidth]{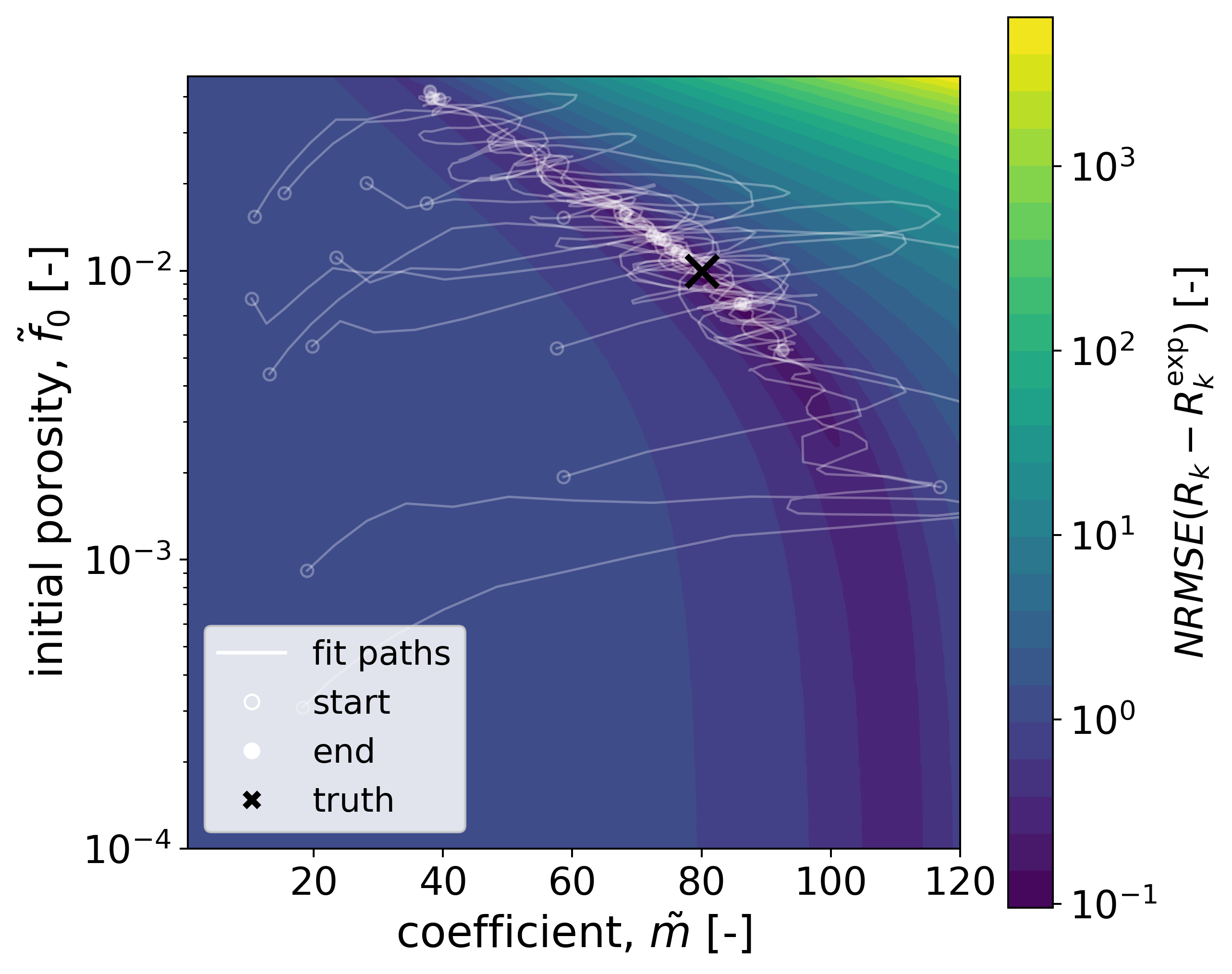}
  \caption{ 
  Heatmap in the $(\Tilde{m}, \Tilde{f}_0)$-plane showing the value of the fitting objective (Eq. \eqref{eq:femu_objective}) for the case $f_0 = 10^{-2}$, $s = 10^{-1}$, with the optimizer trajectories tested.}
  \label{fig:exp6_ridge_all}
\end{figure}

Identifying simultaneously the initial porosity and the constitutive behavior from a limited data range can lead to a non-convex and ill-conditioned optimization problem in $(f_0, m)$ as visualized with the heatmap in Figure \ref{fig:exp6_ridge_all} that depicts iso-$NRMSE$ contours in the $(f_0, m)$-plane with overlaid minimizer trajectories for the case $(f_0, s) = (10^{-2},10^{-1})$, representative of the landscape of every case. The depicted objective landscape features a single minimum and a rather flat and stretched area around it. 

In summary, with the initial porosity released the exponent is still recovered to within $1\%$ for $f_0 \le 10^{-3}$ at the two lower noise levels, while the porosity itself is fixed only to a factor, the two unknowns compensating along the valley of the objective.

\subsubsection{Fitting the porosity and the constitutive model}
\label{sec:exp7}

With the initial porosity and the functional form both unknown, the targets of Section \ref{sec:exp6} are fitted with the Bruggeman-percolation form of Eq. \eqref{eq:bruggeman_percolation} and the two networks of Section \ref{sec:exp3}; setup, tables and figures are given in \ref{app:exp7_results}. No candidate identifies the pair. The Bruggeman form reaches the noise of its data in six of the twelve cases, yet over-estimates the porosity in eleven by a factor of $1.1$ to $27$, with $d_{\seff}$ never below $0.61$. The unconstrained network reaches no lower than $NRMSE = 0.29$ and drives $\Tilde{f}_0$ onto its lower bound in six of nine cases. The monotonicity-enforcing network reaches the noise for $f_0 \ge 10^{-2}$ and recovers the shape of the decay, but not its level at zero porosity, which is absorbed into the trade-off with the released porosity, as the level and the exponent are traded in Section \ref{sec:exp4}.

\subsection{Homogenizing heterogeneous porosity fields}
\label{sec:exp8}

In reality, specimens do not feature a homogeneous initial porosity field, and experimental techniques to measure their spatial porosity distribution are either expensive or sample only a small volume. This section aims to quantify what a homogeneous model is able to represent, namely the single uniform porosity whose forward map reproduces the measured curve,
\begin{equation}
  \tilde{f}_0^{\mathrm{eff}} = \arg\min_{f_0} J(f_0; \seff) ,
  \label{eq:v0_effective}
\end{equation}
with $J$ the objective of Eq. \eqref{eq:femu_objective} and $\seff$ held fixed, thereby yielding an estimate on the effect of homogenizing a heterogeneous microstructure. Note that, by Eq. \eqref{eq:closed_form_sensitivity}, the resistance sees the porosity field only through the dissipation-weighted density $\rho_k$, and, thus, a uniform porosity fitted to a heterogeneous coupon need not equal the volume mean of the field. Each evaluation of Eq. \eqref{eq:v0_effective} re-solves the sequentially-coupled loading path at the trial porosity.

\paragraph{\textbf{Setup}} Each member of an ensemble of $28$ synthetic coupons carries an initial porosity drawn per element from an exponential distribution with rate parameter $1/(8\times10^{-3})$.

The loading path to 6\% elongation is discretized into 25 increments, and the resulting $\Rtot$ curve is the only quantity available during the fitting. The ground truth is again sampled from $\seff/\sigma_{\mathrm{intact}} = (1-f)^{80}$, and the curves carry Gaussian noise at $s = 3\times10^{-2}$ and $s = 10^{-1}$. The Adam optimizer is used, with the settings of \ref{app:exp8}.

We report two quantities per coupon, namely the effective homogeneous porosity $\tilde{f}_0^{\mathrm{eff}}$, compared with the volume-weighted mean $\bar{f}_0$ and the $90$th percentile $f_{90\%}$ of the drawn field, and the residual left at its optimum value.
Regarding the residual, since a scalar cannot reproduce a curve generated by a heterogeneous field, an error must remain, and it is compared to the measurement noise to judge whether the uniformity assumption holds. Note that holding the law fixed makes the residual measurable; otherwise, with the law free, the mismatch would be absorbed by the recovered law instead of appearing in the residual.

\begin{figure}[H]
  \centering
   \begin{subfigure}{0.48\linewidth}
    \centering
    \includegraphics[width=\linewidth]{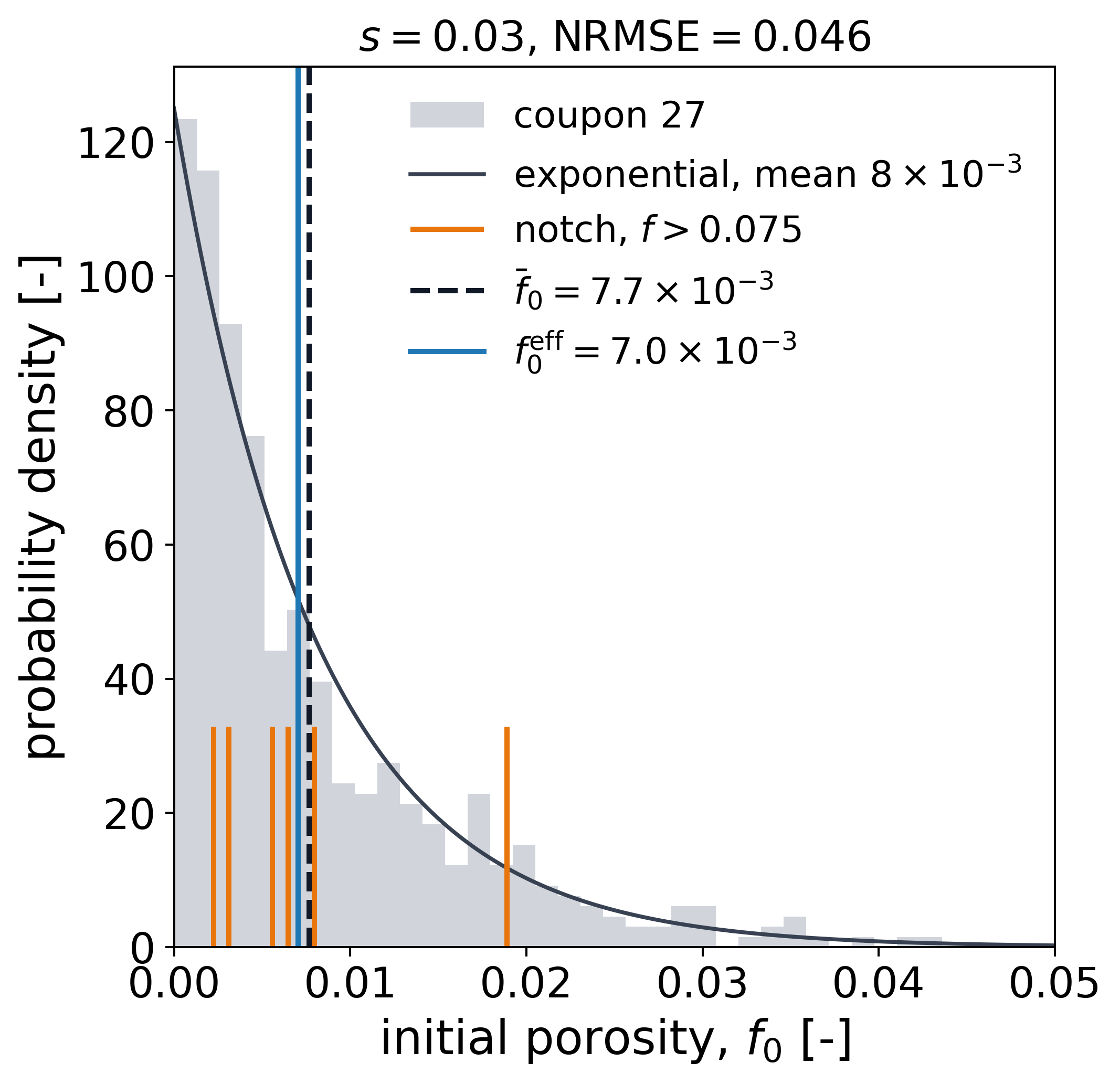}
    \caption{}
    \label{fig:exp8_hist_p05}
  \end{subfigure}
  \hfill
  \begin{subfigure}{0.48\linewidth}
    \centering
    \includegraphics[width=\linewidth]{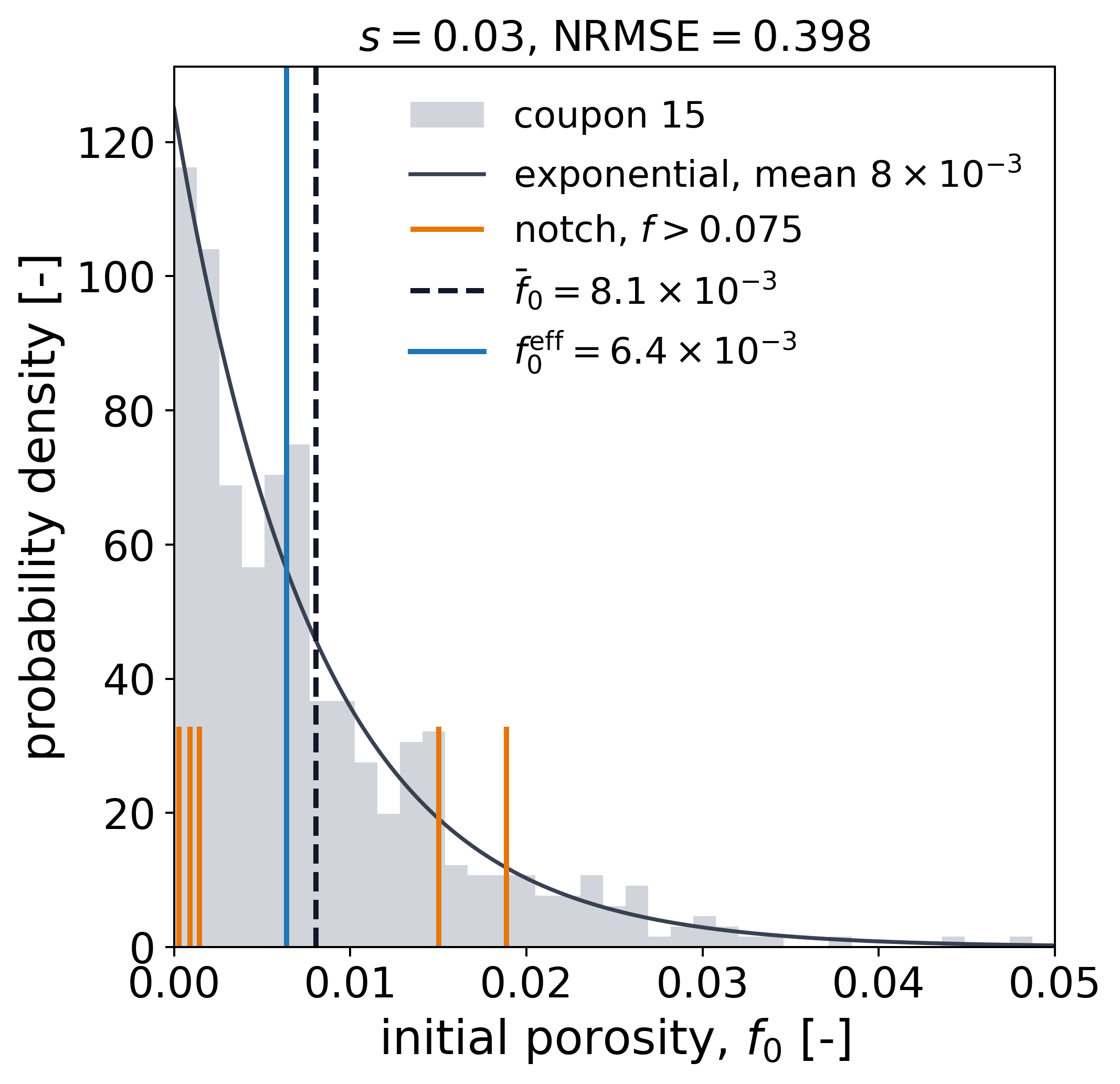}
    \caption{}
    \label{fig:exp8_hist_p95}
  \end{subfigure}
  \\[0.6em]
  \begin{subfigure}{0.48\linewidth}
    \centering
    \includegraphics[width=\linewidth]{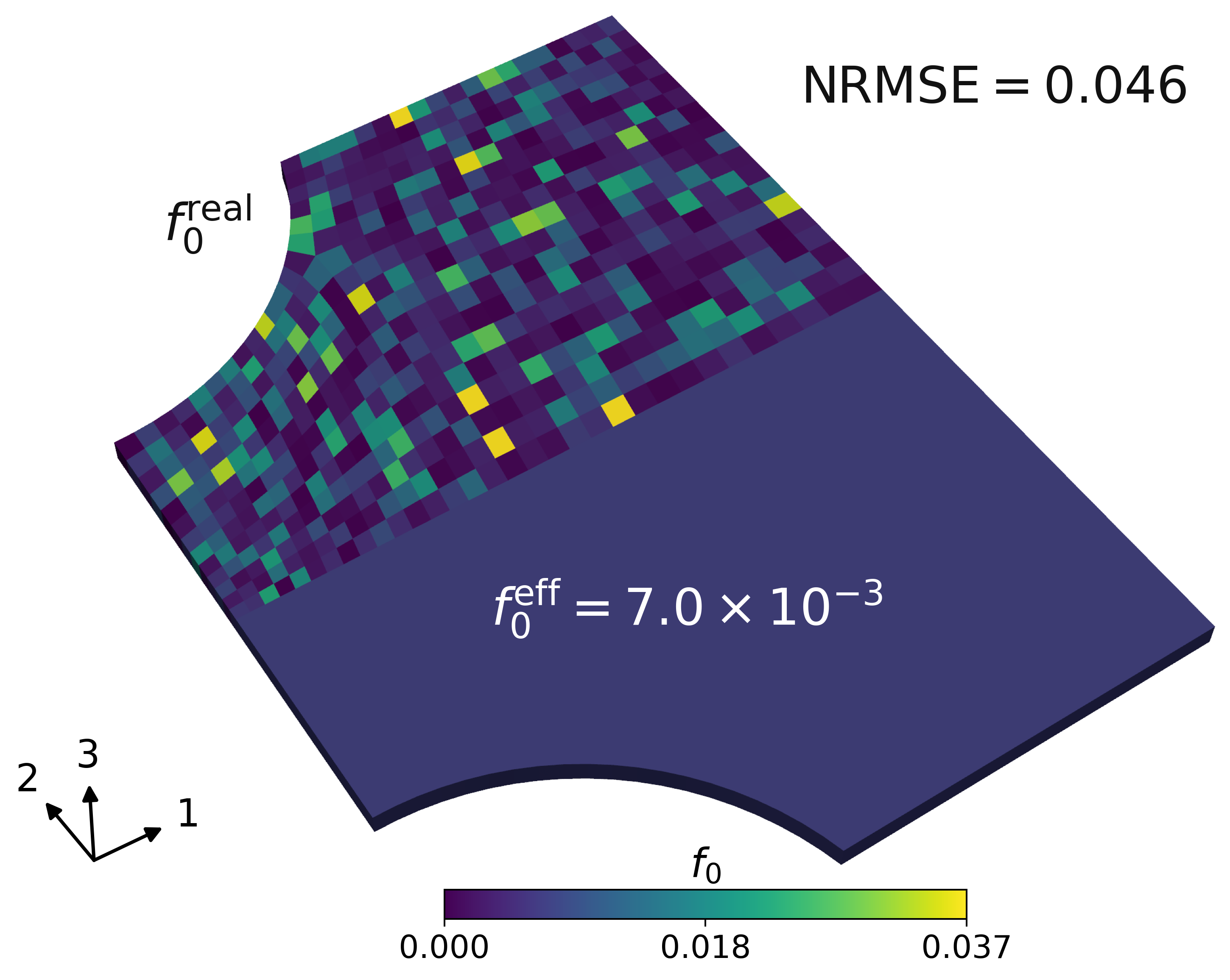}
    \caption{}
    \label{fig:exp8_field_p05}
  \end{subfigure}
  \hfill
  \begin{subfigure}{0.48\linewidth}
    \centering
    \includegraphics[width=\linewidth]{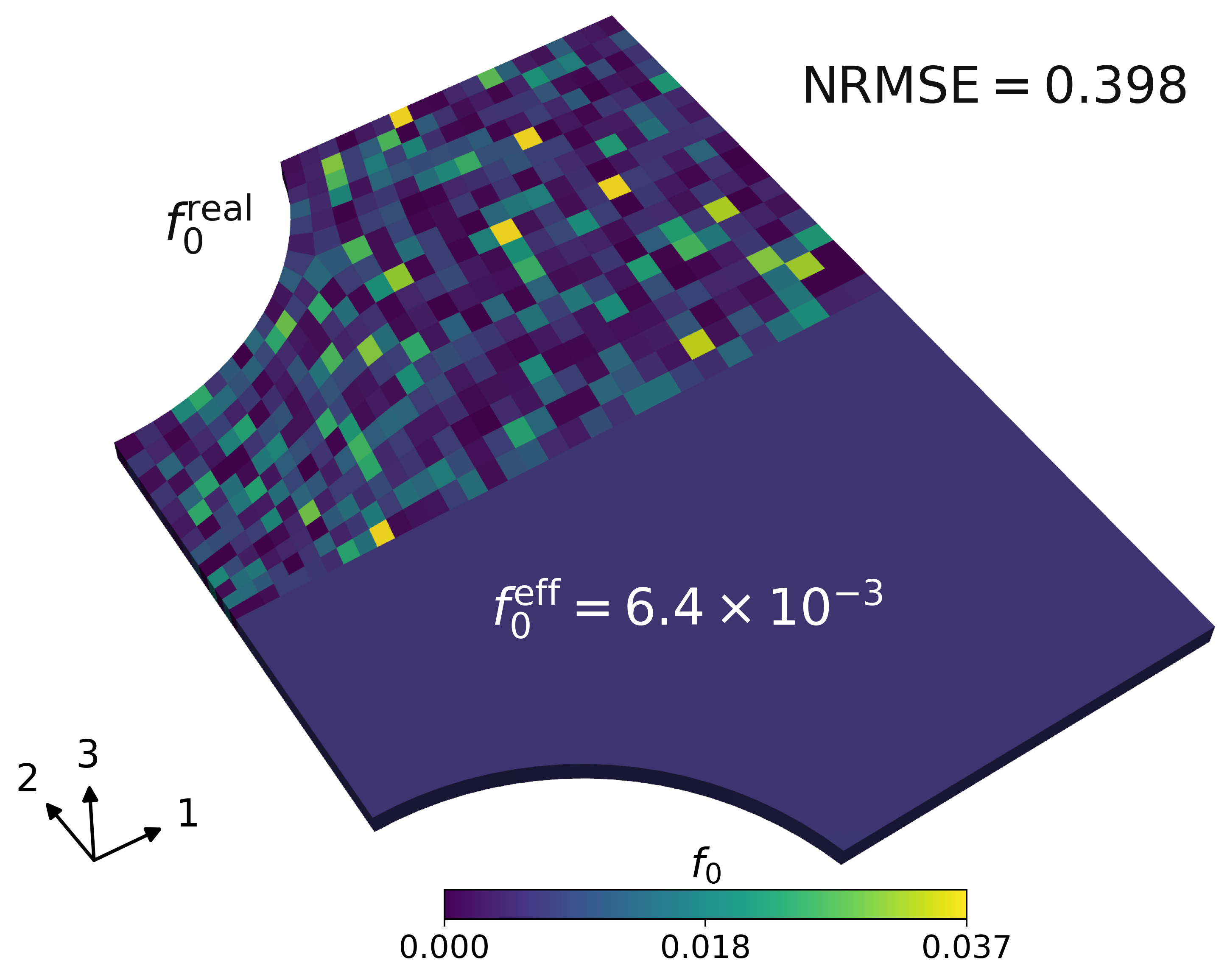}
    \caption{}
    \label{fig:exp8_field_p95}
  \end{subfigure}

  \caption{Porosity determination: (a) and (b) plot the porosity distributions for the fits at the $5$th and the $95$th percentile of the $NRMSE$ rank, respectively, with the volume-weighted mean dashed and the recovered $\tilde{f}_0^{\mathrm{eff}}$ solid, against the exponential distribution the element porosity was drawn from. The orange lines mark the notch elements that the homogeneous run at $\tilde{f}_0^{\mathrm{eff}}$ drives above $f = 0.075$. The drawn field $f_0^{\mathrm{real}}$ beside the uniform $\tilde{f}_0^{\mathrm{eff}}$ on the reference configuration is shown in (c) and (d), respectively.}
  \label{fig:exp8_fields}
\end{figure}

\paragraph{\textbf{Results}} The results of the $28$ realizations at both noise levels are compiled in Table \ref{tab:exp8_recovery}. The residual obtained by the uniform surrogate exceeds the noise of the data, $0.11 \pm 0.08$ against $s = 3\times10^{-2}$ and $0.18 \pm 0.16$ against $s = 10^{-1}$. This excess is the price of describing a heterogeneous field by a single number, and it shrinks relative to $s$ as the noise grows: At $s = 3\times10^{-2}$, the heterogeneity is therefore still visible in the resistance and the uniform description is rejected by the data, while at $s = 10^{-1}$ the noise nearly hides it. The effective porosity lands below the volume-weighted mean of the drawn field, at $0.83$--$0.87\,\bar{f}_0$ and $0.36$--$0.38\,f_{90\%}$ on average, as conduction runs preferentially through the less porous material and the single value that reproduces the curve is pulled below the mean. The fits at the $5$th ($NRMSE = 0.046$) and $95$th ($NRMSE = 0.398$) percentile of the $NRMSE$ rank return $0.91$ and $0.79\,\bar{f}_0$ despite the ninefold difference in residual, shown in Figures \ref{fig:exp8_hist_p05} and \ref{fig:exp8_hist_p95}: $\tilde{f}_0^{\mathrm{eff}} = 7.0\times10^{-3}$ against $\bar{f}_0 = 7.7\times10^{-3}$ (Figure \ref{fig:exp8_field_p05}) and $\tilde{f}_0^{\mathrm{eff}} = 6.4\times10^{-3}$ against $\bar{f}_0 = 8.1\times10^{-3}$ (Figure \ref{fig:exp8_field_p95}). The corresponding resistance curves are shown in Figures \ref{fig:exp8_curve_p05} and \ref{fig:exp8_curve_p95}. For the $5$th percentile fit, the overlap is essentially perfect, whereas the $95$th percentile fit deviates from its reference beyond $4.5\%$ elongation.

The deviation is explained by the initial field: The notch elements, which are driven to $f\ge 0.075$, of the $5$th percentile coupon carry a median initial porosity of $6.0\times10^{-3}$, essentially the $\tilde{f}_0^{\mathrm{eff}} = 7.0\times10^{-3}$ the fit assigns them, whereas the ones of the $95$th percentile coupon carry $1.4\times10^{-3}$, four times below its $\tilde{f}_0^{\mathrm{eff}} = 6.4\times10^{-3}$ (orange lines in Figures \ref{fig:exp8_hist_p05} and \ref{fig:exp8_hist_p95}). Fixed by the bulk of the specimen, the effective porosity therefore places four times too much porosity where the damage localizes, and the surrogate overshoots once those elements govern the response.

\begin{table}[H]
  \centering
  \caption{Extracted effective porosity over the 28 coupons against the volume-weighted mean $\bar{f}_0$ and the $90$th percentile of the heterogeneous field that generated each curve. Every entry is a mean over the specimens with its standard deviation.}
  \label{tab:exp8_recovery}
  \begin{tabular}{cccccc}
    \hline
    $s$ &  $\tilde{f}_0^{\mathrm{eff}}$ & $\tilde{f}_0^{\mathrm{eff}} / \bar{f}_0$ & $\tilde{f}_0^{\mathrm{eff}} / f_{90\%}$ & $NRMSE$ \\
    \hline
    $3\times10^{-2}$ &  $(6.69 \pm 1.99)\times10^{-3}$ & $0.83 \pm 0.25$ & $0.36 \pm 0.11$ & $0.11 \pm 0.08$ \\
    $10^{-1}$ & $(6.96 \pm 2.16)\times10^{-3}$ & $0.87 \pm 0.28$ & $0.38 \pm 0.12$ & $0.18 \pm 0.16$ \\
    \hline
  \end{tabular}
\end{table}

\subsection{Transferring results across geometries}
\label{sec:exp9}

Herein, we demonstrate the effect of the specimen geometry on the identified law. By Section \ref{sec:closed_form_sensitivity}, a released functional form is constrained only over the dissipation intervals of the fitted specimens along their load paths, $[0.030,\, 0.032]$ for UT up to $10\%$ and $[0.030,\, 0.095]$ for NT20 up to $8\%$ elongation, such that a law identified on one geometry can be trusted on another geometry only where these intervals overlap. The three geometries used in this section, namely UT, NT20, and NT6, differ strongly in this respect: The unnotched specimen deforms uniformly and probes $f \in [0.030,\, 0.032]$ over its entire path up to $10\%$ elongation, while the notched specimens localize and reach $f = 0.099$ and $f = 0.139$ for elongations of $8\%$ and $6\%$, respectively. To measure what can be recovered despite this difference, a law identified on one set of specimens is employed unchanged in the forward map of a held-out specimen, and the prediction is compared with that specimen's own noiseless curve. We split this experiment into two parts: first, the UT specimen alone is fitted, with the NT20 and NT6 specimens held out; second, the UT and NT20 specimens are fitted jointly, with the NT6 specimen held out.

\paragraph{\textbf{Setup}} The three specimens are simulated under finite-strain kinematics to $10\%$ elongation for the UT, $8\%$ for the NT20, and $6\%$ for the NT6, with each $\Rtot$ curve recorded. The fitted curves are generated from $\seff/\sigma_{\mathrm{intact}} = (1-f)^{80}$ and carry Gaussian noise at $s = 3\times10^{-2}$ or $s = 10^{-1}$. The initial porosity is held at its generating value, and the functional form is released: The law is the monotonicity-enforcing network of Section \ref{sec:exp3}, defined over $f \in [0,\, 0.15]$ so that it can represent the whole interval the prediction on the sharp notch requires. 
Fits are run with the Adam optimizer and the settings of \ref{app:exp9}. We report the fit reaching the lowest $NRMSE$, and its prediction on a held-out specimen is judged against that specimen's noiseless curve $R^{\mathrm{true}}$ through the transfer error
\begin{equation}
  d_{\mathrm{tr}} = \left[ \frac{1}{N} \sum_{k=1}^{N}
  \left( \frac{R_k^{\mathrm{pred}} - R_k^{\mathrm{true}}}
              {R_k^{\mathrm{true}}} \right)^{2} \right]^{1/2} ,
  \label{eq:transfer_error}
\end{equation}
the root-mean-square of the point-wise relative deviation of the predicted curve over the $N$ increments of the held-out path. The deviation is measured in the resistance curve, with each increment normalized by its own resistance, so the whole path is weighed equally and the error is comparable across specimens with different load paths.

\paragraph{\textbf{Results}} Every fit reproduces its own data at the applied noise  as stated in Table \ref{tab:exp9_transfer}. The network, which was fitted on the UT specimen alone, misses the NT6 curve by a transfer error of approximately $15\%$ and $13\%$ at the two noise levels, and the NT20 curve by about $10\%$. As expected, the data constrain the network only over the small range the uniaxial specimen samples, and the recovered law crosses the truth inside that window while deviating from it on both sides. Fitting on the NT20 alongside the UT specimen extends the constrained range to $f \approx 0.095$, although the NT20 specimen itself reaches $f = 0.099$, and restores the transfer to $1.5\%$ and $4.0\%$, respectively; the remaining error stems from the interval $[0.095,\, 0.139]$ that the targets do not constrain.

On the NT6 observable, the UT-fitted law holds within about $2\%$ up to $3\%$ elongation (Figure \ref{fig:exp9_curve_9a} and \ref{fig:exp9_error_9a}), where the notch has not yet driven the porosity beyond the fitted window, and then falls away as localization takes it outside, under-predicting the resistance by a third at $6\%$ elongation. The jointly fitted law stays within $ 2.5\%$ until $5\%$ elongation and only then overshoots (Figure \ref{fig:exp9_curve_9b} and \ref{fig:exp9_error_9b}), by $6\%$ at $s = 3\times10^{-2}$ and $15\%$ at $s = 10^{-1}$: In both settings, the deviation begins where the porosity leaves the window defined by the sampling range of the specimens. With the functional form free, the identification therefore requires a specimen whose porosity range covers the range the law will be used over, i.e., the fitting targets must reach the porosity of the intended application, confirming empirically the requirement and the specimen ranking stated in Section \ref{sec:verification_setup}.

\begin{table}[H]
  \centering
  \caption{Transfer of a law fitted to the UT specimen alone and then together with an NT20 specimen using the monotonicity-enforcing network against a power-law ground truth. The fit reported per case reaches the lowest $NRMSE$ on the fitted data. The NT20 and NT6 columns are the transfer error of Eq. \eqref{eq:transfer_error}, the root-mean-square error of the relative deviation from the held-out specimen's noiseless curve. The two measures are normalized differently, the fit residual by the mean of its own target and the transfer error increment by increment.
  }
  \label{tab:exp9_transfer}
  \begin{tabular}{clccc}
    \hline
    $s$ & fitted specimens & fit $NRMSE$ & NT20 & NT6 \\
    \hline
    $3\times10^{-2}$ & UT & $2.30\times10^{-2}$ & $1.01\times10^{-1}$ & $1.50\times10^{-1}$ \\
    $10^{-1}$ & UT & $9.91\times10^{-2}$ & $9.08\times10^{-2}$ & $1.33\times10^{-1}$ \\
    \hline
    $3\times10^{-2}$ & UT \& NT20 & $2.94\times10^{-2}$ & -- & $1.50\times10^{-2}$ \\
    $10^{-1}$ & UT \& NT20 & $9.60\times10^{-2}$ & -- & $4.01\times10^{-2}$ \\
    \hline
  \end{tabular}
\end{table}

\clearpage
\section{Experimental validation -- printed circuit boards}
\label{sec:application}

This section applies the developed FEMU framework to a real-world problem, namely the resistance increase observed in high-density printed circuit boards (PCBs) under interconnect stress test (IST) conditions. The forward model supplies the porosity fields $f(\mathbf{x})$ of the coupon over 80 thermal cycles, and the effective conductivity law $\seff(f)$ is identified from the measured resistance curves.

\subsection{IST -- experimental data}
\label{sec:ist_experiments}

The interconnect stress test (IST) is an accelerated reliability test for printed circuit boards \citep{Stewart2003}, standardized in IPC-TM-650, method 2.6.26A \citep{Barreira2026}. A DC current is driven through the copper microvias -- structures that make up the circuit of inner electrical connections where current flows -- of especially designed PCB coupons, heating them from room temperature to a prescribed peak, after which forced cooling closes the cycle. The electrical resistance through the microvia stacks is recorded continuously, and it correlates with mechanical damage in the interconnections over the temperature cycling \citep{Ning2014manufacturing, Ning2015voiding, Ning2015plating, Ning2019fatigue, Fellner2016, Barreira2026}.

\begin{figure}[H]
  \centering
  \includegraphics[width=0.48\linewidth]{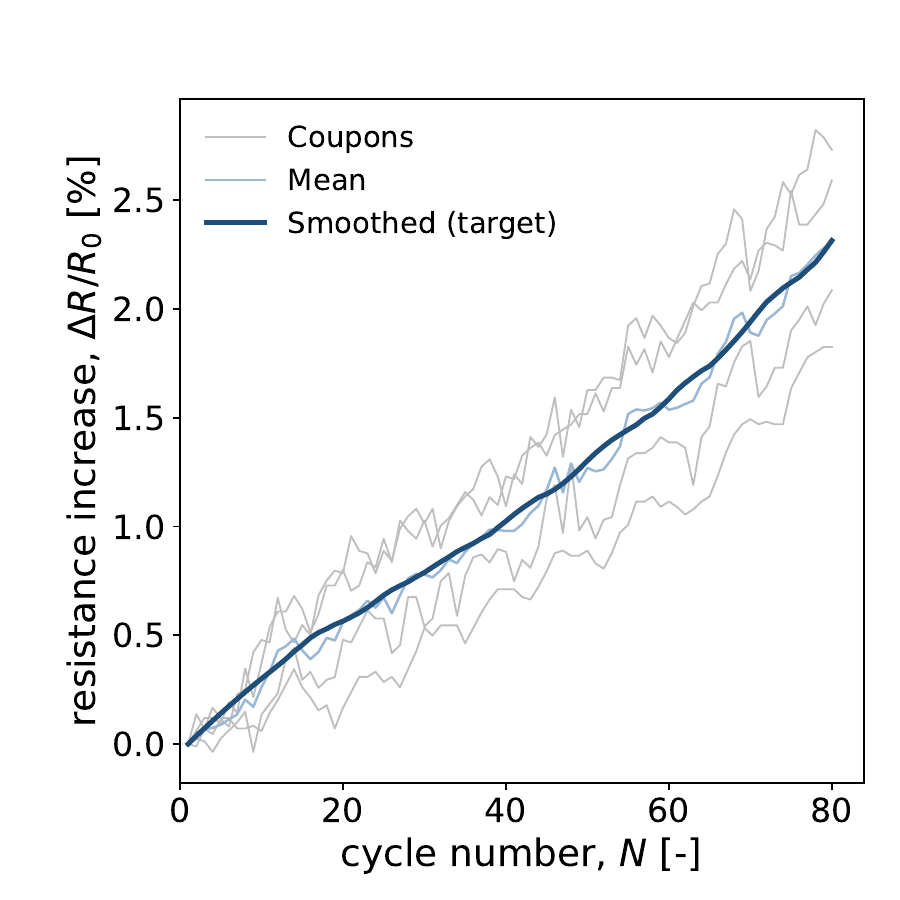}
  \caption{Measured relative resistance increase of the four IST coupons cycled between $20$ and $190\,^{\circ}$C with respect to the first cycle: the coupon curves against their mean and the smoothed mean that serves as the identification target.}
  \label{fig:ist_experiments}
\end{figure}

Here four identical coupons were cycled between $20\,^{\circ}$C and a peak temperature of $190\,^{\circ}$C for 80 cycles, with the resistance measured at the peak of every cycle (Figure \ref{fig:ist_experiments}). An initial resistance of $844 \pm 26\,$m$\Omega$ and a relative resistance increase after 80 cycles of $2.3 \pm 0.4\,\%$ are reported. The identification target is the mean of the four relative-rise curves, smoothed with a Savitzky--Golay filter of window $21$ cycles and polynomial order $2$: the scatter of a single cycle reading is of the order of the cycle-to-cycle variation, and the law should be fitted to the overall degradation trend rather than to the sampling noise of the experiment. The residual between the smoothed and the raw mean has a root-mean-square of $0.060$ percentage points of $\Delta R / R_0$. 

\subsection{IST -- numerical simulation}
\label{sec:coupon_model}

The simulated coupon is a representative volume element (RVE) of the experimental specimen: The observable being the relative rise $\Delta R / R_0$, which is invariant under the series repetition of identical microvia units, the ratio measured on the full specimen can be fitted on the ten-via domain modelled here. The outer dimensions of the coupon and of a single microvia are given in \ref{app:coupon_geometry}. The simulated computational domain is visualized in Figure \ref{fig:coupon_bc}, with the microvia chains in blue and red inside a polymer medium of five alternating adhesive and polyimide layers of heights $20$ and $18\,\mu$m respectively. The microvias have a diameter of $35\,\mu$m, capture pads of diameter $250\,\mu$m and height $20\,\mu$m, and a fillet radius of $3\,\mu$m at the barrel-to-pad junction. They are organized into six separate copper planes; two columns of five staggered microvias each connect consecutive planes and are joined into a single conducting path per column.


\subsubsection{Discretization and boundary conditions}

\begin{figure}[H]
  \centering
  \includegraphics[width=\linewidth]{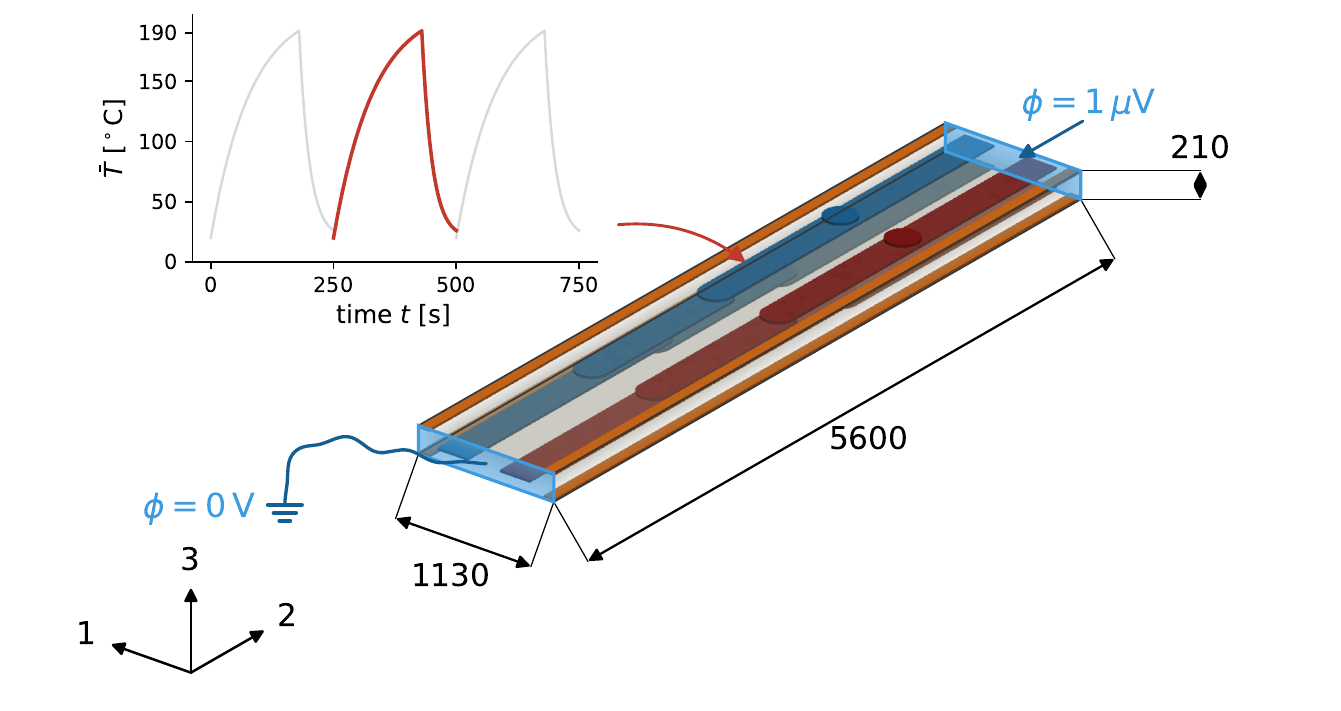}
  \caption{Boundary conditions on the reference PCB coupon. The measured IST waveform is imposed on the microvia chains for 80 cycles during the test. The two shaded faces carry the prescribed electrical potential values, one grounded and one held at $1\,\mu$V for sensing. Dimensions in $\mu$m.}
  \label{fig:coupon_bc}
\end{figure}

The coupon is discretized with a mesh converged in $R_0$ of $396{,}501$ four-node tetrahedra ($70{,}912$ nodes) at a global seed of $65\,\mu$m with curvature-controlled refinement; the fillet is resolved with elements of $3\,\mu$m. The coupled electrical--thermal--mechanical problem is integrated in staggered increments with adaptive time-step control. The measured IST temperature profile (Figure \ref{fig:coupon_bc}) is imposed on the heated microvia chain as a piecewise-linear waveform of period $250\,$s peaking at $190^{\circ}$C from an ambient temperature of $20^{\circ}$C. Electrical potentials of $0$ and $10^{-6}\,$V are prescribed at the connector terminations of each chain (Figure \ref{fig:coupon_bc}), and the resistance follows from the resulting terminal currents. The model thereby separates the two roles the test current plays in the experiment: The experimentally measured temperature profile enters the simulation directly, in place of the heating current that produced it, while the resistance is read by a separate low-voltage pass whose own Joule heating is negligible (Section \ref{sec:one_way_coupling}). No thermal contribution is discarded in doing so. This, in turn, allows the computation of the mechanical fields upfront and significantly speeds up the identification procedure.
The lateral faces of the coupon are constrained in their normal and vertical directions, and one corner node is fixed to prevent rigid body motion. 

\subsubsection{Material properties}

Table \ref{tab:material_properties} lists the material properties. The polyimide and adhesive layers are elastic, whereas the copper matrix hardens according to the Hockett--Sherby law of Eq. \eqref{eq:hockett_sherby}, identified from uniaxial tension of electrodeposited copper foil \citep{Barreira2026}, with $c_1 = 395.8\,$MPa, $c_2 = 197.4\,$MPa, $n_1 = 2.68$ and $n_2 = 0.665$. Additionally, all GTN and nucleation parameters are fixed \textit{a priori} and are not identified in this work; only $\seff(f)$ is calibrated. The porosity evolves inside the GTN model with the canonical coefficients $q_1 = 1.5$, $q_2 = 1.0$, $q_3 = q_1^2$ \citep{Tvergaard1981, Tvergaard1982}, together with the strain-controlled nucleation coefficients $f_N = 0.04$, $\varepsilon_N = 0.3$ and $s_N = 0.1$ for the nucleation law of \cite{ChuNeedleman1980}. The coalescence parameters are set to $f_c = 0.60$ and $f_F = 0.80$. A spatially uniform initial porosity $f_0 = 0.03$ is taken from the work of \cite{Barreira2026}, inside the as-deposited range of $0.013$ to $0.061$ measured on plated microvias \citep{Hsieh2025}. The porosity field in the copper region is regularized by an integral-type non-local operator \citep{ElKhatib2023}: the porosity increment of every accepted time increment is replaced by its volume-weighted average over a spherical neighborhood of radius $\ell = 12\,\mu$m with the bell-shaped kernel $\left(1 - (r/\ell)^2\right)^2$. The length scale corresponds to several grain diameters of the electrodeposited copper \citep{Barreira2026} and remains below the smallest copper-to-copper dielectric gap of the coupon. This set of material parameters fixes the entire porous-plasticity response, leaving the effective conductivity law $\seff(f)$ as the sole quantity to be identified from the scalar resistance observable.

\begin{table}[H]
  \centering
  \caption{Material properties of the coupon constituents. The thermal expansion coefficients are the in-plane values, applied isotropically.}
  \label{tab:material_properties}
  \begin{tabular}{lrrr}
    \hline
    & copper & polyimide & adhesive \\
    \hline
    Young's modulus $E$ [GPa] & 120 & 2.8 & 0.25 \\
    Poisson ratio $\nu$ [-] & 0.34 & 0.34 & 0.40 \\
    Thermal expansion $\alpha$ [$10^{-6}$/K] & 17 & 14 & 50 \\
    Thermal conductivity $k$ [W/(m$\,$K)] & 389 & 0.12 & 0.15 \\
    Density $\rho$ [kg/m$^3$] & 8960 & 1420 & 1150 \\
    Specific heat $c_p$ [J/(kg$\,$K)] & 385 & 1090 & 1600 \\
    Electrical conductivity $\sigma$ [S/m] & $6.0 \times 10^{7}$
      & --- & --- \\
    \hline
  \end{tabular}
\end{table}


\subsection{Identifying \texorpdfstring{$\seff(f)$}{sigma_eff(f)}}
\label{sec:identified_seff}

\begin{figure}[H]
  \centering
  \includegraphics[width=0.48\linewidth]{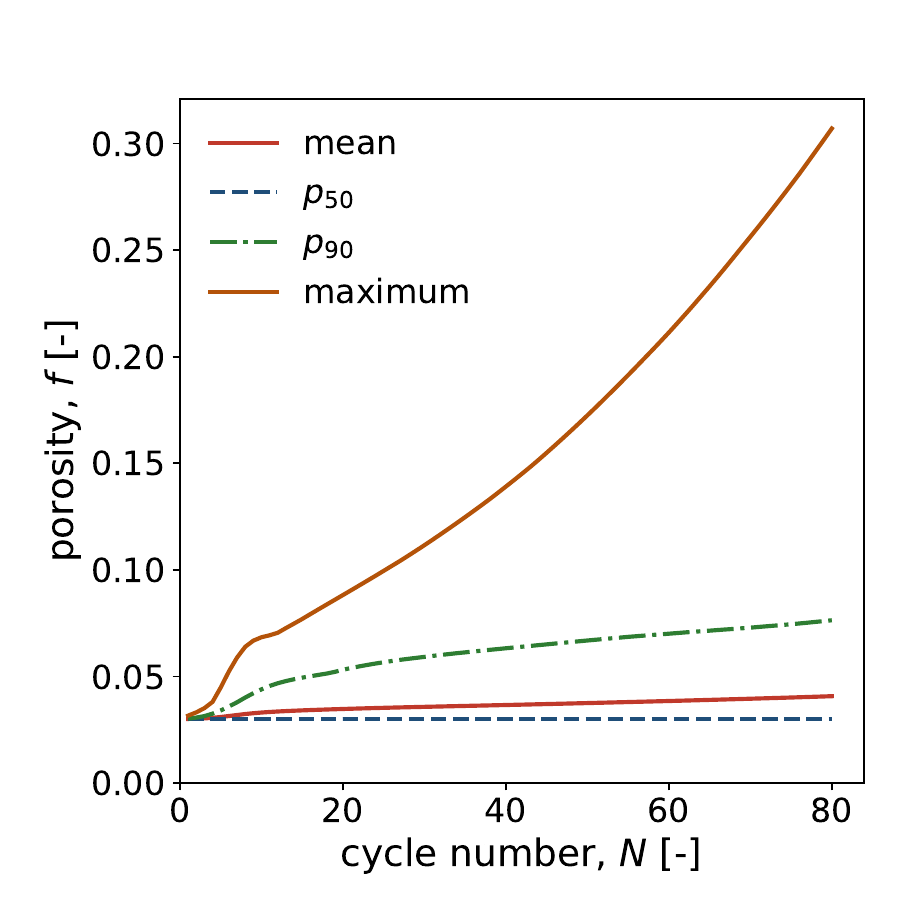}
  \caption{Porosity distribution of the copper region of the coupon over the IST cycles: mean, median, ninetieth percentile and maximum of the element porosity per cycle.}
  \label{fig:ist_porosity_stats}
\end{figure}

\paragraph{\textbf{Setup}} Since the initial porosity is assumed known at $f_0=0.03$, its evolution over the 80 cycles of the IST test is computed once with the coupled electro-thermomechanical forward solve. Damage accumulates due to the mismatch in thermal expansion between the copper and the surrounding polymers, which drives cyclic plastic deformation, consistent with the findings of \cite{qian2024stored, Barreira2026}. The observable is the normalized relative increase $\Delta R / R_0$ of the heated chain, and the target is the smoothed mean curve of Figure \ref{fig:ist_experiments} over all $80$ cycles, with every cycle entering the minimization objective. Over these cycles, the porosity of the copper spans $f_0 = 0.03$ to $0.31$, so the laws are probed well beyond the initial value; Figure \ref{fig:ist_porosity_stats} shows the porosity distribution evolution over the cycles. The growth is strongly localized: the median never leaves the initial value, while the 90th percentile reaches $0.076$ and the maximum $0.31$.

Five analytical families are considered: The power law $\seff = \sigma_{\mathrm{intact}} (1 - f)^{m}$, the variable-exponent law $\seff = \sigma_{\mathrm{intact}} (1 - f)^{a + b f}$, whose steepness grows with the porosity, and the Bruggeman-percolation, Voigt-power and Maxwell--Garnett forms (see Table \ref{tab:ist_identified} for the corresponding equations). The unconstrained and the monotonicity-enforcing neural network complete the set, both spanning the probed porosity window. Each candidate law is evaluated by one electrical solve per cycle, matching the experimental data collection.

The analytical families are identified with both the Adam optimizer and L-BFGS, the latter using a strong Wolfe line search with a unit initial step; a stall of three epochs is answered by five Adam steps at a rate of $10^{-2}$ before L-BFGS resumes, and the fit stops early once the scaled gradient falls to $10^{-5}$ of its value at the first epoch. Budgets of $25$ to $100$ epochs are used, the best iterate of the lowest-$NRMSE$ run being retained per family. The starting values are $m = 6$ for the power law, $(a, b) = (1, 5)$ for the variable exponent, $(f_{\mathrm{p}}, t) = (0.5, 2)$ for the Bruggeman percolation, $(w, m) = (0.1, 6)$ for the Voigt power, and $L = 2$ for Maxwell--Garnett.

The neural networks are trained with Adam over $200$ epochs, the learning rate decaying geometrically from $5\times10^{-3}$ to $5\times10^{-5}$, the gradient norm clipped at 1, and three weight initializations per family, of which the fit with the lowest objective is retained.

\begin{figure}[H]
  \centering
  \begin{subfigure}[t]{0.48\linewidth}
      \includegraphics[width=\linewidth]{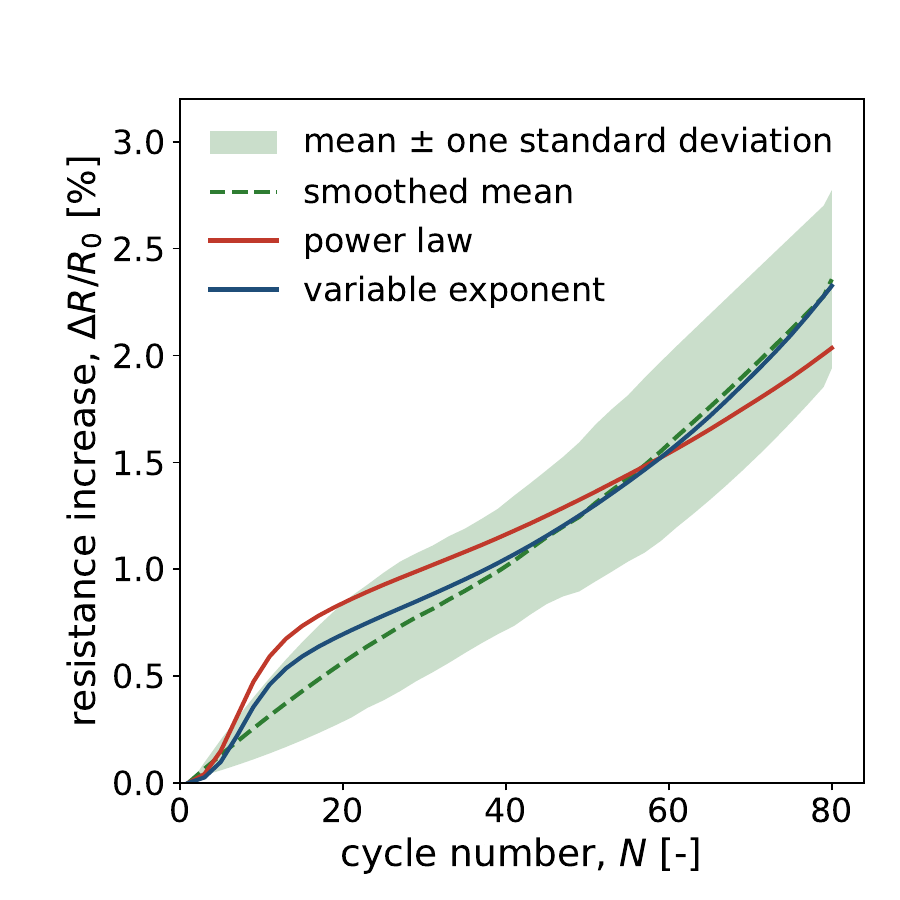}
      \caption{}
      \label{fig:ist_fit_spread}
  \end{subfigure}
  \hfill
  \begin{subfigure}[t]{0.48\linewidth}
      \includegraphics[width=\linewidth]{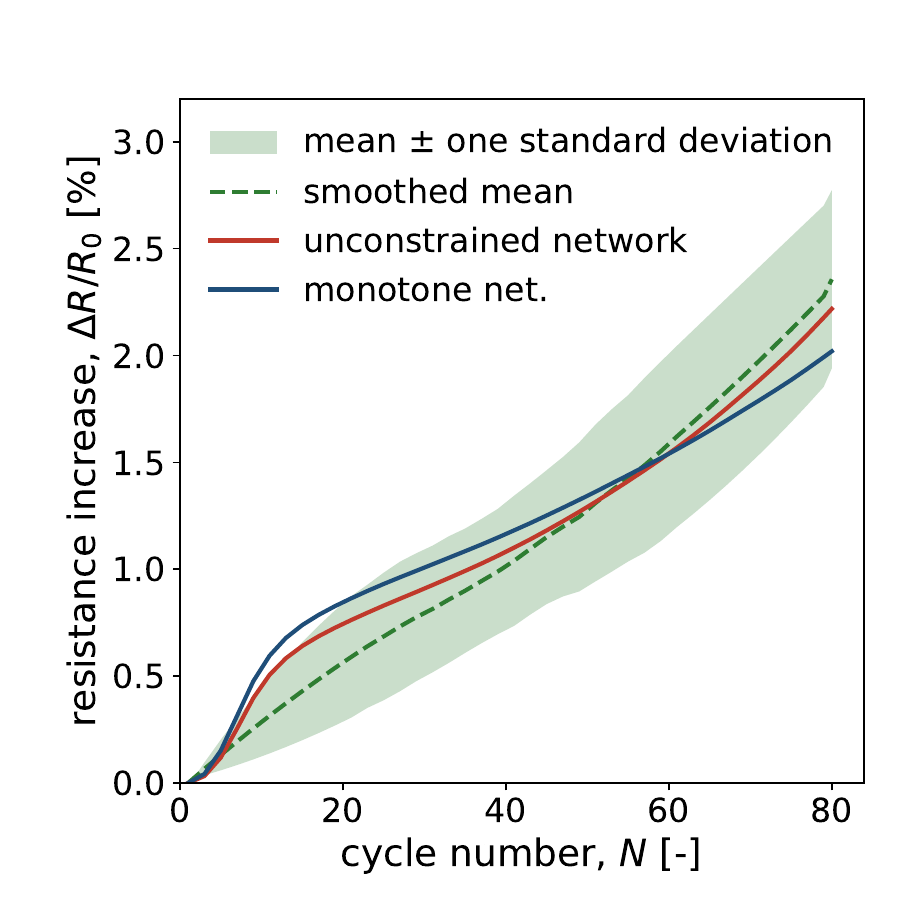}
      \caption{}
      \label{fig:ist_fit_spread_mlp}
  \end{subfigure}
  \caption{Identified analytical (a) and neural network-based (b) conductivity decay laws against the experimental IST data over the $80$ cycles of the test: the smoothed mean of the four coupons, the band of one standard deviation in either side of it, and the curves predicted by the two identified laws.}
  \label{fig:ist_fit_spread_analytical_mlp}
\end{figure}

\begin{figure}[H]
  \centering
  \includegraphics[width=0.48\linewidth]{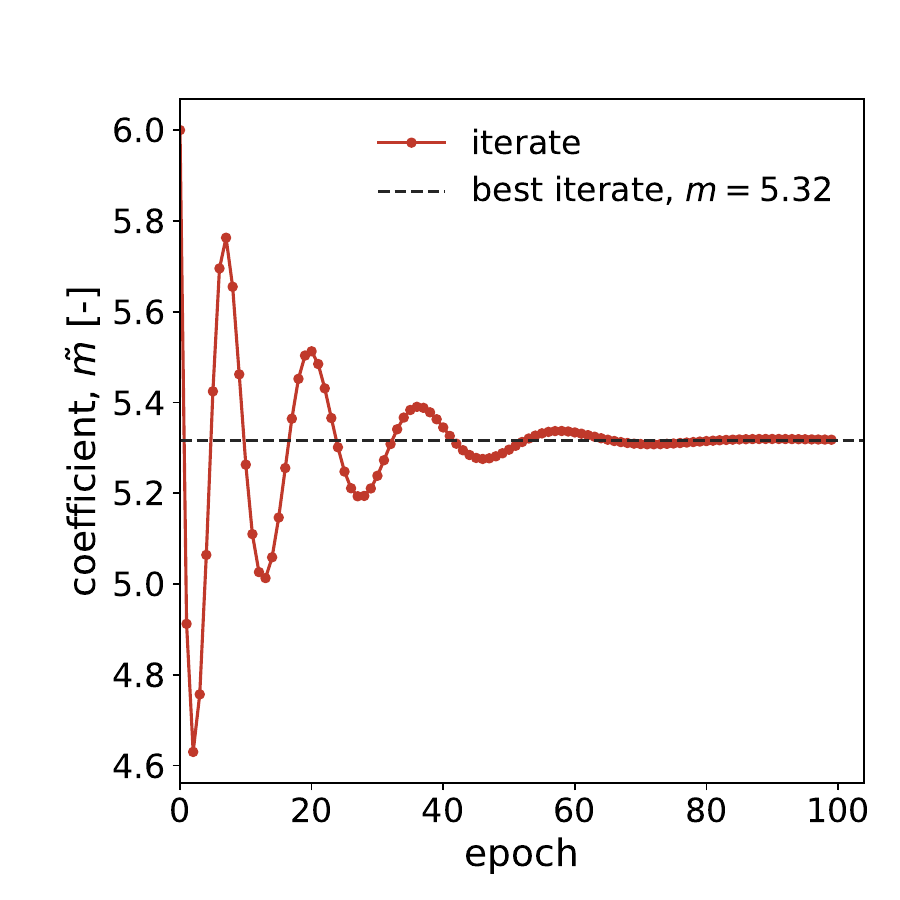}
  \caption{Trajectory of the power-law exponent $m$ over the identification, with the retained best iterate marked.}
  \label{fig:ist_m_trajectory}
\end{figure}

\paragraph{\textbf{Results}} Table \ref{tab:ist_identified} lists the recovered coefficients of the analytical laws, and Figure \ref{fig:ist_fit_spread} shows the predicted normalized resistance curves against the measured mean and its spread. We report that the variable-exponent law is the best of the five families by more than a factor of two, at an $NRMSE$ of $6.1\,\%$ against the $14.7\,\%$ of the Bruggeman percolation and the $16.3\,\%$ of the power law; the Voigt-power fit collapses onto the power law, with $\alpha \to 0$, and the one-parameter Maxwell--Garnett form trails the set. The minimization trajectory is visualized for the power-law exponent over one identification run in Figure \ref{fig:ist_m_trajectory}, where one observes $m$ starting from 6 and oscillating around the $m=5.32$ within a few epochs under the decaying learning rate. Remarkably, every constitutive law reproduces the mean more closely than the individual coupons do, which deviate from their own mean by at least $19\,\%$ $NRMSE$.
Across models, the $NRMSE$ values are mainly set by one systematic deviation -- an overshoot of the early cycles and an undershoot of the late ones, stemming from the porosity history, as the strain-controlled nucleation concentrates void growth in the first cycles. The variable-exponent law suppresses it by holding a gentle slope near $f_0$ and steepening as the porosity grows; its exponent $a + b f$ rising from $2.1$ at $f_0$ to $12.7$ at the largest porosity the window probes. It is, in fact, the only law to be fully within the experimental standard deviation uncertainty band for all 80 cycles (Figure \ref{fig:ist_fit_spread}), confirming our framework effectively recovers the PCB's conductivity decay behavior.

\begin{table}[H]
  \centering
  \caption{Identified coefficients on the measured IST curve, with the $NRMSE$ of Eq. \eqref{eq:femu_objective} computed against the smoothed mean.}
  \label{tab:ist_identified}
  \begin{tabular}{lllc}
    \hline
    law & $\seff / \sigma_{\mathrm{intact}}$ & coefficients & $NRMSE$ \\
    \hline
    variable exponent & $(1 - f)^{a + b f}$ & $a = 1.0$, $b = 37.9$ & $6.1\,\%$ \\
    Bruggeman percolation & $\langle 1 - f / f_{\mathrm{p}}\rangle_{+}^{t}$ & $f_{\mathrm{p}} = 0.446$, $t = 2.22$ & $14.7\,\%$ \\
    power law & $(1 - f)^{m}$ & $m = 5.32$ & $16.3\,\%$ \\
    Voigt power & $w (1 - f) + (1 - w)(1 - f)^{m}$ & $w \to 0$, $m = 5.35$ & $16.3\,\%$ \\
    Maxwell--Garnett & $(1 - f) / \left(1 + (L - 1) f\right)$ & $L = 7.08$ & $19.7\,\%$ \\
    unconstrained network & Section \ref{sec:exp3} & $1153$ weights & $9.2\,\%$ \\
    monotonicity-enforcing network & Section \ref{sec:exp3} & $1154$ weights & $16.7\,\%$ \\
    \hline
  \end{tabular}
\end{table}

Now shifting the attention to the neural network formulations, we report $NRMSE$ values of $9.2\%$, $12.3\%$ and $13.2\%$ for the unconstrained formulation and at $16.7\%$, $16.9\%$ and $17.2\%$ for the monotonicity-enforcing one, with the best networks for each class shown in Figure \ref{fig:ist_fit_spread_mlp}. The former depends more on its initialization, while the latter converges more consistently. Given that the variable law exponent achieves $NRMSE=6.1\%$ and maintains monotonicity, we tentatively attribute the poor performance of the constrained network to an optimization artifact rather than to the enforcing of monotonicity. Still, as for the analytical laws, the same initial resistance surge is observed, where both neural networks deviate more than the experimental standard deviation of the mean, before recovering it well for the later cycles.

The recovered laws of the two analytical formulations and the two networks over the probed porosity window compare as follows. The identification fixes a law only up to a multiplicative constant, with the analytical families relying on $\seff(0) = \sigma_{\mathrm{intact}}$ to pin the initial conductivity value, while the networks settle at an arbitrary level -- the unconstrained one above the intact value, which the observable does not penalize, the monotonicity-enforcing one below it. Remarkably, the variable exponent formulation and the unconstrained network, which achieve a better fit than the other two displayed formulations, share the same shape, observed as a gentle decay near $f_0$ that steepens with the porosity for the variable-exponent law and the unconstrained network, whereas the power law and the monotonicity-enforcing network fall fastest at the smallest porosities and flatten thereafter, leading to a poorer description of the data (higher $NRMSE$ in Table \ref{tab:ist_identified}). 




\clearpage
\section{Conclusions}
\label{sec:conclusion}

This work developed a differentiable FEMU framework aimed at identifying how conductivity degrades as a function of void-driven damage in porous metallic conductors. It solves a coupled electro-thermo-mechanical problem, recovering, from a global resistance history alone, the effective conductivity evolution as a function of porosity, $\seff(f)$, and, when unknown, the initial porosity as well as the intact conductivity. Our framework accepts any parameterized conductivity law -- classical analytical forms, unconstrained or constrained neural networks, from a single coefficient to thousands of weights -- and identifies it through the same differentiable coupled solve, with sensitivities obtained by automatic differentiation and nothing to adjust beyond the law's own parameterization and the optimizer. Existing and future models for the effective conductivity can thereby be tested and benchmarked against one another on equal terms, on synthetic and measured resistance histories alike, and the framework places no restriction on the sensing regime, admitting both the low-voltage one-way coupling exercised here and the high-current regime with Joule feedback.

Before any fit, a closed-form sensitivity shows that the resistance only supports the identification of the constitutive model at porosities that carry Joule dissipation, that the relative resistance increase is insensitive to the intact conductivity, and, through the Cram\'er--Rao bound, the uncertainty of a single fit in determining the parameters. Our framework is thoroughly verified on synthetic data across different virtual experiments, mimicking real experimental data. A known functional form is recovered within the scatter the bound predicts from a single converged fit; a withheld form is determined up to $1\%$ accuracy only over the dissipation interval of the specimen. Furthermore, released degrees of freedom compensate along identification valleys of the objective, as does the intact conductivity against the steepness of the constitutive law, and the initial porosity against the decay rate. The former pair is resolved at low noise, whereas the initial porosity cannot be recovered together with an unknown functional form. Overall, we conclude it is the diversity of the porosity states that carry dissipation, not the length of the resistance curve, that governs the discovery, so the calibration specimens must cover the porosity range of the intended application.

Beyond these synthetic experiments, we applied the method to real experimental data on printed circuit boards under thermal cycling. The discovery returned one consistent law shape across unrelated parameterizations -- a conductivity decaying gently near the initial porosity and steepening as it grows --, identifying the coefficients of several conductivity decay formulations within the experimental uncertainty of the data, as the porosity of the copper grows from $0.03$ to $0.31$. At best, an $NRMSE$ of 6.1\% was recovered, against 19\% experimental spread.

At this point, we circumscribe the validity regime of our framework, by explicitly acknowledging its limitations. First, as mentioned, the conductivity degradation is attributed to the void volume fraction alone, leaving out other resistivity contributions, which are indirectly absorbed into the identified law. This is, nonetheless, material-dependent and defensible for materials exhibiting pronounced void-dominated ductile damage; if applied to other materials, the assumption that all other damage mechanisms involved are being fused into a single one should be made explicit. Also, the law is likewise conditional on the porous-plasticity history supplied by the forward model, and, thus, can only be trusted over the dissipation interval of the fitted specimens. Moreover, the initial porosity is assumed homogeneous, and a uniform value fitted to a heterogeneous field falls below its volume mean. Additionally, we identify the experimental validation of the proposed framework with data collected on standard specimens as relevant work left for future research endeavors. Finally, further tests in the high-current regime, where Joule heating feeds back into the thermal and mechanical fields, and which the forward model already supports, could be performed to test the identification of thermal properties or the interactions between the different fields.
\clearpage
\appendix
\section{Material and geometric contributions to the measured
resistance}
\label{app:rtot_decomposition}

Herein the decomposition of Eq.~\eqref{eq:rtot_decomposition} on the three specimens of Section~\ref{sec:verification_setup} is quantified. Table \ref{tab:rtot_decomposition} reports the three drift factors $g_i = R_i(\varepsilon_{\mathrm{end}})/R_0$ at $10\%$ elongation for the power law at $m = 80$. On the uniform gauge of the unnotched bar the decomposition is multiplicative: $g_{\mathrm{tot}} = g_{\mathrm{mat}}\, g_{\mathrm{geo}}$ holds to numerical tolerance, and the material term could be recovered from the measurement by dividing out the computable geometric factor. On the notched geometries the factorization fails, since void growth and thinning are inhomogeneous. Recovering the material drift $\Delta\Rmat/R_0$ by dividing the geometric factor out of $\Rtot$ misestimates it by $24\%$ on NT20 and by $64\%$ on NT6. This error is a property of the geometry and conductivity law: On NT6 it varies between $50\%$ ($m = 1$) and $64\%$ ($m = 80$) while the steepness of the law changes by two orders of magnitude.

\begin{table}[H]
  \centering
  \caption{Decomposition of the resistance drift at $6\%$ elongation for the power law at $m = 80$, $f_0 = 0.03$, hexahedral octant meshes. The last column is the relative error on the material drift $\Delta\Rmat/R_0$ when the geometric factor is divided out of $\Rtot$.}
  \label{tab:rtot_decomposition}
  \begin{tabular}{lccccc}
    \hline
    specimen & $g_{\mathrm{mat}}$ & $g_{\mathrm{geo}}$ &
    $g_{\mathrm{mat}} g_{\mathrm{geo}}$ & $g_{\mathrm{tot}}$ &
    removal error \\
    \hline
    UT   & $1.172$ & $1.207$ & $1.415$ & $1.415$  & $0.008\%$ \\
    NT20 & $1.693$ & $1.265$ & $2.141$ & $2.349$  & $23.7\%$ \\
    NT6  & $5.987$ & $1.351$ & $8.089$ & $12.397$ & $63.9\%$ \\
    \hline
  \end{tabular}
\end{table}

The relative size of the geometric factor depends on the steepness of the law. At $m = 80$, the geometric term accounts for $3\%$ of the total resistance rise on NT6, against $95\%$ at $m = 1$, so the measured signal is dominated by the material term for the steep laws of interest.

\section[Derivation of the closed-form sensitivity]{Derivation of the closed-form sensitivity}
\label{app:closed_form_derivation}

This appendix derives Eq. \eqref{eq:element_sensitivity}. Taking the logarithm of the resistance in Eq. \eqref{eq:dissipation_fraction},
\begin{equation}
  \ln R_k = 2 \ln \Delta\varphi - \ln P_k .
\end{equation}
The potential difference $\Delta\varphi$ is imposed and does not change with $\sigma_e$, so that only $P_k$ contributes,
\begin{equation}
  \frac{\partial \ln R_k}{\partial \sigma_e} = -\frac{1}{P_k} \frac{\partial P_k}{\partial \sigma_e} .
\end{equation}
Inserting $\partial P_k / \partial \sigma_e = \int_{\Omega_e} |\nabla \varphi_k|^2 \, \mathrm{d}V$ from Eq. \eqref{eq:dP_dsigma} gives
\begin{equation}
  \frac{\partial \ln R_k}{\partial \sigma_e} = -\frac{1}{P_k} \int_{\Omega_e} |\nabla \varphi_k|^2 \, \mathrm{d}V ,
\end{equation}
and, since $\partial / \partial \ln \sigma_e = \sigma_e\, \partial / \partial \sigma_e$, multiplication by $\sigma_e$ yields the logarithmic derivative,
\begin{equation}
  \frac{\partial \ln R_k}{\partial \ln \sigma_e} = -\frac{\sigma_e}{P_k} \int_{\Omega_e} |\nabla \varphi_k|^2 \, \mathrm{d}V = -\,p_{e,k} ,
\end{equation}
where the last equality is the definition of $p_{e,k}$ in Eq. \eqref{eq:dissipation_fraction}.

\section[Experiment configurations]{Experiment configurations and supplementary results}
\label{app:experiment_configurations}

This appendix lists the configuration of every experiment of Section \ref{sec:synthetic_verification}, together with the detailed setups and the secondary tables and figures moved out of that section. The following choices are common to all experiments and are not repeated below. The forward model solves the octant mesh of the specimen with $512$ hexahedral elements under finite-strain kinematics, and the observable is the total resistance $\Rtot$ evaluated on the deformed configuration. Except where L-BFGS is stated, the optimizer is Adam with the learning rate decayed geometrically from $\eta_0$ to $\eta_{\mathrm{end}}$ over the epoch budget. Parameters that span orders of magnitude are stepped in logarithmic coordinates, so that one step is a fixed ratio rather than a fixed increment; network weights are stepped in linear coordinates. Where a gradient clip is listed, the gradient norm is capped at the specified before the step, except for L-BFGS, which runs without clipping.

Convergence is declared on two tests, both evaluated without reference to the true coefficients. The first is stationarity, i.e., the
scaled gradient
\begin{equation}
    g = \max_i \left| \theta_i \,
    \frac{\partial J}{\partial \theta_i} \right|
    \label{eq:scaled_gradient}
\end{equation}
must fall below $10^{-5}$ of its first-epoch value, which measures the change of a dimensionless objective and is therefore comparable across parameters of
different magnitude. The second applies on noisy data: The residual must reach $NRMSE \le 1.5\,s$, no model being able to reproduce data more closely than their noise. 
Neither test is applied before a minimum epoch count, listed with each experiment.
A fit that satisfies both stops early; otherwise, the full epoch budget is employed. Finally, every fit retains its best iterate along the optimization trajectory.

\subsection[Sampling windows of the specimens]{Sampling windows of the specimens}
\label{app:sampling}

\begin{figure}[H]
  \centering
  \begin{subfigure}{0.48\linewidth}
    \centering
    \includegraphics[width=\linewidth]{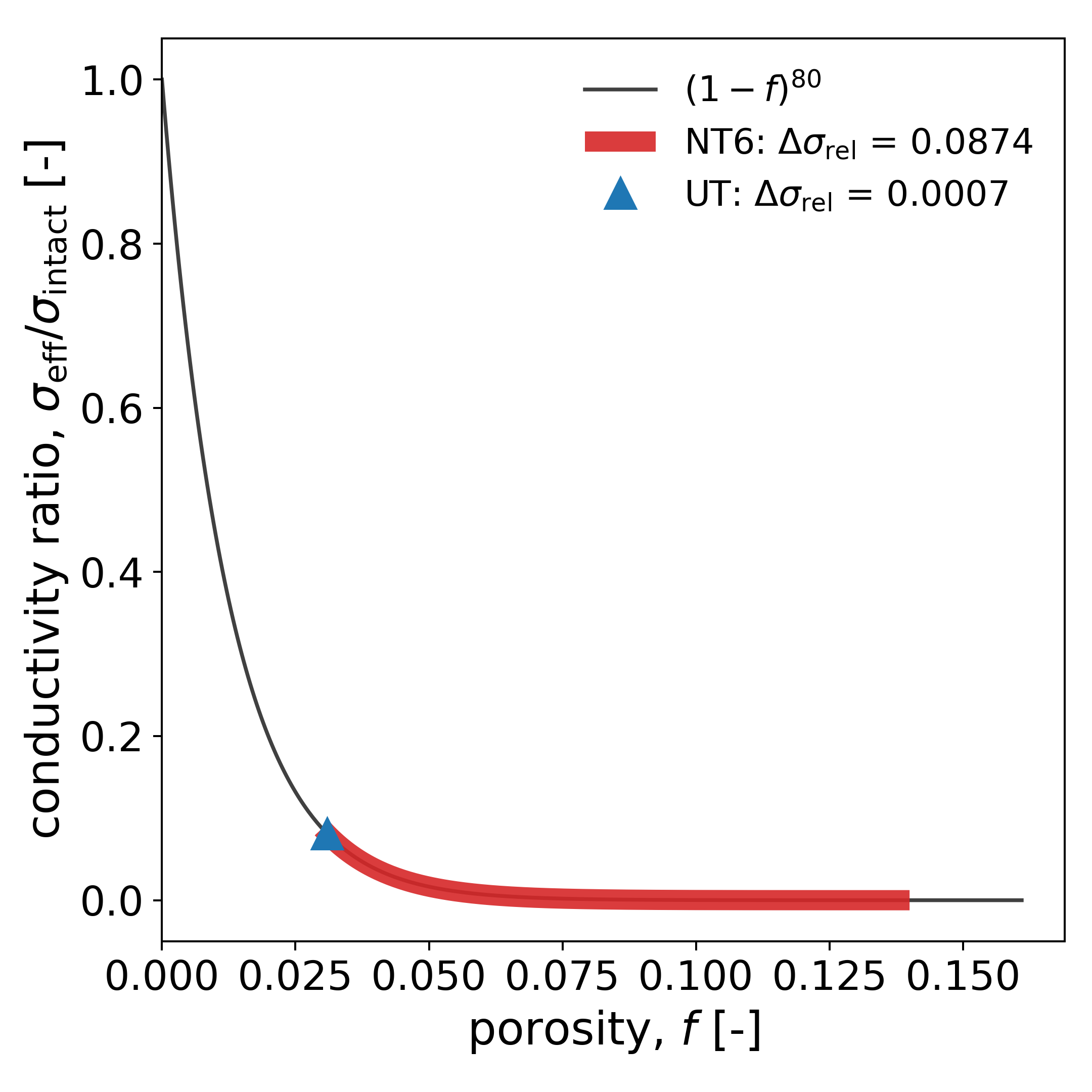}
    \caption{}
    \label{fig:law_sampling_arcs}
  \end{subfigure}
  \hfill
  \begin{subfigure}{0.48\linewidth}
    \centering
    \includegraphics[width=\linewidth]{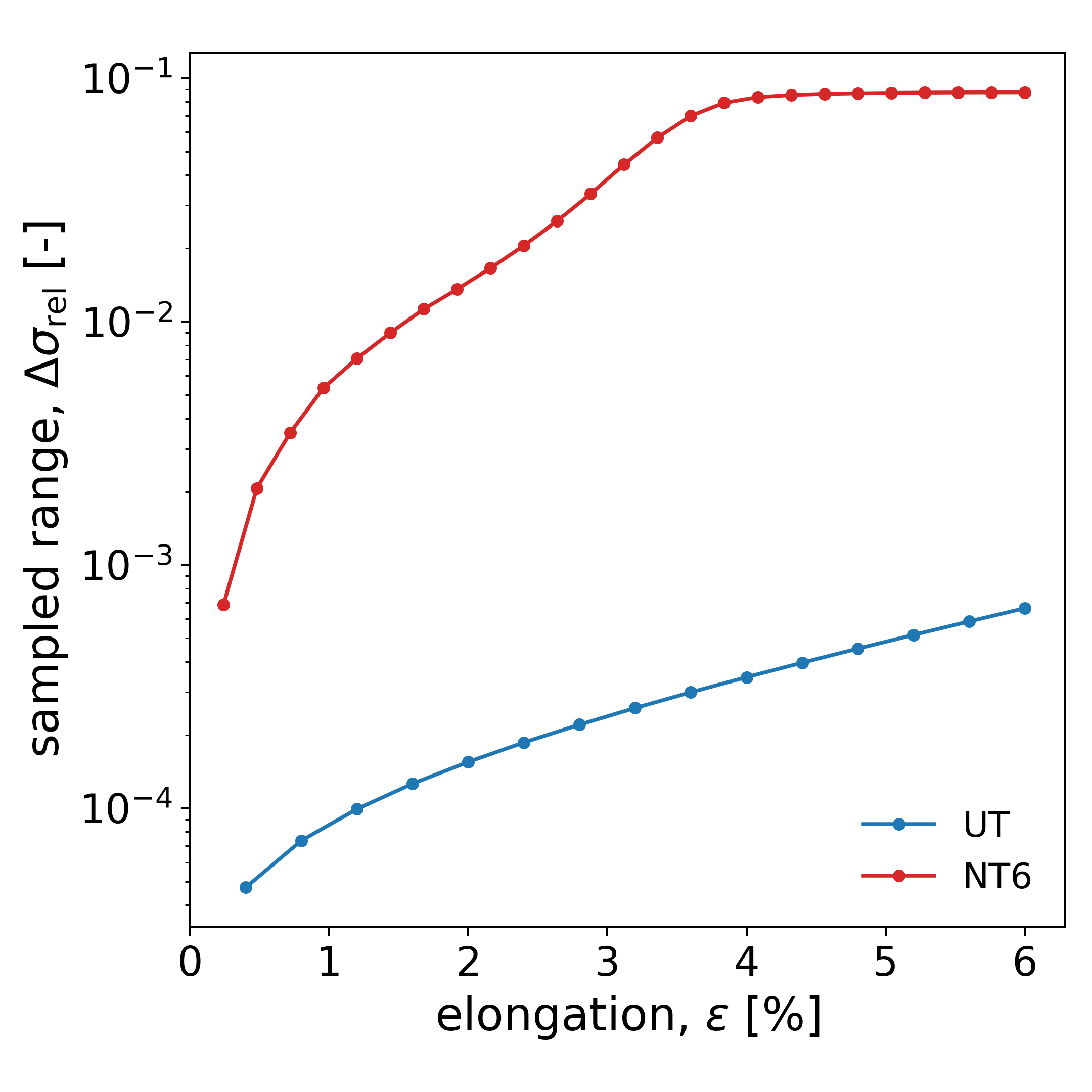}
    \caption{}
    \label{fig:law_sampling_range}
  \end{subfigure}
  \caption{Specimen sampling windows of the conductivity law, for the notched NT6 and the unnotched bar UT until 6\% elongation. (a) shows the conductivity range sampled by the NT6 and UT specimens against the constitutive law $(1-f)^{80}$ (black), and (b) plots $\Delta\sigma_{\mathrm{rel}}$ (Table \ref{tab:probed_range}) against elongation.}
  \label{fig:law_sampling}
\end{figure}

Figure \ref{fig:law_sampling} complements Table \ref{tab:probed_range} of Section \ref{sec:closed_form_sensitivity}.

\subsection{Robustness to measurement noise (Section \ref{sec:exp2})}
\label{app:exp2}
\paragraph{\textbf{Settings}}

\begin{table}[H]
  \centering
  \caption{Section \ref{sec:exp2}: Robustness to measurement noise.}
  \label{tab:cfg_exp2}
  \begin{tabular}{ll}
    \hline
    specimen, truth & NT6 with power law at $m = 2$, $5$, $80$, $100$ \\
    data & $25$ increments; $s \in \{10^{-3}, 10^{-2}, 3\times10^{-2}, 10^{-1}, 2\times10^{-1}\}$ \\
    realizations & $3$ seeded noise draws per level \\
    unknown & $\Tilde{m}$ \\
    optimizer & Adam, logarithmic coordinates \\
    epoch budget & $600$ ($m = 80$), $1500$ ($m = 2, 5, 100$), minimum $25$ \\
    stationarity & $g$ below $10^{-5}$ ($m = 80$), $10^{-10}$ ($m = 2, 5, 100$) of its initial value \\
    learning rate & $0.2 \to 10^{-4}$ \\
    gradient clip & $1.0$ \\
    starts & $1$ per curve, log-uniform on $[1, 200]$ \\
    bounds & none \\
    \hline
  \end{tabular}
\end{table}

We consider five relative noise levels $s \in \{10^{-3}, 10^{-2}, 3\times10^{-2}, 10^{-1}, 2\times10^{-1}\}$ and three random realizations per level. One fit is run per noisy curve, from a starting exponent drawn log-uniformly on $\Tilde{m} \in [1, 200]$. Four cases are considered for the exponent $m$ of the power law formulation, $m = 2$, $m = 5$, $m = 80$, and $m = 100$, spanning from a weakly nonlinear conductivity decay to a steep one. 
The Adam optimizer is used, with the hyperparameters and the remaining settings given in Table \ref{tab:cfg_exp2}.


\subsection{Uncertainty quantification of the identified law (Section \ref{sec:exp5})}
\label{app:exp5}

\begin{table}[H]
  \centering
  \caption{Section \ref{sec:exp5}: Uncertainty quantification of the identified law. 
  }
  \label{tab:cfg_exp5}
  \begin{tabular}{ll}
    \hline
    specimen, truth & NT6 with power law at $m = 80$ \\
    observable & $\Rtot$ on the deformed configuration \\
    data & $25$ increments; $s = 3\times10^{-3}$ \\
    realizations & 100 \\
    unknown & $\Tilde{m}$ \\
    optimizer & Adam, logarithmic coordinates \\
    epoch budget & $600$, minimum $25$ \\
    learning rate & $0.2 \to 10^{-4}$ \\
    gradient clip & $1.0$ \\
    starts & $1$ per curve, $\Tilde{m}=20$ \\
    bounds & $\Tilde{m} \in [0.5, 150]$ \\
    \hline
  \end{tabular}
\end{table}

\subsection{Unknown functional form (Section \ref{sec:exp3})}
\label{app:exp3}
\paragraph{\textbf{Settings}}

The four candidate classes carry different parameter counts and
need different budgets, so each is configured separately. The
network weights are stepped in linear coordinates, not being
scale-like quantities.

\begin{table}[H]
  \centering
  \caption{Section \ref{sec:exp3}: Unknown functional form. Common to all candidates: NT6, targets at $m = 80$ carrying the noise levels of Section \ref{sec:exp2} with three seeded realizations per level, $25$ increments, Adam, one random start per candidate shared by every level and realization, stopping threshold $NRMSE \le 1.5\,s$, no bounds on any parameter. At $s \le 10^{-2}$, the variable exponent runs L-BFGS with a strong-Wolfe line search, restarted after $3$ stalled iterations by five Adam steps at $10^{-4}$, within $a \in [0.5, 120]$, $b \in [10^{-6}, 100]$.}
  \label{tab:cfg_exp3}
  \begin{tabular}{lcccc}
    \hline
    candidate & parameters & epochs & $\eta_0 \to \eta_{\mathrm{end}}$ & coordinates \\
    \hline
    variable exponent & $2$ & $600$ & $0.2 \to 10^{-4}$ & logarithmic \\
    variable exponent, $s \le 10^{-2}$ & $2$ & $1000$ & L-BFGS & logarithmic \\
    Bruggeman percolation & $2$ & $600$ & $0.2 \to 10^{-4}$ & logarithmic \\
    unconstrained network & $1153$ & $2000$ & $5\times10^{-2} \to 10^{-4}$ & linear \\
    unconstrained network, $s \le 10^{-2}$ & $1153$ & $6000$ & $10^{-2} \to 10^{-5}$ & linear \\
    monotonicity-enforcing network & $1154$ & $12000$ & $5\times10^{-3} \to 5\times10^{-5}$ & linear \\
    \hline
  \end{tabular}
\end{table}

The targets carry five noise levels $s \in \{10^{-3}, 10^{-2}, 3\times10^{-2}, 10^{-1}, 2\times10^{-1}\}$, with three seeded realizations per level. The starting values are drawn at random once per candidate and shared by every level and realization. The Adam optimizer is used, with the stopping threshold of each fit set by the noise level of its target and the remaining settings reported in Table \ref{tab:cfg_exp3}. At $s \le 10^{-2}$, the variable exponent is refitted with L-BFGS in logarithmic coordinates, bounded to $a \in [0.5, 120]$ and $b \in [10^{-6}, 100]$ since an unbounded first step rendered the electrical system non-positive-definite. The unconstrained network relies on a longer Adam schedule.

\begin{figure}[H]
  \centering
  \includegraphics[width=0.6\linewidth]{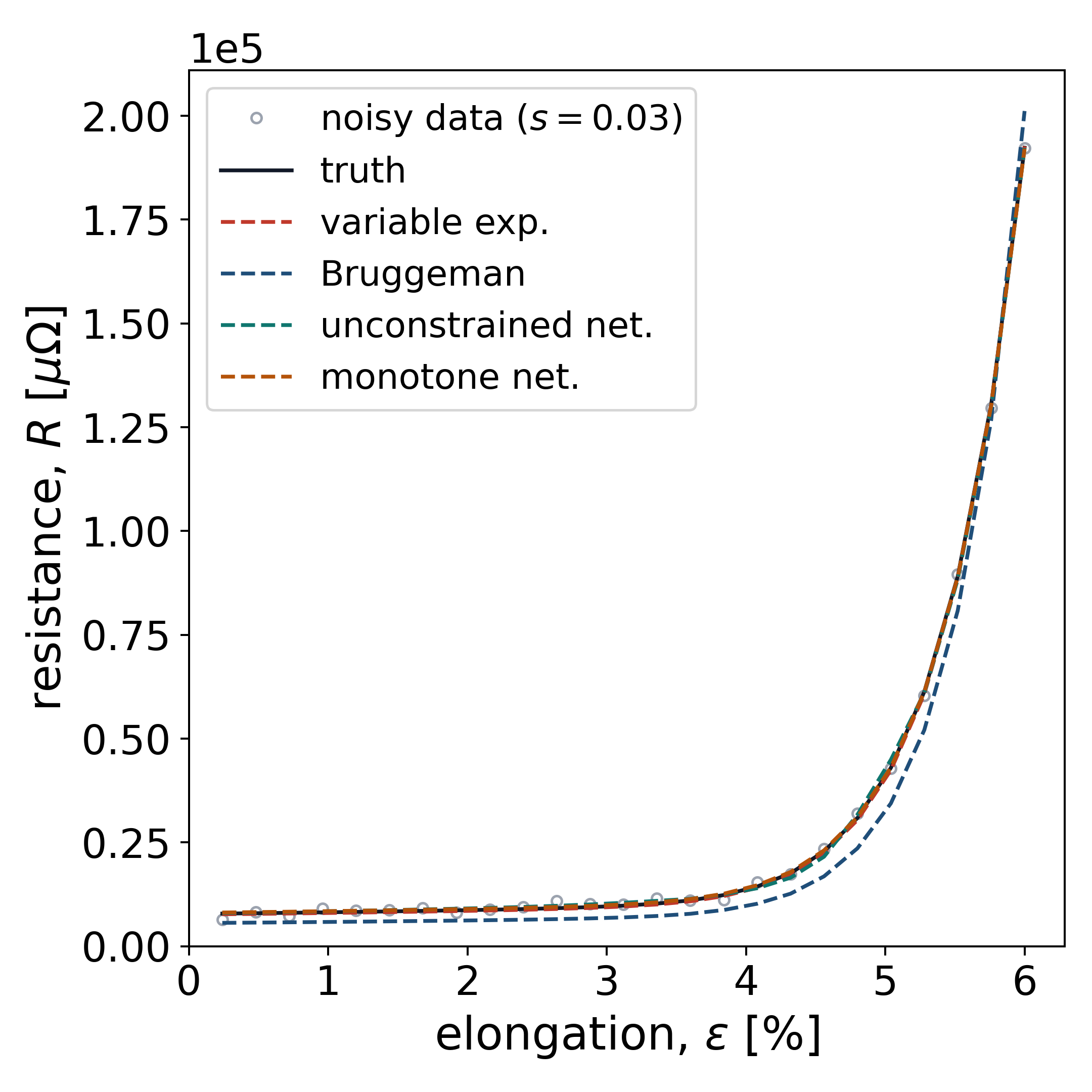}
  \caption{One noisy realization at $s = 3\times10^{-2}$ against the noiseless truth and the fitted curves of the candidate classes.}
  \label{fig:exp3_resistance}
\end{figure}

\subsection{Releasing the intact conductivity (Section \ref{sec:exp4})}
\label{app:exp4}
\paragraph{\textbf{Settings}}

\begin{table}[H]
  \centering
  \caption{Section \ref{sec:exp4}: Releasing the intact conductivity.}
  \label{tab:cfg_exp4}
  \begin{tabular}{ll}
    \hline
    specimen, truth & NT6; power law at $m = 80$, $\Tilde{\sigma}_{\mathrm{intact}}/\sigma_{\mathrm{intact}} = 1$ \\
    data & noisy curves of Section \ref{sec:exp2} resp. \ref{app:exp2}, five levels, three  realizations \\
    unknowns & $\Tilde{m}$, $\Tilde{\sigma}_{\mathrm{intact}}$ \\
    optimizer & L-BFGS, strong-Wolfe line search, logarithmic coordinates, no gradient clip \\
    iteration budget & $120$, minimum $25$; $300$ at $s \le 10^{-2}$ \\
    restarts & line search is restarted after $3$ iterations without progress \\
    restart steps & five Adam steps at rate $10^{-2}$; $10^{-4}$ at $s \le 10^{-2}$ \\
    stationarity & gradient below $10^{-5}$ of its initial norm; $10^{-4}$ at $s \le 10^{-2}$ \\
    starts & $50$ per curve, uniform: $\Tilde{m}$ on $[1, 120]$,  $\Tilde{\sigma}_{\mathrm{intact}}/\sigma_{\mathrm{intact}}$ on $[0.5, 2]$ \\
    bounds & $\Tilde{m} \in [0.5, 120]$, $\Tilde{\sigma}_{\mathrm{intact}}/\sigma_{\mathrm{intact}} \in [0.5, 2]$ \\
    \hline
  \end{tabular}
\end{table}

The targets are the noisy NT6 curves obtained with $\seff/\sigma_{\mathrm{intact}} = (1-f)^{80}$ together with five relative noise levels $s \in \{10^{-3}, 10^{-2}, 3\times10^{-2}, 10^{-1}, 2\times10^{-1}\}$ and three random realizations per level. Fifty random starts are run per noisy curve, i.e., $150$ fits per noise level, with $\Tilde{m}$ drawn uniformly on $[1, 120]$ and $\Tilde{\sigma}_{\mathrm{intact}}/\sigma_{\mathrm{intact}}$ on $[0.5, 2]$. Each fit runs $120$ L-BFGS iterations with a strong-Wolfe line search in logarithmic parameter coordinates, with the settings of Table \ref{tab:cfg_exp4}. At $s \le 10^{-2}$, the budget is $300$ iterations and the restart after a stalled line search, five Adam steps, uses a learning rate of $10^{-4}$ instead of $10^{-2}$, since the larger step moves the iterate away from the bottom of the narrow valley in which the minimum lies. No ground truth enters the reporting: A fit is admissible if it reproduces its data to within the noise, $NRMSE \le 1.5\,s$, and the three fits of lowest $NRMSE$ per level are the ones tabulated, their law deviation being evaluated only afterwards.

\begin{table}[H]
  \centering
  \caption{The three fits of lowest $NRMSE$ at each noise level,
  selected without reference to the truth $(80, 1)$; the law
  deviation is evaluated afterwards. At $s \le 10^{-2}$, the three coincide, since all starts on a curve end on one pair.}
  \label{tab:exp4_best}
  \begin{tabular}{ccccc}
    \hline
    $s$ &  $\Tilde{m}$ &
     $\Tilde{\sigma}_{\mathrm{intact}}/\sigma_{\mathrm{intact}}$ &
    $NRMSE$ & $d_{\seff}$ \\
    \hline
    $10^{-3}$ & $80.01$ & $1.000$ & $8.6\times10^{-4}$ & $3.7\times10^{-4}$ \\
     & $80.01$ & $1.000$ & $8.6\times10^{-4}$ & $3.7\times10^{-4}$ \\
     & $80.01$ & $1.000$ & $8.6\times10^{-4}$ & $3.7\times10^{-4}$ \\
    \hline
    $10^{-2}$ & $80.09$ & $1.006$ & $8.2\times10^{-3}$ & $5.0\times10^{-3}$ \\
     & $80.09$ & $1.006$ & $8.2\times10^{-3}$ & $5.0\times10^{-3}$ \\
     & $80.09$ & $1.006$ & $8.2\times10^{-3}$ & $5.0\times10^{-3}$ \\
    \hline
    $3\times10^{-2}$ & $80.02$ & $1.003$ & $0.029$ & $2.4\times10^{-3}$ \\
     & $81.78$ & $1.140$ & $0.033$ & $8.4\times10^{-2}$ \\
     & $80.83$ & $1.046$ & $0.034$ & $5.5\times10^{-2}$ \\
    \hline
    $10^{-1}$ & $80.84$ & $1.045$ & $0.082$ & $5.7\times10^{-2}$ \\
     & $80.94$ & $1.068$ & $0.083$ & $4.8\times10^{-2}$ \\
     & $78.53$ & $0.881$ & $0.085$ & $7.9\times10^{-2}$ \\
    \hline
    $2\times10^{-1}$ & $80.80$ & $1.055$ & $0.166$ & $4.4\times10^{-2}$ \\
     & $81.83$ & $1.143$ & $0.168$ & $8.6\times10^{-2}$ \\
     & $78.91$ & $0.928$ & $0.170$ & $6.1\times10^{-2}$ \\
    \hline
  \end{tabular}
\end{table}

\subsection{Releasing the initial porosity (Section \ref{sec:exp6})}
\label{app:exp6}
\paragraph{\textbf{Settings}}

The porosity enters the mechanical solve, so the void history is re-solved at every epoch and its derivative with respect to $f_0$ is obtained from one finite differences at a relative step of $10^{-3}$. The learning rate is held at its initial value over the first half of the budget, with the two unknowns starting orders of magnitude apart.

\begin{table}[H]
  \centering
  \caption{Section \ref{sec:exp6}: Initial porosity released, functional form known.}
  \label{tab:cfg_exp6}
  \begin{tabular}{ll}
    \hline
    specimen, truth & NT6; power law at $m = 80$;
    $f_0 \in \{10^{-4}, 10^{-3}, 10^{-2}, 3\times10^{-2}\}$ \\
    data & $100$ increments to $6\%$ elongation;
    $s \in \{3\times10^{-2}, 10^{-1}, 2\times10^{-1}\}$ \\
    realizations & $10$ seeded noise draws per level \\
    unknowns & $\Tilde{m}$, $\Tilde{f}_0$ \\
    forward & coupled; two mechanical paths per epoch \\
    optimizer & Adam, logarithmic coordinates \\
    epoch budget & $80$, minimum $10$ \\
    stopping &  residual at the noise of the data and
    $g \le 10^{-5} g_0$; \\
    & reached by $5$ of the $547$ fits, the rest running out of budget \\
    learning rate & $0.2 \to 10^{-2}$, held for $40$ epochs \\
    gradient clip & $1.0$ \\
    starts & $5$ per curve; $\Tilde{m}$ uniform on $[10, 150]$, $\Tilde{f}_0$ log-uniform on
    $[10^{-4}, 3\times10^{-2}]$ \\
    bounds & $\Tilde{m} \in [0.5, 200]$, $\Tilde{f}_0 \in [10^{-5}, 0.05]$ \\
    \hline
  \end{tabular}
\end{table}


With $f_0$ unknown, each update of the parameters also changes the mechanical solution, and the complete sequentially-coupled forward electric-thermo-mechanical simulation must be performed inside the optimization loop (cf. Figure \ref{fig:method_overview}).

The truth is generated from $\seff/\sigma_{\mathrm{intact}} = (1-f)^{80}$ with four different initial porosity values $f_0 \in \{10^{-4}, 10^{-3},10^{-2}, 3\times10^{-2}\}$, each subjected to Gaussian noise at $s \in \{3\times10^{-2},10^{-1}, 2\times10^{-1}\}$ with ten realizations each. The loading path is run to $6\%$ elongation in $100$ increments and all the thermal, electrical and mechanical fields are re-solved at every parameter update. Both unknowns are initialized from random starts, $\Tilde{m}$ drawn uniformly from $[10,\, 150]$ and $\Tilde{f}_0$ log-uniform from $[10^{-4},\, 3\times10^{-2}]$, and are bounded by $\Tilde{m} \in [0.5,\, 200]$ and $\Tilde{f}_0 \in [10^{-5},\, 5\times10^{-2}]$. The Adam optimizer is used for 80 iterations, with additional settings in Table \ref{tab:cfg_exp6}. A fit stops when the epoch budget is exhausted or the gradient test of Eq. \eqref{eq:scaled_gradient} is met, given the higher computational cost involved of solving the coupled problem. For each $(f_0, s)$ pair, $50$ fits are run, $10$ realizations by $5$ starts, and the one that achieved the lowest $NRMSE$ (Eq. \eqref{eq:femu_objective}) is reported.

\begin{figure}[H]
  \centering
  \begin{subfigure}{0.48\linewidth}
    \centering
    \includegraphics[width=\linewidth]{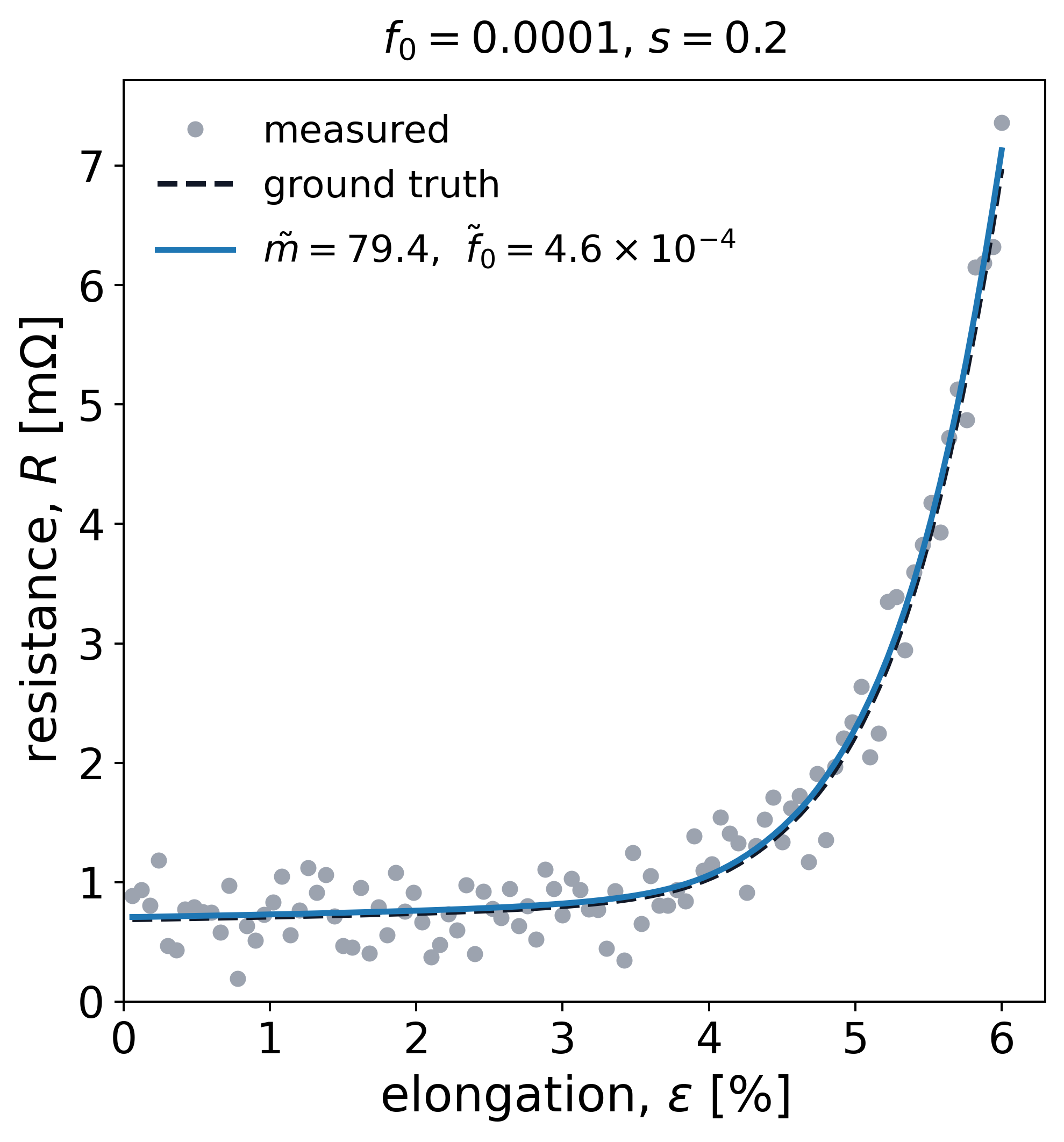}
    \caption{}
    \label{fig:exp6_case_low_f0}
  \end{subfigure}
  \hfill
  \begin{subfigure}{0.48\linewidth}
    \centering
    \includegraphics[width=\linewidth]{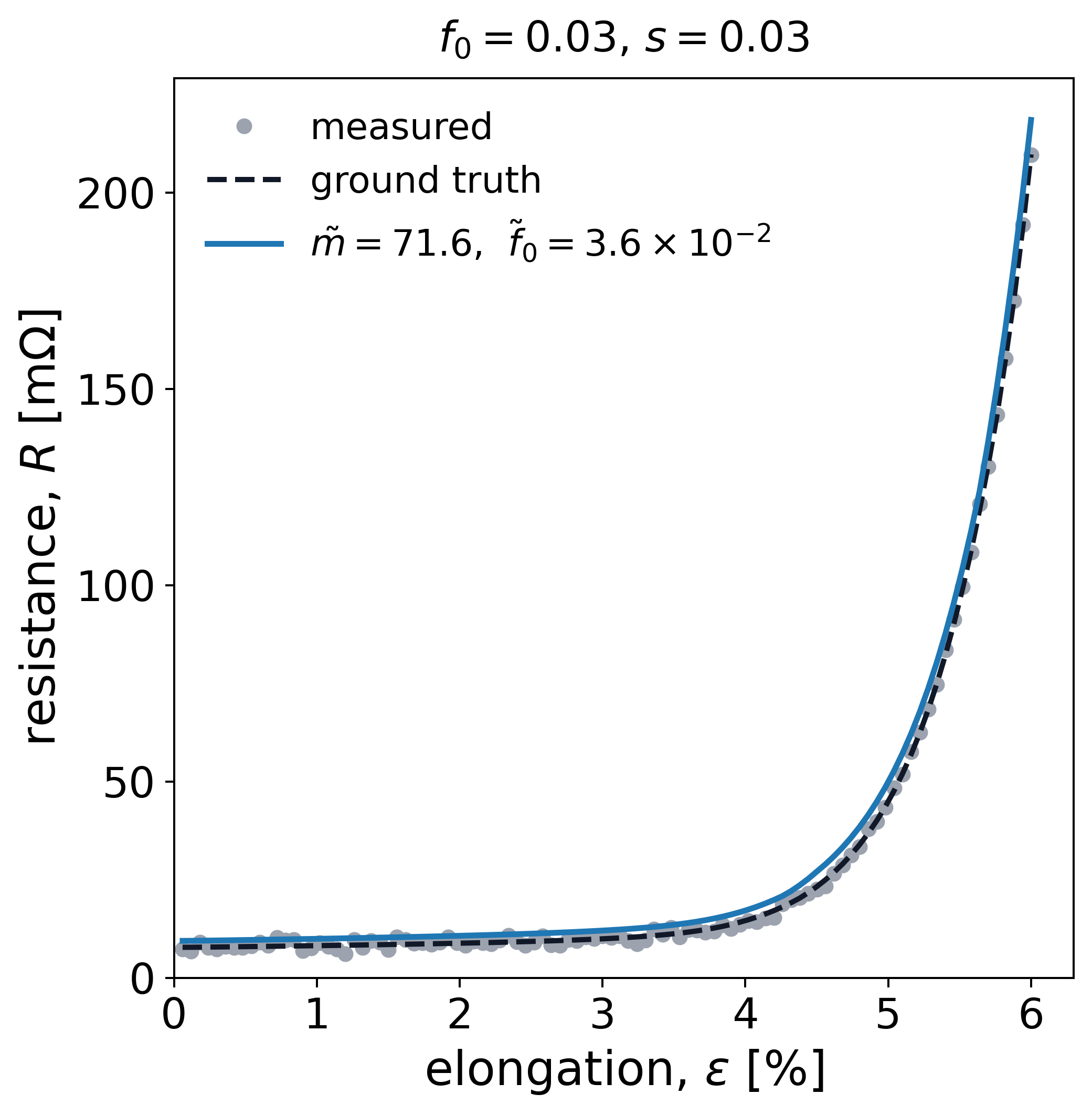}
    \caption{}
    \label{fig:exp6_case_high_f0}
  \end{subfigure}
  \caption{Resistance curve of the reported fit against the data it was fitted to and the generating truth, for two cases (a) $f_0 = 10^{-4}$ at $s = 2\times10^{-1}$, and (b) $f_0 = 3\times10^{-2}$ at $s = 3\times10^{-2}$.}
  \label{fig:exp6_two_cases}
\end{figure}

\begin{figure}[H]
  \centering
  \includegraphics[width=0.48\linewidth]{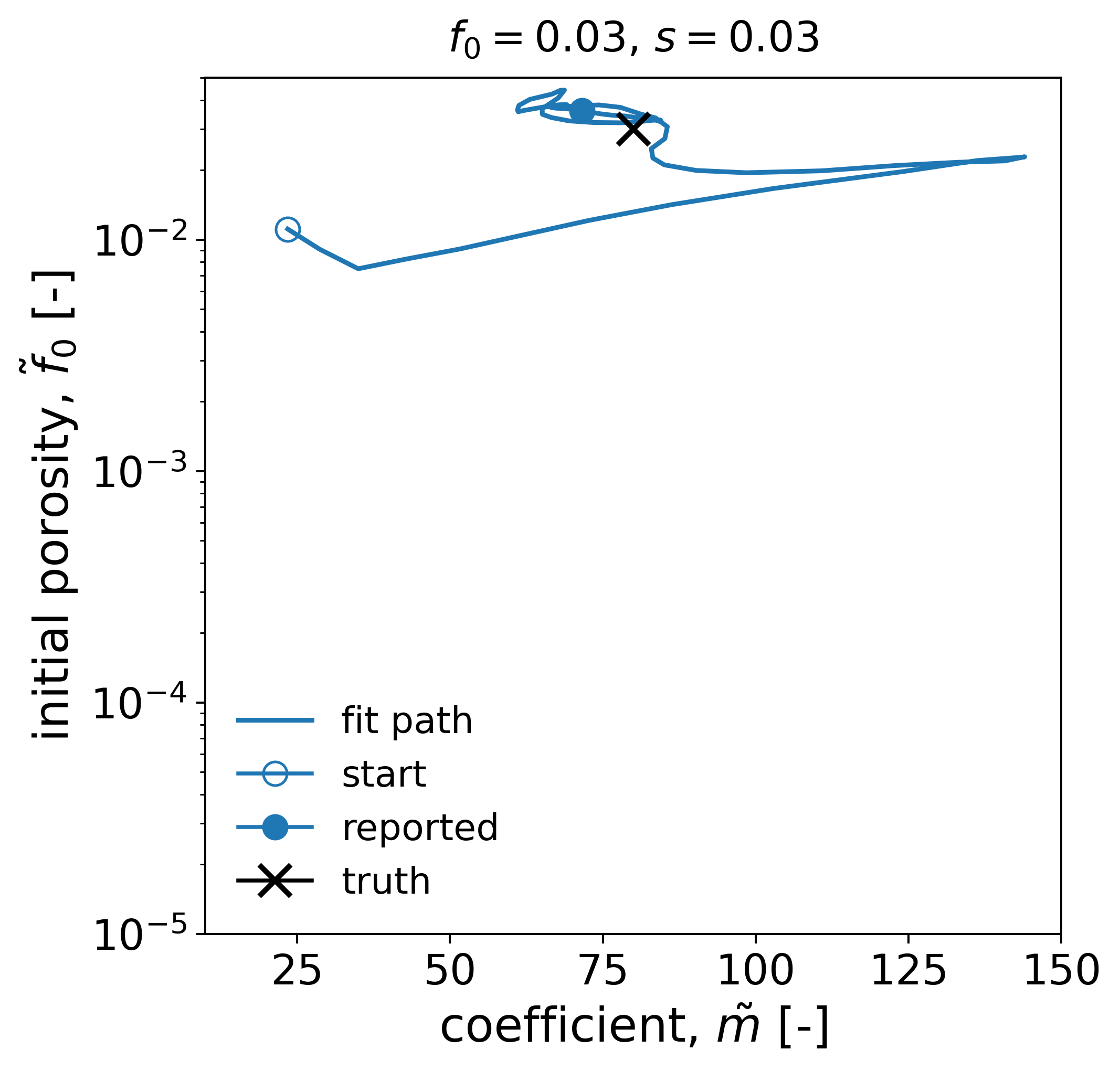}
  \caption{Trajectory 
  for $f_0 = 3\times10^{-2}$ at $s = 3\times10^{-2}$. }
  \label{fig:exp6_single_path}
\end{figure}

\subsection{Fitting the porosity and the constitutive model (Section \ref{sec:exp7})}
\label{app:exp7}
\paragraph{\textbf{Settings}}

\begin{table}[H]
  \centering
  \caption{Section \ref{sec:exp7}: Initial porosity released, functional form unknown. Common to all three candidates: NT6, $100$ increments, the targets of Section \ref{sec:exp6} resp. \ref{app:exp6}, coupled forward, Adam, epoch budget $80$ with a minimum of $10$, gradient clip $1.0$, three starts, $\Tilde{f}_0$ drawn log-uniform on $[10^{-4}, 3\times10^{-2}]$ and bounded to $[10^{-5}, 0.05]$. The Bruggeman coefficients are additionally bounded to $\Tilde{f}_{\mathrm{p}} \in [0.08, 0.9]$ and $\Tilde{t} \in [0.2, 12]$; the network weights are unbounded.}
  \label{tab:cfg_exp7}
  \begin{tabular}{lccc}
    \hline
    candidate & parameters & $\eta_0 \to \eta_{\mathrm{end}}$ & coordinates \\
    \hline
    Bruggeman percolation & $2$ and $\Tilde{f}_0$ & $10^{-1} \to 10^{-3}$ & logarithmic \\
    unconstrained network & $1153$ and $\Tilde{f}_0$ & $5\times10^{-2} \to 10^{-4}$ & weights linear, $\Tilde{f}_0$ logarithmic \\
    monotonicity-enforcing network & $1154$ and $\Tilde{f}_0$ & $5\times10^{-3} \to 5\times10^{-5}$ & weights linear, $\Tilde{f}_0$ logarithmic \\
    \hline
  \end{tabular}
\end{table}

Section \ref{sec:exp7} assumes the initial porosity and the constitutive laws to be unknown. 

The targets are carried over from Section \ref{sec:exp6} -- the same four porosities, the same three noise levels with the same ten noise realizations per level, the same ground truth -- and the same coupled forward problem is re-solved at every update, but the law is now searched over candidate classes rather than over one coefficient. Three candidates are fitted: The Bruggeman-percolation form of Eq. \eqref{eq:bruggeman_percolation}, which carries a cutoff the truth does not have, the unconstrained network of Section \ref{sec:exp3}, and its monotonicity-enforcing counterpart. Each noisy curve is fitted from three random starts, i.e. up to $30$ fits per $(f_0, s)$ pair and candidate, and the fit reported for each case features the lowest $NRMSE$ among them. The Adam optimizer is used, with the settings of Table \ref{tab:cfg_exp7}.

\paragraph{\textbf{Supplementary results}}\phantomsection\label{app:exp7_results}

The results for the Bruggeman formulation are reported in Table \ref{tab:exp7_recovery}. The curve is reproduced in most cases, with the residual reaching the noise of its data in half of the $(f_0, s)$ pairs, and missing it when either the noise is lowest or the porosity is the reference $3\times10^{-2}$. The porosity is over-estimated by a factor of $1.1$ to $27$. Along the same line, the constitutive model reports $d_{\seff}$ never below $0.61$ and above 1 in three cases. The recovered $\Tilde{f}_{\mathrm{p}}$ lands between $0.095$ and $0.172$, inside or just beyond the full interval the specimen populates in the ground truth, balancing it with an exponent between $4.8$ and $12$. 

\begin{figure}[H]
  \centering
  \begin{subfigure}{0.48\linewidth}
    \centering
    \includegraphics[width=\linewidth]{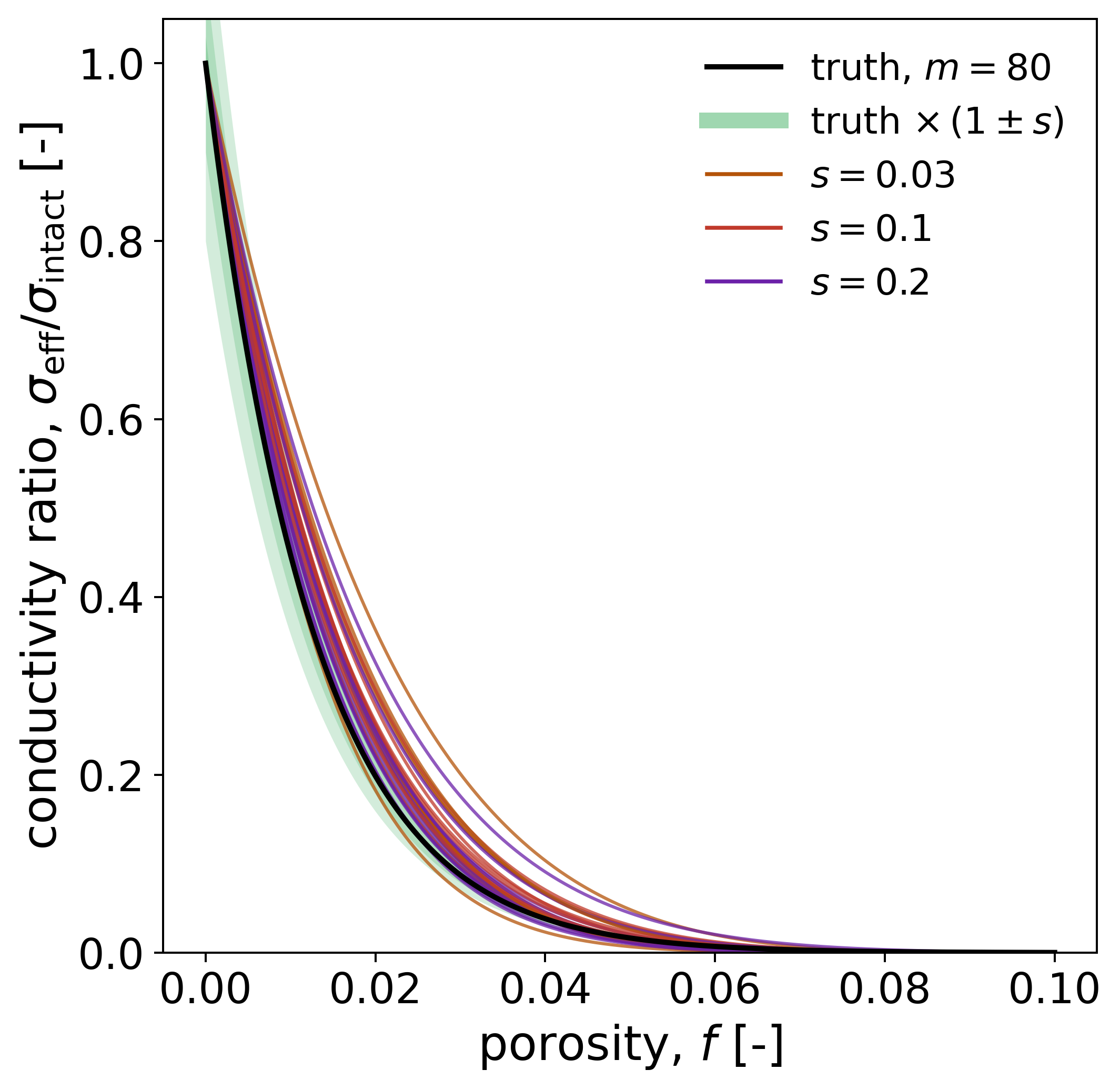}
    \caption{}
    \label{fig:exp7_laws_fits}
  \end{subfigure}
  \hfill
  \begin{subfigure}{0.48\linewidth}
    \centering
    \includegraphics[width=\linewidth]{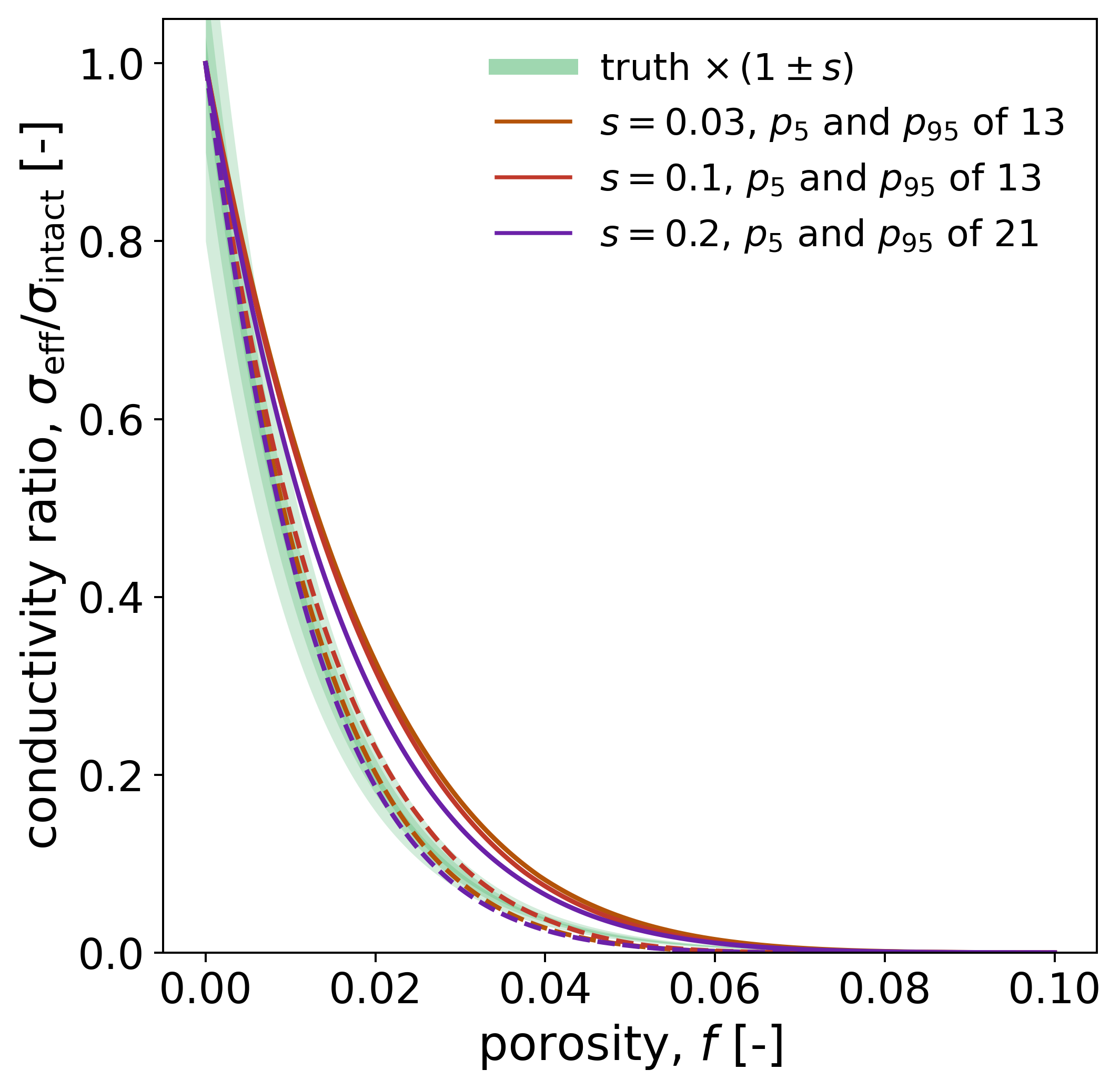}
    \caption{}
    \label{fig:exp7_laws_band}
  \end{subfigure}
  \\[0.6em]
  \begin{subfigure}{0.48\linewidth}
    \centering
    \includegraphics[width=\linewidth]{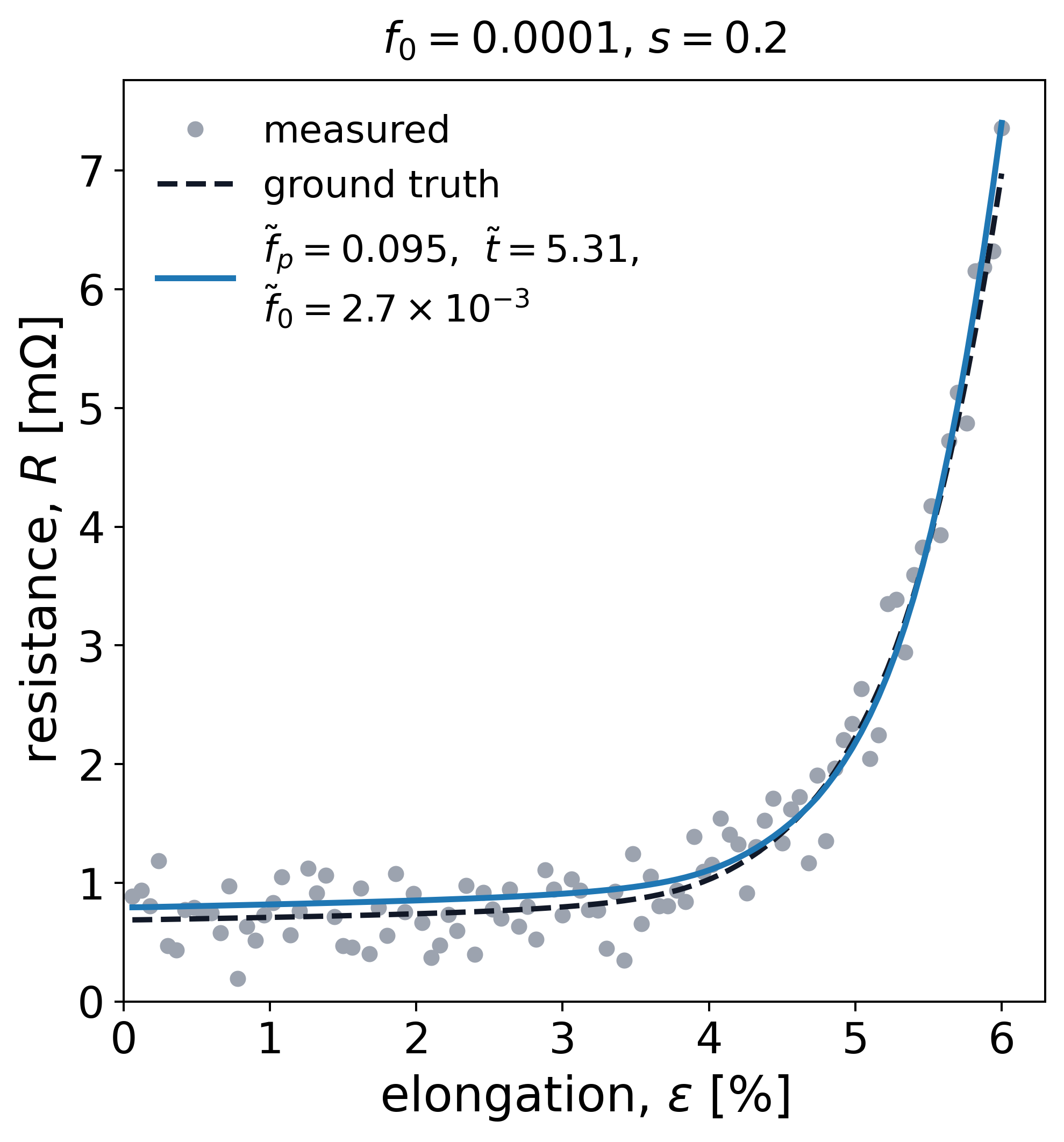}
    \caption{}
    \label{fig:exp7_case_s2e-1}
  \end{subfigure}
  \hfill
  \begin{subfigure}{0.48\linewidth}
    \centering
    \includegraphics[width=\linewidth]{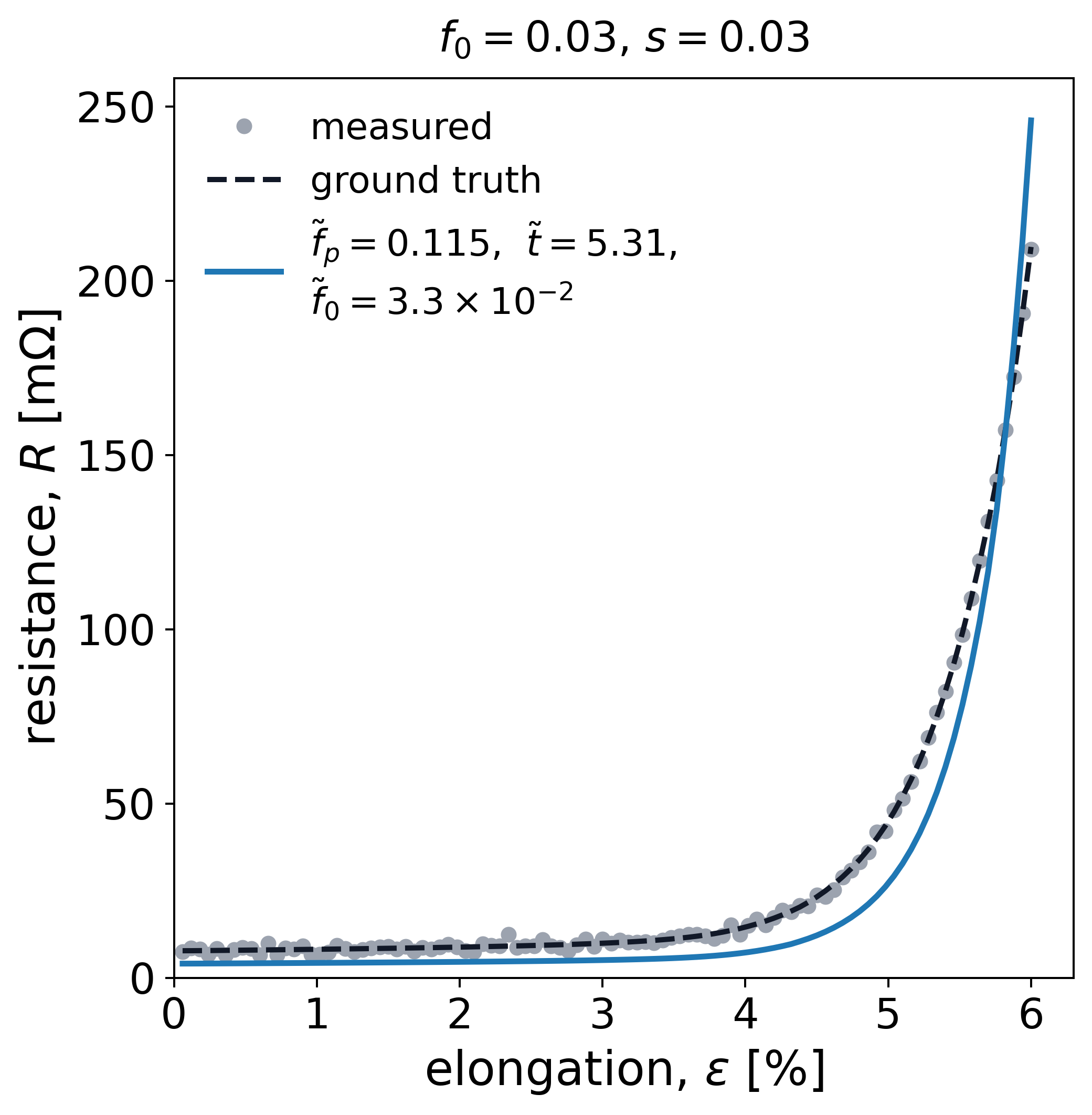}
    \caption{}
    \label{fig:exp7_case_s3e-2}
  \end{subfigure}
  \caption{The law recovered with the Bruggeman-percolation candidate, the functional form withheld, against the power-law truth with noise corridor $\left(1 \pm s\right)$ (green): (a) The fits that recover the porosity within a factor of $1.5$, coloured by noise level; (b) the pointwise $5$th and $95$th percentiles of those same fits at each noise level, dashed and solid, respectively, over the counts given in the legend. (c) and (d) the resistance curve of the fit with the lowest-$NRMSE$ against its data and the truth, for (c) $f_0 = 10^{-4}$ at $s = 2\times10^{-1}$ and (d) $f_0 = 3\times10^{-2}$ at $s = 3\times10^{-2}$.}
  \label{fig:exp7_laws}
\end{figure}

Looking at the recovered constitutive laws, the fits follow the truth up to $f \approx 0.01$ and then spread above it over $f \approx 0.01$--$0.04$, decaying more slowly than the power law before their cutoff at $\tilde{f}_{\mathrm{p}} \approx 0.1$--$0.17$ forces them to zero (Figure \ref{fig:exp7_laws_fits}). Below $\seff/\sigma_{\mathrm{intact}} \sim 10^{-2}$, where the notch supplies little data, the fits cross the truth and fall below it towards their cutoff. This deviation is only recorded for the $95$th percentile of the ensemble, whereas the $5$th lies on the truth's noise corridor, irrespective of the noise level. 
Comparing with the fitted resistance curves, a good agreement is obtained for the case with $f_0 = 10^{-4}$ at $s = 2\times10^{-1}$, essentially overlapping with the noisy data everywhere, whereas the prediction for $f_0 = 3\times10^{-2}$ at $s = 3\times10^{-2}$ undershoots the ground truth for almost all of the loading path, overshooting only at the very end. 

\begin{table}[H]
  \centering
  \caption{Recovery of the initial porosity $f_0$ and the conductivity law, assuming a 
  Bruggeman-percolation (Eq. \eqref{eq:bruggeman_percolation}) constitutive model against a power-law truth at $m = 80$, recovered for $(f_{\mathrm{p}}, t)=(1,80) $. The fit with the lowest $NRMSE$ is reported per case.}
  \label{tab:exp7_recovery}
  \begin{tabular}{cccccccc}
    \hline
    $f_0$ & $s$ & $\Tilde{f}_0$ &
    $\log_{10}\dfrac{\Tilde{f}_0}{f_0}$ &
    $\Tilde{f}_{\mathrm{p}}$ & $\Tilde{t}$ & $NRMSE$ & $d_{\seff}$ \\
    \hline
    $10^{-4}$ & $3\times10^{-2}$ & $1.8\times10^{-4}$ & $+0.25$ & $0.169$ & $12.00$ & $0.038$ & $0.608$ \\
     & $10^{-1}$ & $3.0\times10^{-4}$ & $+0.47$ & $0.117$ & $7.69$ & $0.099$ & $0.864$ \\
     & $2\times10^{-1}$ & $2.7\times10^{-3}$ & $+1.43$ & $0.095$ & $5.31$ & $0.177$ & $0.934$ \\
    \hline
    $10^{-3}$ & $3\times10^{-2}$ & $2.3\times10^{-3}$ & $+0.35$ & $0.106$ & $6.43$ & $0.055$ & $0.900$ \\
     & $10^{-1}$ & $1.8\times10^{-3}$ & $+0.25$ & $0.099$ & $5.94$ & $0.091$ & $0.956$ \\
     & $2\times10^{-1}$ & $2.8\times10^{-3}$ & $+0.45$ & $0.108$ & $6.37$ & $0.184$ & $0.860$ \\
    \hline
    $10^{-2}$ & $3\times10^{-2}$ & $1.4\times10^{-2}$ & $+0.15$ & $0.147$ & $8.50$ & $0.048$ & $0.781$ \\
     & $10^{-1}$ & $1.5\times10^{-2}$ & $+0.17$ & $0.143$ & $8.10$ & $0.104$ & $0.886$ \\
     & $2\times10^{-1}$ & $1.9\times10^{-2}$ & $+0.28$ & $0.110$ & $4.83$ & $0.183$ & $2.289$ \\
    \hline
    $3\times10^{-2}$ & $3\times10^{-2}$ & $3.3\times10^{-2}$ & $+0.04$ & $0.115$ & $5.31$ & $0.352$ & $1.948$ \\
     & $10^{-1}$ & $2.9\times10^{-2}$ & $-0.01$ & $0.168$ & $10.62$ & $0.230$ & $0.925$ \\
     & $2\times10^{-1}$ & $3.7\times10^{-2}$ & $+0.09$ & $0.172$ & $9.08$ & $0.240$ & $1.940$ \\
    \hline
  \end{tabular}
\end{table}

\begin{figure}[H]
  \centering
  \begin{subfigure}{0.48\linewidth}
    \centering
    \includegraphics[width=\linewidth]{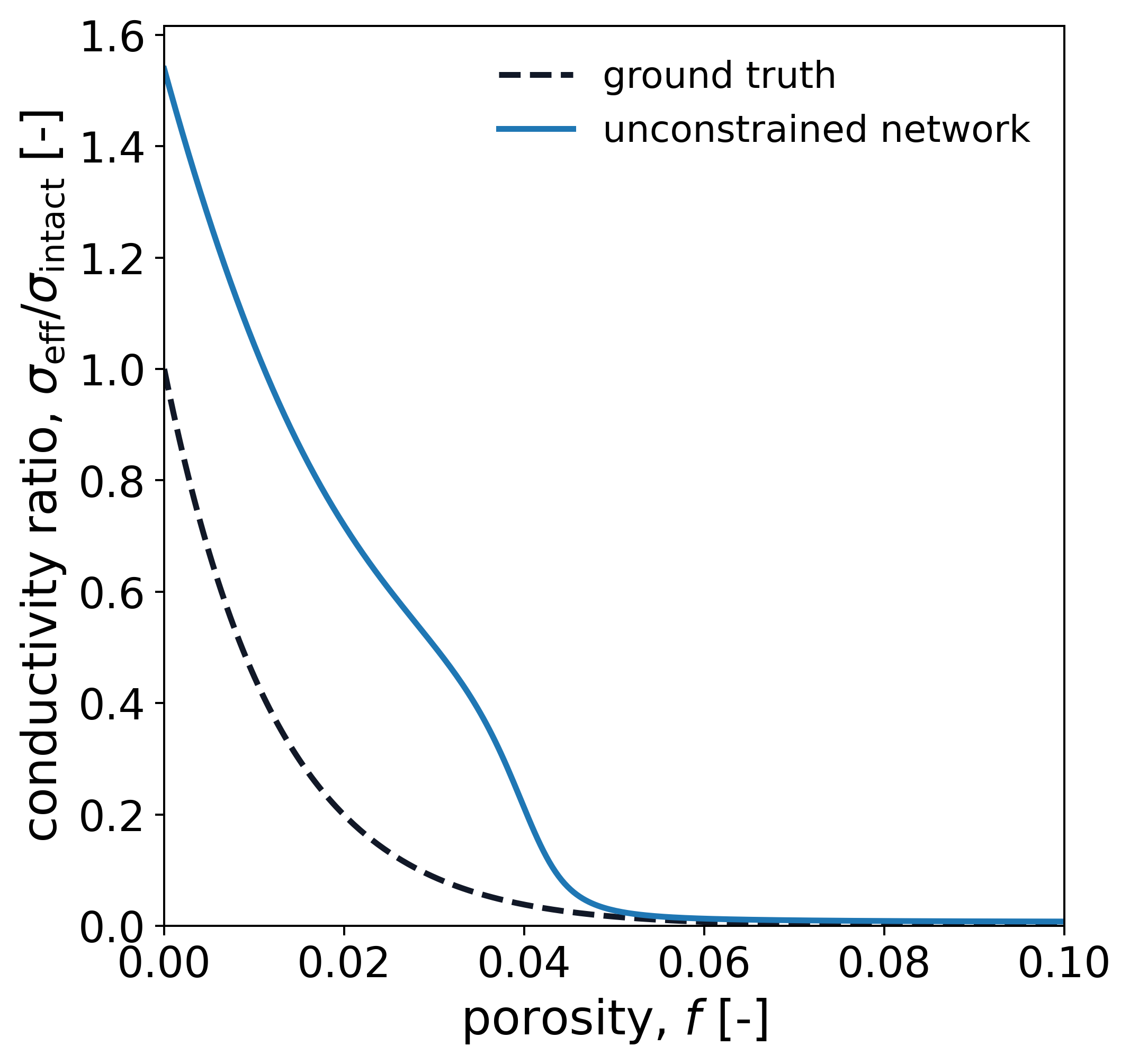}
    \caption{}
    \label{fig:exp7_mlp_law}
  \end{subfigure}
  \hfill
  \begin{subfigure}{0.48\linewidth}
    \centering
    \includegraphics[width=\linewidth]{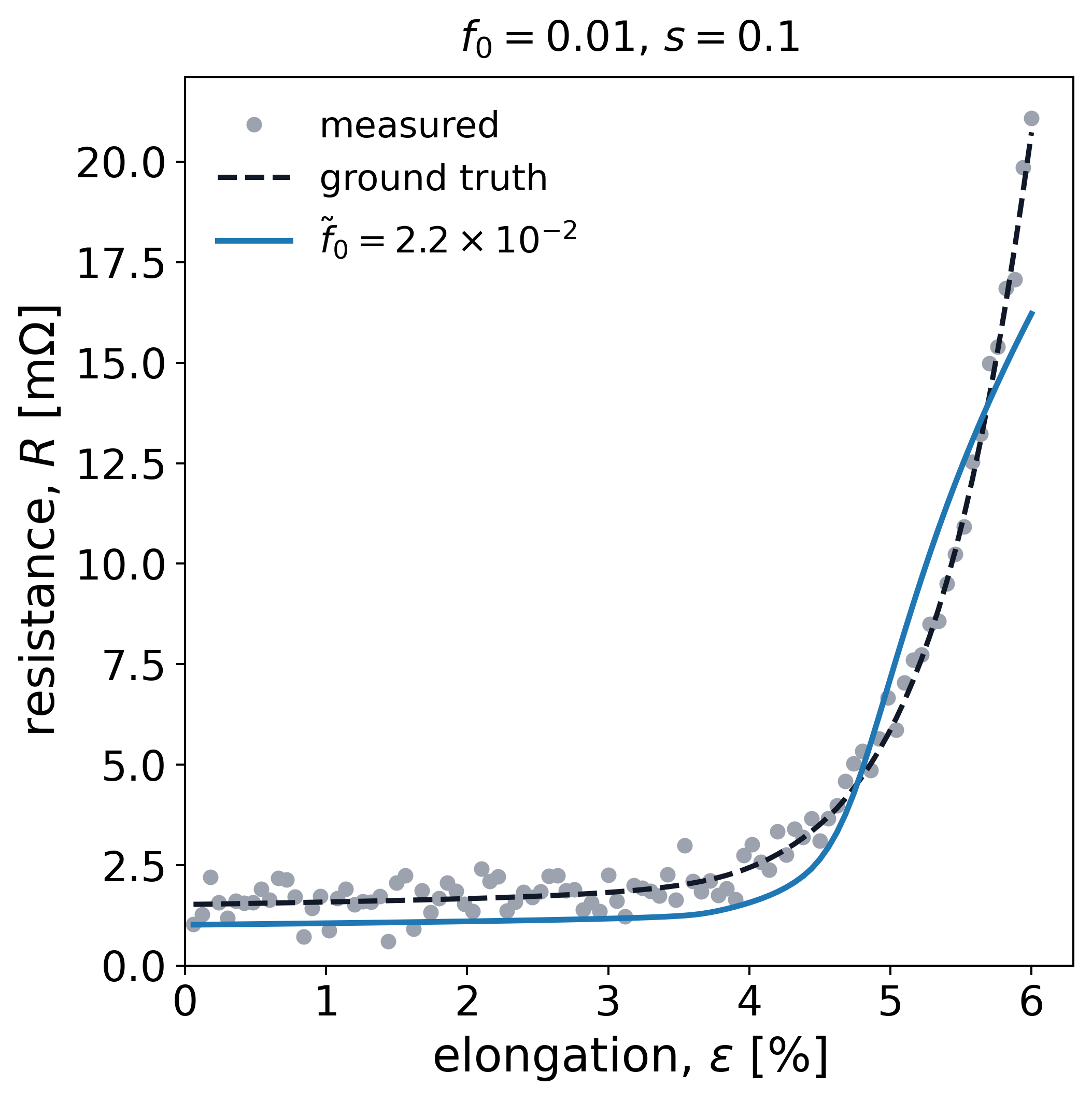}
    \caption{}
    \label{fig:exp7_mlp_resistance}
  \end{subfigure}
  \caption{Fitting initial porosity and conductivity law: The unconstrained network at its lowest $NRMSE$ of $0.29$, reached at $f_0 = 10^{-2}$ and $s = 10^{-1}$: (a) The recovered law against the power-law truth; (b) the resistance curve it predicts against its data and the truth.}
  \label{fig:exp7_mlp}
\end{figure}

Additionally, we report the results for the unconstrained neural network fitting in Table \ref{tab:exp7_mlp}, where not all combinations effectively converged. The agreement is overall poor, with the best case reaching $NRMSE = 0.29$ (Figure \ref{fig:exp7_mlp}) and the remaining ones lying between $0.64$ and $1.42$, an order of magnitude above what the Bruggeman-percolation formulation returns on the same targets. The porosity is not recovered either: It is driven onto the lower bound of $10^{-5}$ in six of the nine cases, and the case that fits its curve best still places $f_0$ at $2.2$ times the truth. These results should not come as a surprise: Fitting an unconstrained functional form together with the unknown porosity places very few restrictions on the fit, such that nonphysical results can even be recovered. For instance, the best case at $f_0=10^{-2} $ and $s=0.1$ with $NRMSE$=0.29 recovers a law that reaches $\seff/\sigma_{\mathrm{intact}} = 1.55$ at $f = 0$, making the undamaged material more conductive than it is (Figure \ref{fig:exp7_mlp_law}), contradicting the constraints in Eq. \eqref{eq:sigma_constraints}. It overshoots the ground truth until $f \simeq 0.03$, collapsing then near $f \simeq 0.045$, and flattening onto $8\times10^{-3}$, about $16\times$ above the truth at $f = 0.091$. The resistance curve it predicts inherits errors in both low and high porosity regimes: It features a plateau below the data over the whole pre-localization range, and the rise displays the wrong slope (Figure \ref{fig:exp7_mlp_resistance}).
With the porosity fixed, the same architecture fits its data to the noise level yet stays at $d_{\seff} = 3.97$--$6.95$ (Table \ref{tab:exp3_candidates}); with the porosity released, it also misses the curve, and $d_{\seff}$ rises up to two orders of magnitude, to $8.9$--$422.1$ (Table \ref{tab:exp7_mlp}). Ultimately, these results show that an unconstrained network cannot identify the conductivity decay together with the initial porosity: Knowing $f_0$ lets it reproduce the resistance curve, but even then it does not recover the law.

\begin{table}[H]
  \centering
  \caption{Fitting initial porosity and the conductivity law with the unconstrained network of Section \ref{sec:exp3} in place of an analytical form, over the $n$ fits of each case that completed of the $30$ attempted. The fit with the lowest $NRMSE$ is reported per case.}
  \label{tab:exp7_mlp}
  \begin{tabular}{cccccc}
    \hline
    $f_0$ & $s$ & $n$ & $\Tilde{f}_0$ &
    $NRMSE$ & $d_{\seff}$ \\
    \hline
    $10^{-4}$ & $3\times10^{-2}$ & $5$ & $3.5\times10^{-3}$ & $0.636$ & $8.9$ \\
     & $10^{-1}$ & $3$ & $1.0\times10^{-5}$ & $0.922$ & $280.2$ \\
     & $2\times10^{-1}$ & $16$ & $1.0\times10^{-5}$ & $0.873$ & $284.6$ \\
    \hline
    $10^{-3}$ & $3\times10^{-2}$ & $15$ & $1.0\times10^{-5}$ & $0.885$ & $99.6$ \\
     & $2\times10^{-1}$ & $2$ & $1.0\times10^{-5}$ & $0.811$ & $27.0$ \\
    \hline
    $10^{-2}$ & $3\times10^{-2}$ & $1$ & $1.5\times10^{-3}$ & $1.065$ & $304.9$ \\
     & $10^{-1}$ & $3$ & $2.2\times10^{-2}$ & $0.289$ & $15.0$ \\
     & $2\times10^{-1}$ & $1$ & $1.0\times10^{-5}$ & $1.035$ & $184.0$ \\
    \hline
    $3\times10^{-2}$ & $2\times10^{-1}$ & $3$ & $1.0\times10^{-5}$ & $1.417$ & $422.1$ \\
    \hline
  \end{tabular}
\end{table}

\begin{figure}[H]
  \centering
  \begin{subfigure}{0.48\linewidth}
    \centering
    \includegraphics[width=\linewidth]{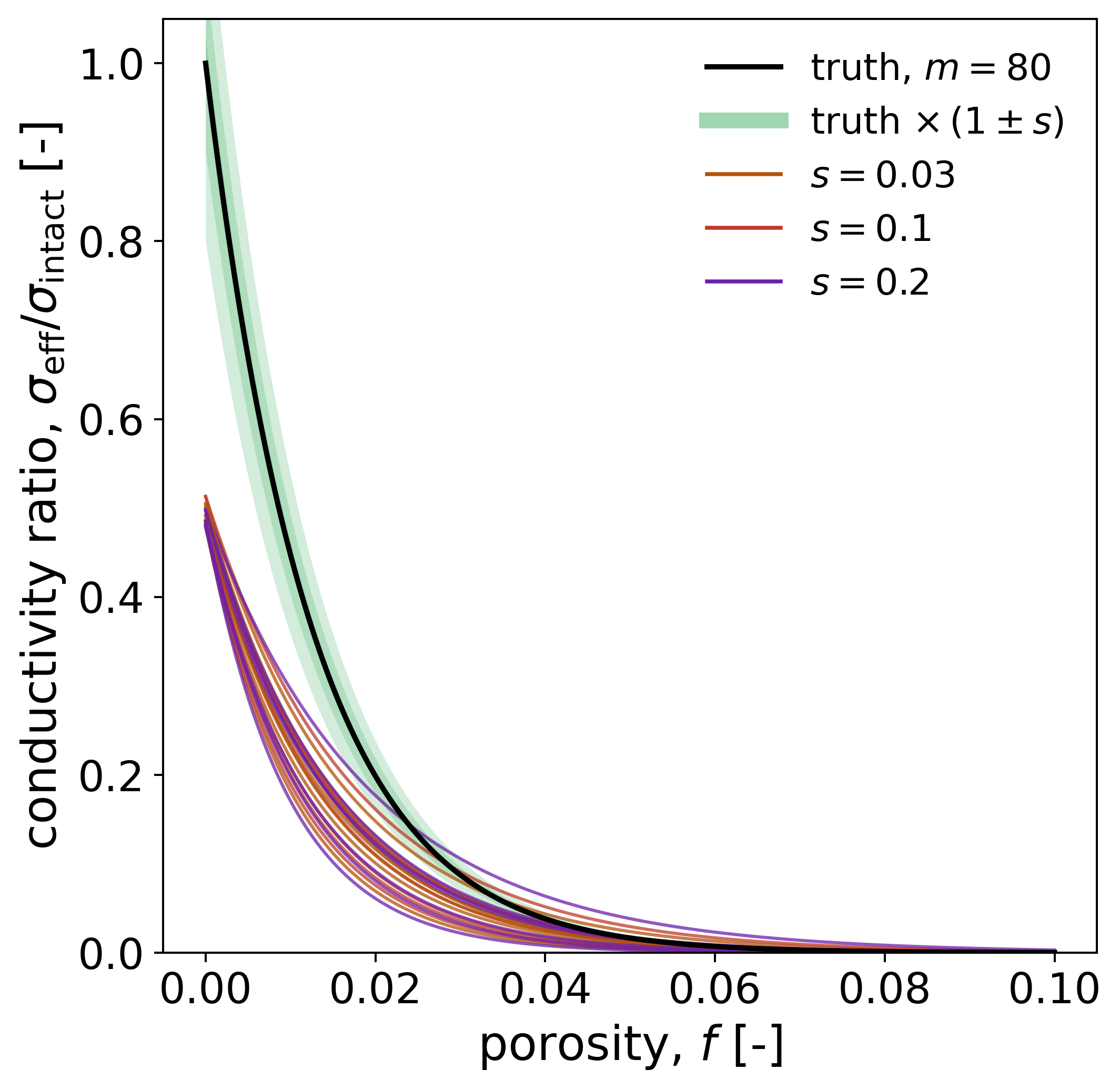}
    \caption{}
    \label{fig:exp7_mono_band}
  \end{subfigure}
  \hfill
  \begin{subfigure}{0.48\linewidth}
    \centering
    \includegraphics[width=\linewidth]{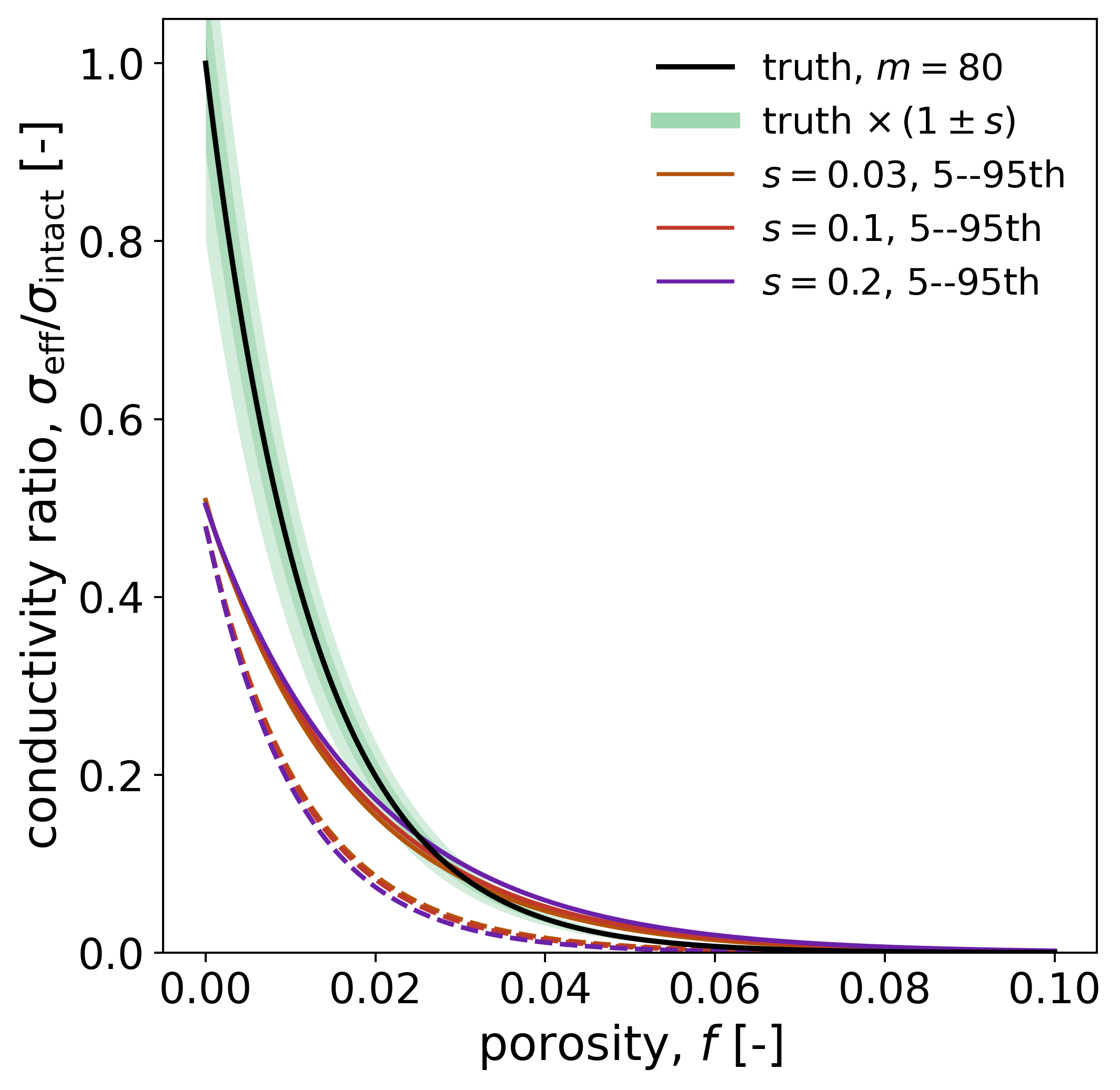}
    \caption{}
    \label{fig:exp7_mono_quantiles}
  \end{subfigure}
  \caption{Fitting the porosity and the constitutive model (Section \ref{sec:exp7}), the monotonicity-enforcing network, drawn for the fits that recover the porosity within a factor of $1.5$: (a) the three lowest-residual such fits of every case, coloured by noise level, against the power-law truth and the corridor $\left(1 \pm s\right)$ the measurement noise leaves around it; (b) the pointwise $5$th and $95$th percentiles of the same fits at each noise level, dashed and solid, respectively.}
  \label{fig:exp7_monotone}
\end{figure}

Constraining the network restores the measurable curve but not the porosity. Table \ref{tab:exp7_monotone} reports the recovery with the monotonicity-enforcing network of Section \ref{sec:exp3} in place of the unconstrained one. For $f_0 \ge 10^{-2}$, the reported fit now reaches the noise of its data at every level, where the unconstrained network never came closer than $NRMSE = 0.29$. At $f_0 \le 10^{-3}$, however, the residual stops at $0.36$--$0.46$ regardless of the noise, and the porosity is driven onto the lower bound of $10^{-5}$. Overall, the recovered laws are far better behaved than the unconstrained ones, with $d_{\seff}$ between $0.48$ and $2.5$ against factors of up to $420$. Yet, every reported law settles at $\seff/\sigma_{\mathrm{intact}} \approx 0.5$ at $f = 0$, 
only crossing the truth when the notch drives the porosity further (Figure \ref{fig:exp7_monotone}), leaving its level at zero porosity unidentified. 
Monotonicity therefore removes the nonphysical excursions of the unconstrained network, but it does not, by itself break, the $(f_0, \seff)$ equivalence class the scalar observable leaves open. 

\begin{table}[H]
  \centering
  \caption{Fitting initial porosity and conductivity law with the monotonicity-enforcing network
  of Section \ref{sec:exp3} in place of the analytical form, over the
  $n$ completed runs of each case. The fit with the lowest $NRMSE$ is
  reported per case.}
  \label{tab:exp7_monotone}
  \begin{tabular}{cccccc}
    \hline
    $f_0$ & $s$ & $n$ & $\Tilde{f}_0$ & $NRMSE$ & $d_{\seff}$  \\
    \hline
    $10^{-4}$ & $3\times10^{-2}$ & $30$ & $1.0\times10^{-5}$ & $0.397$ & $0.48$ \\
     & $10^{-1}$ & $30$ & $1.0\times10^{-5}$ & $0.458$ & $2.55$ \\
     & $2\times10^{-1}$ & $30$ & $1.0\times10^{-5}$ & $0.430$ & $2.04$ \\
    \hline
    $10^{-3}$ & $3\times10^{-2}$ & $30$ & $1.0\times10^{-5}$ & $0.363$ & $1.09$ \\
     & $10^{-1}$ & $30$ & $1.0\times10^{-5}$ & $0.372$ & $1.25$ \\
     & $2\times10^{-1}$ & $30$ & $1.0\times10^{-5}$ & $0.365$ & $1.46$ \\
    \hline
    $10^{-2}$ & $3\times10^{-2}$ & $26$ & $2.2\times10^{-3}$ & $0.039$ & $0.66$ \\
     & $10^{-1}$ & $26$ & $1.0\times10^{-5}$ & $0.098$ & $0.79$ \\
     & $2\times10^{-1}$ & $25$ & $1.0\times10^{-5}$ & $0.204$ & $0.79$ \\
    \hline
    $3\times10^{-2}$ & $3\times10^{-2}$ & $16$ & $1.7\times10^{-2}$ & $0.042$ & $0.84$ \\
     & $10^{-1}$ & $19$ & $1.5\times10^{-2}$ & $0.106$ & $0.92$ \\
     & $2\times10^{-1}$ & $16$ & $2.0\times10^{-2}$ & $0.201$ & $0.80$ \\
    \hline
  \end{tabular}
\end{table}

\subsection{Homogenizing heterogeneous porosity fields (Section \ref{sec:exp8})}
\label{app:exp8}
\paragraph{\textbf{Settings}}

The law is held at its truth, so the porosity is the only free parameter and the residual quantifies the error involved in describing a heterogeneous coupon with a single number.

\begin{table}[H]
  \centering
  \caption{Section \ref{sec:exp8}: Homogenizing heterogeneous porosity fields.}
  \label{tab:cfg_exp8}
  \begin{tabular}{ll}
    \hline
    specimen & NT6, $25$ increments to $6\%$ elongation \\
    coupons & $28$ members, per-element porosity drawn from an exponential \\
    & distribution with rate parameter $1/(8\times10^{-3})$ \\
    law & power law held at $m = 80$ \\
    data & $s \in \{3\times10^{-2}, 10^{-1}\}$ \\
    unknown & $\tilde{f}_0^{\mathrm{eff}}$, one per coupon \\
    forward & coupled; two mechanical paths per epoch \\
    optimizer & Adam, logarithmic coordinates, no gradient clip \\
    epoch budget & $40$, minimum $10$ \\
    learning rate & $10^{-1} \to 10^{-3}$ \\
    starts & $10$ per curve, log-uniform on $[2\times10^{-3}, 3\times10^{-2}]$ \\
    bounds & $\tilde{f}_0^{\mathrm{eff}} \in [10^{-4}, 4\times10^{-2}]$ \\
    \hline
  \end{tabular}
\end{table}

\begin{figure}[H]
  \centering
  \begin{subfigure}{0.48\linewidth}
    \centering
    \includegraphics[width=\linewidth]{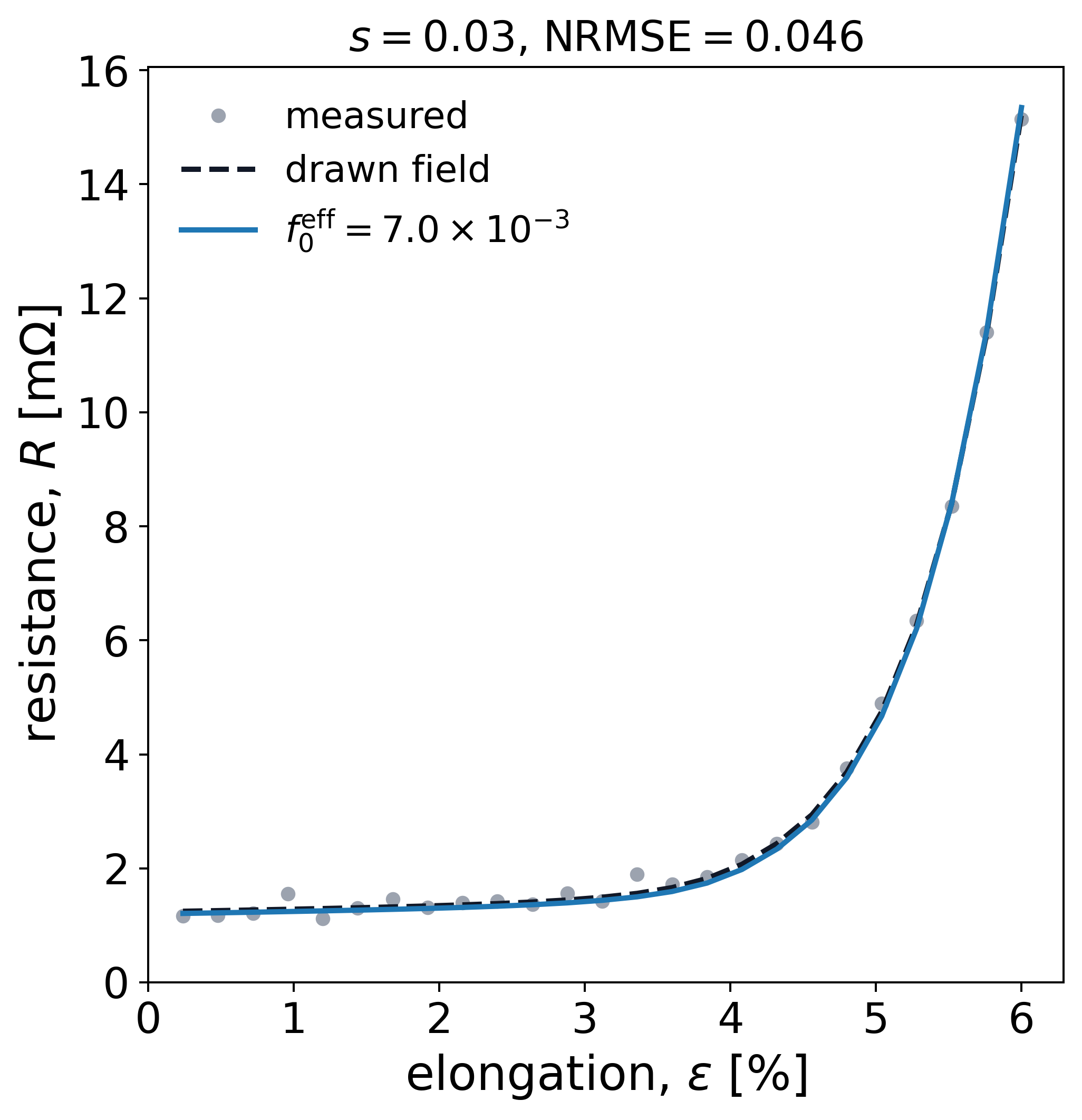}
    \caption{}
    \label{fig:exp8_curve_p05}
  \end{subfigure}
  \hfill
  \begin{subfigure}{0.48\linewidth}
    \centering
    \includegraphics[width=\linewidth]{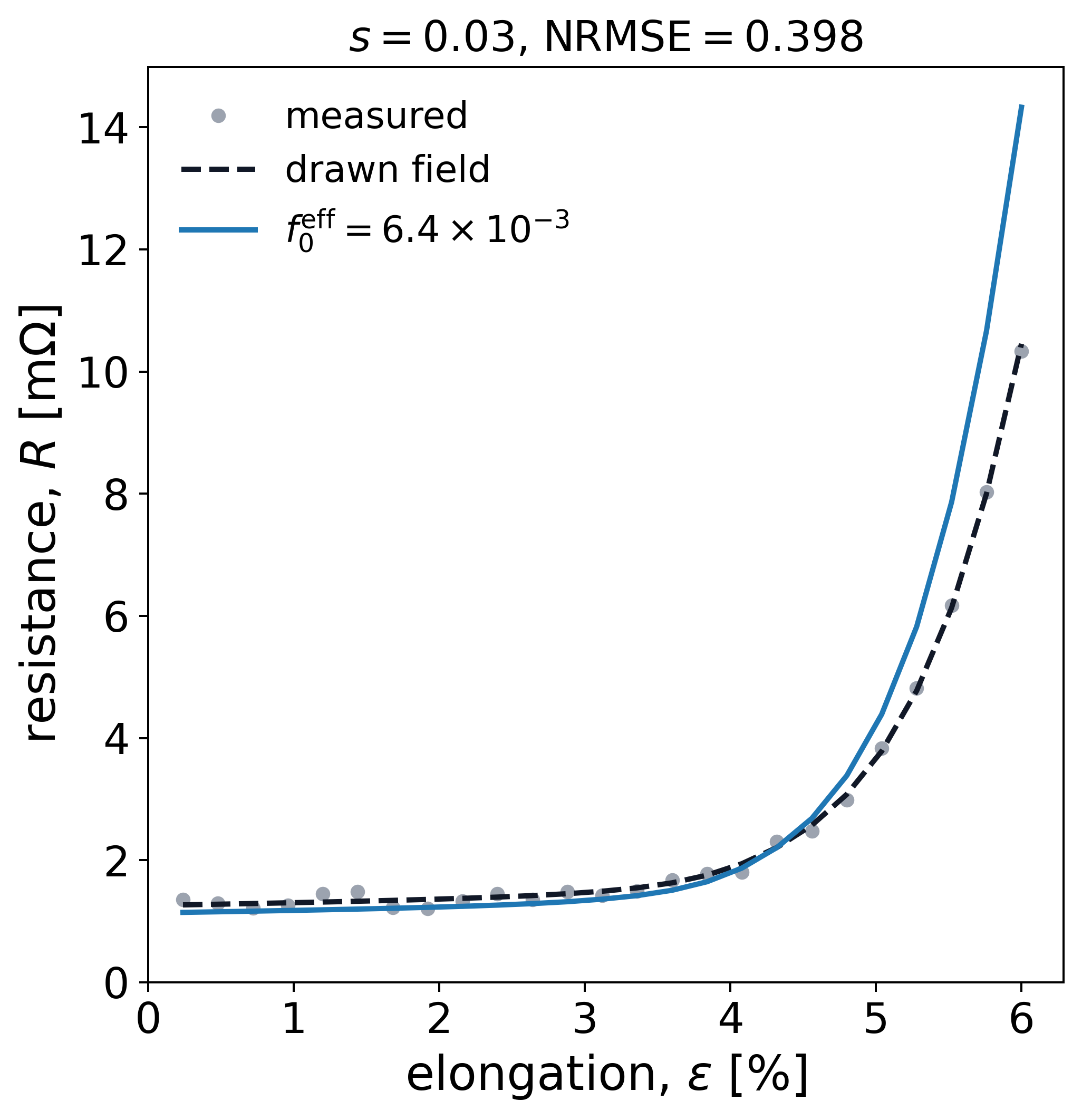}
    \caption{}
    \label{fig:exp8_curve_p95}
  \end{subfigure}
  \caption{Porosity determination: The resistance curve predicted by the uniform surrogate against the data it was fitted to and against the curve the drawn field generates, at (a) the $5$th and (b) the $95$th percentile of the reported $NRMSE$, both at $s = 3\times10^{-2}$.}
  \label{fig:exp8_curves}
\end{figure}

\subsection{Transferring results across geometries (Section \ref{sec:exp9})}
\label{app:exp9}
\paragraph{\textbf{Settings}}

The prediction on a held-out specimen is evaluated against that specimen's noiseless curve, so the transfer error carries no contribution from the noise of the fitted curve.

\begin{table}[H]
  \centering
  \caption{Section \ref{sec:exp9}: Transfer across geometries.}
  \label{tab:cfg_exp9}
  \begin{tabular}{ll}
    \hline
    specimens & UT to $10\%$, NT20 to $8\%$, NT6 to $6\%$ elongation \\
    increments & $25$ on UT and NT20, $100$ on NT6 \\
    truth & power law at $m = 80$ \\
    fitted sets & UT alone; UT and NT20 jointly \\
    data & $s \in \{3\times10^{-2}, 10^{-1}\}$ on the fitted curves \\
    law & monotonicity-enforcing network of Section~\ref{sec:exp3}, defined over $f \in [0,\, 0.15]$ \\
    unknown &  network weights \\
    optimizer & Adam \\
    epoch budget & $12000$, minimum $25$ \\
    learning rate & $5\times10^{-3} \to 5\times10^{-5}$ \\
    starts & $15$ per case, one weight initialization each \\
    bounds & none \\
    \hline
  \end{tabular}
\end{table}

\begin{figure}[H]
  \centering
  \begin{subfigure}{0.48\linewidth}
    \centering
    \includegraphics[width=\linewidth]{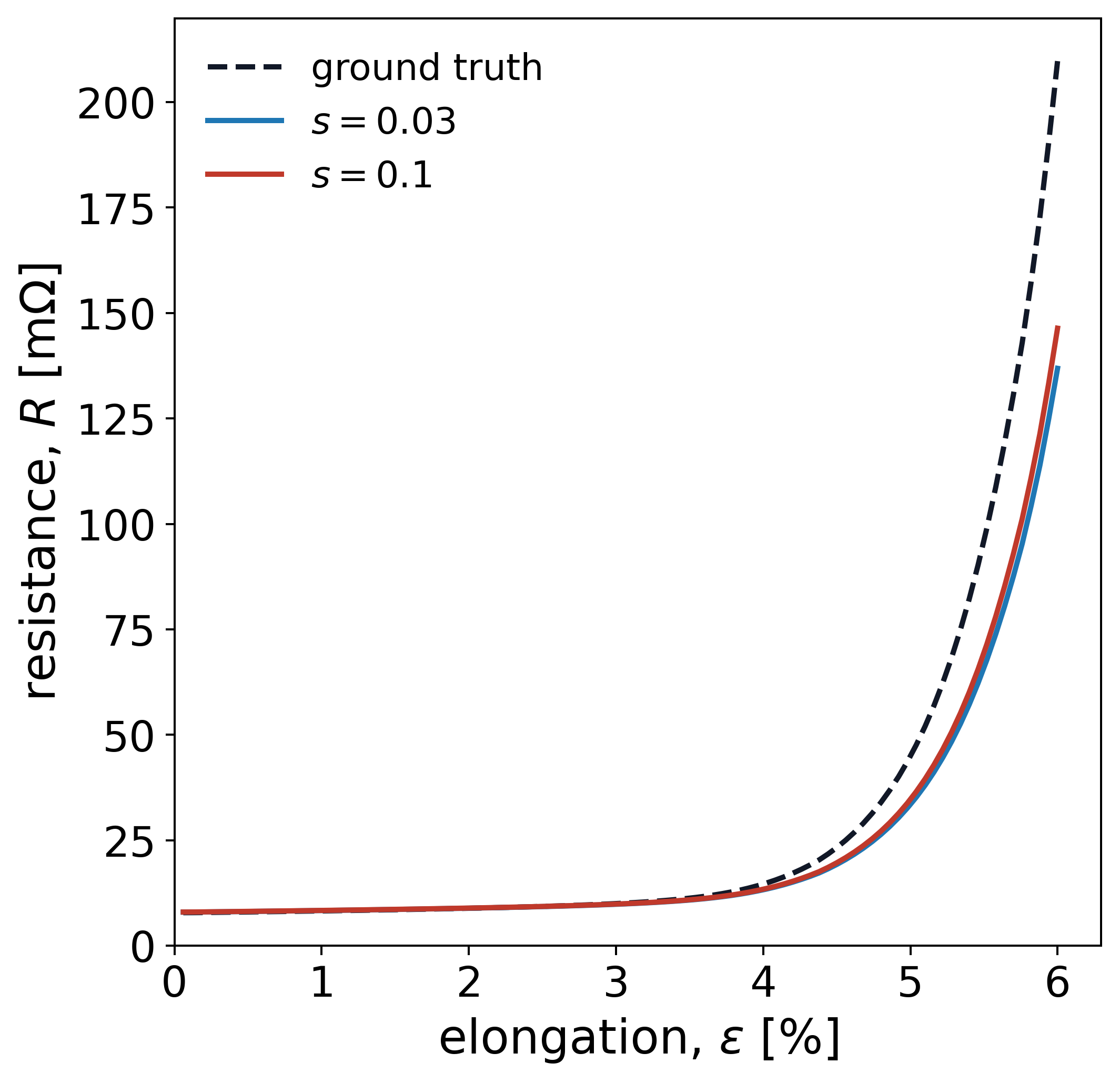}
    \caption{}
    \label{fig:exp9_curve_9a}
  \end{subfigure}
  \hfill
  \begin{subfigure}{0.48\linewidth}
    \centering
    \includegraphics[width=\linewidth]{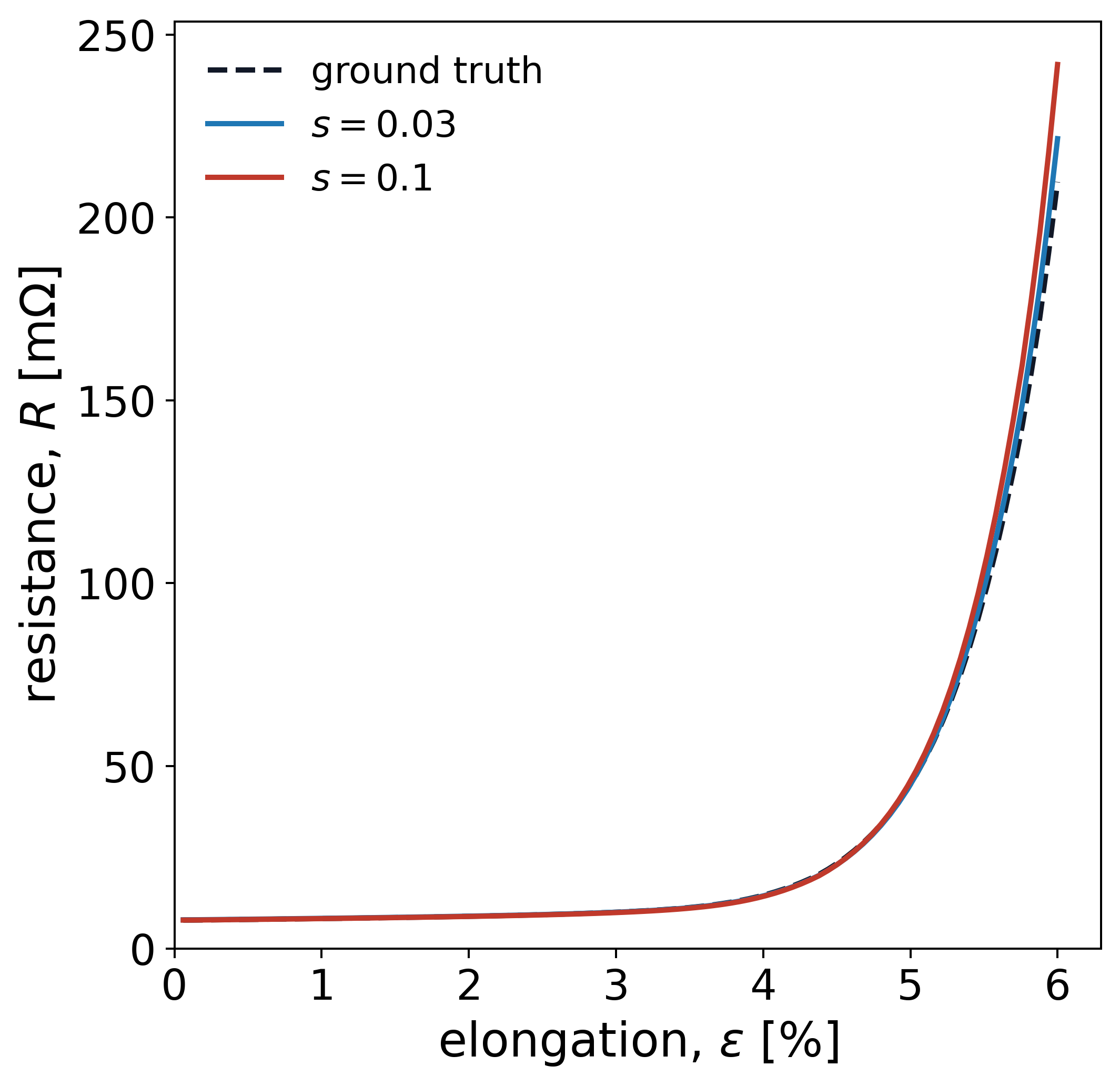}
    \caption{}
    \label{fig:exp9_curve_9b}
  \end{subfigure}
  \\[0.6em]
  \begin{subfigure}{0.48\linewidth}
    \centering
    \includegraphics[width=\linewidth]{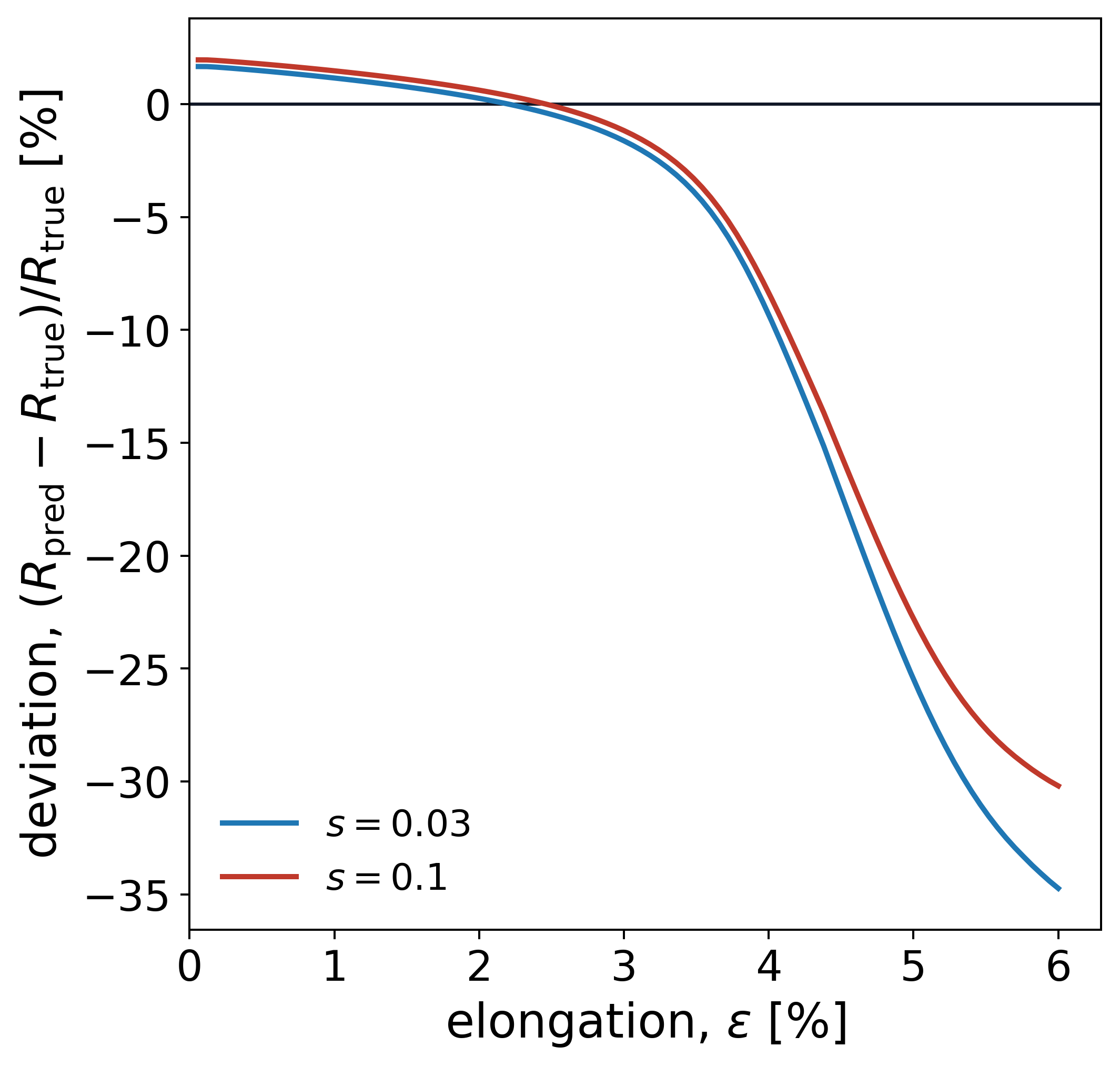}
    \caption{}
    \label{fig:exp9_error_9a}
  \end{subfigure}
  \hfill
  \begin{subfigure}{0.48\linewidth}
    \centering
    \includegraphics[width=\linewidth]{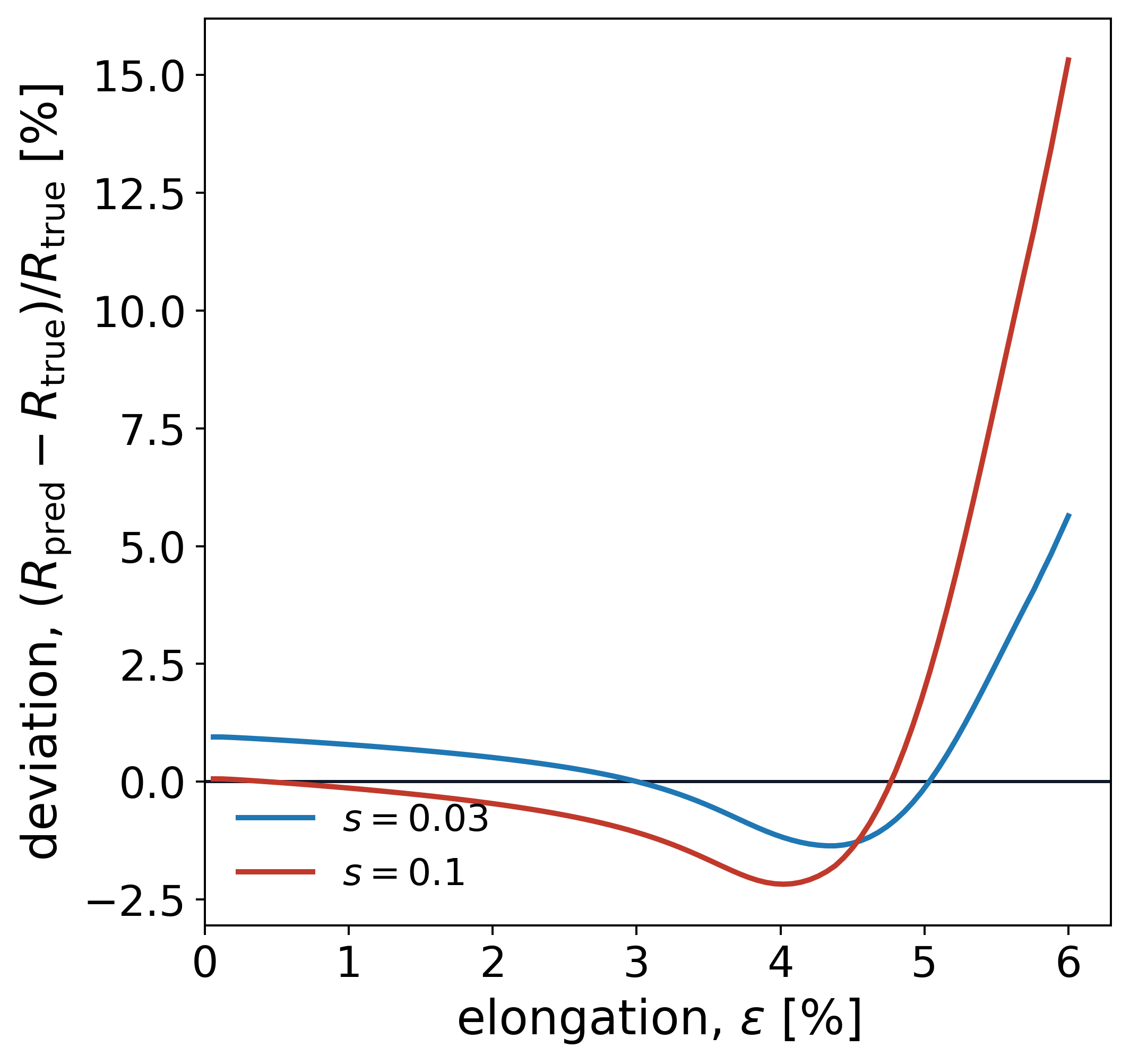}
    \caption{}
    \label{fig:exp9_error_9b}
  \end{subfigure}
  \caption{Transfer across geometries (Section \ref{sec:exp9}): the resistance curves predicted on the held-out NT6 specimen, against its noiseless curve, (a) fitted on the UT specimen alone and (b) fitted on the UT and NT20 specimens, at both noise levels; (c) and (d) the pointwise relative error of the same predictions.}
  \label{fig:exp9_curves}
\end{figure}

\paragraph{\textbf{Supplementary results}}
The resistance curves predicted on the held-out specimen are shown in Figure \ref{fig:exp9_curves}.

\section{Linearised uncertainty of a single-coefficient fit}
\label{app:linearised_uncertainty}

Repeating an identification over many noise realizations measures
the spread of the estimate directly, but on measured data only few
curves exist. This appendix derives the first-order estimate of that
spread from a single converged fit, quoted as
Eq. \eqref{eq:linearised_sigma} of Section \ref{sec:exp5} and
tested against the ensemble there.

Consider a resistance curve discretized into $N$ timesteps. At the
$k$th timestep, noise of standard deviation $s\,\bar{R}$ is added,
and the fitted curve responds to a change in the exponent with
sensitivity $\partial R_k / \partial m$, which automatic
differentiation returns at the converged fit. At the recovered $\Tilde{m}$,
Eq. \eqref{eq:femu_objective} is stationary:
\begin{equation}
  \sum_{k=1}^{N} (R_k(\Tilde{m}) - R_k^{\mathrm{exp}}) \, \frac{\partial R_k}{\partial m} = 0 .
  \label{eq:stationarity}
\end{equation}
If we perturb the target data with noise $\varepsilon_k$, the best
fit moves with it, and stationarity must still hold at the shifted
minimizer $\Tilde{m} + \delta m$:
\begin{equation}
  \sum_{k=1}^{N}
  \left( R_k(\Tilde{m} + \delta m) - R_k^{\mathrm{exp}}
  - \varepsilon_k \right)
  \frac{\partial R_k}{\partial m}
  \bigg\rvert_{\Tilde{m} + \delta m} = 0 .
  \label{eq:stationarity_perturbed}
\end{equation}
Expanding both factors about the unperturbed fit,
\begin{align}
    R_k(\Tilde{m} + \delta m) = R_k(\Tilde{m}) + \frac{\partial R_k}{\partial m}\bigg\rvert_{\Tilde{m}} \, \delta m + O(\delta m^2)\\
    \frac{\partial R_k }{ \partial m} \bigg\rvert_{\Tilde{m} + \delta m} = \frac{\partial R_k}{\partial m}\bigg\rvert_{\Tilde{m} } + \frac{\partial^2 R_k}{\partial m^2} \bigg\rvert_{\Tilde{m} } \, \delta m
+ O(\delta m^2),
\end{align}
and retaining the terms of first order in $\delta m$ and $\varepsilon_k$, we obtain
%
\begin{equation}
  \sum_{k=1}^{N} \left( \frac{\partial R_k}{\partial m}\right) ^{2}\delta m 
  +  (R_k - R_k^{\mathrm{exp}}) \left( \frac{\partial^2 R_k}{\partial m^2}\delta m + \frac{\partial R_k}{\partial m}\right)
  - \varepsilon_k \,  \frac{\partial R_k}{\partial m} = 0
  \label{eq:first_order_full}
\end{equation}
with all terms evaluated at $\Tilde{m}$, which holds for the remainder of this section.
The term containing the residual $(R_k - R_k^{\mathrm{exp}})$ is negligible against the first: The residual is of the order of the noise itself and is zero-mean, causing that term to vanish. Dropping it leaves
\begin{equation}
  \delta m \left\lVert \frac{\partial R }{ \partial m }\right\rVert^{2}
  = \sum_{k=1}^{N} \varepsilon_k \frac{\partial R_k}{\partial m} , \text{ where}
  \qquad
  \left\lVert \frac{\partial R }{ \partial m } \right\rVert
  = \left[ \sum_{k=1}^{N}
  \left( \frac{\partial R_k}{\partial m} \right)^{2}
  \right]^{1/2} .
  \label{eq:first_order_shift}
\end{equation}
Solving for the perturbation produced by one noise realization, we arrive at
\begin{equation}
  \delta m = \frac{1}
  {\left\lVert \partial R / \partial m \right\rVert^{2}}
  \sum_{k=1}^{N} \varepsilon_k \, \frac{\partial R_k}{\partial m} ,
  \label{eq:shift_explicit}
\end{equation}
which shows $\delta m$ to be a weighted sum of the $N$ noise contributions, each weighted by the sensitivity of its own time step. At this point, it must be noted that every $\varepsilon_k$ has zero mean, so $\delta m$ has zero
mean as well, i.e., the noise only scatters the recovered exponent about the truth. The variance of the resulting distribution follows from the independence of the noise realizations as
\begin{equation}
  \mathrm{Var}(\delta m)
  = \frac{1}{\left\lVert \partial R / \partial m
    \right\rVert^{4}}
  \sum_{k=1}^{N} \left(\frac{\partial R_k}{\partial m}\right)^{2}\,\mathrm{Var}(\varepsilon_k)
  = \frac{\left( s\,\bar{R} \right)^{2}
    \left\lVert \partial R / \partial m \right\rVert^{2}}
  {\left\lVert \partial R / \partial m \right\rVert^{4}}
  = \frac{\left( s\,\bar{R} \right)^{2}}
  {\left\lVert \partial R / \partial m \right\rVert^{2}} ,
  \label{eq:variance_shift}
\end{equation}
giving us the standard deviation of the recovered exponent as
\begin{equation}
  \delta_m = \frac{s\,\bar{R}}
  {\left\lVert \partial R / \partial m \right\rVert} .
  \label{eq:linearised_sigma_appendix}
\end{equation}

This estimate carries the assumptions of its derivation: The noise is independent between time steps and of one variance throughout (homoscedasticity); only terms of first order in $\delta m$ and $\varepsilon_k$ are retained; the residual term is bias-free, and the fit is at an interior minimum rather than on a parameter bound.

\section{Geometry of the IST coupon}
\label{app:coupon_geometry}

This appendix collects the geometry of the reference coupon simulated in Section \ref{sec:application}. All lengths are given in micrometers.

\begin{figure}[H]
  \centering
  \begin{subfigure}[t]{\linewidth}
    \centering
    \includegraphics[width=\linewidth]{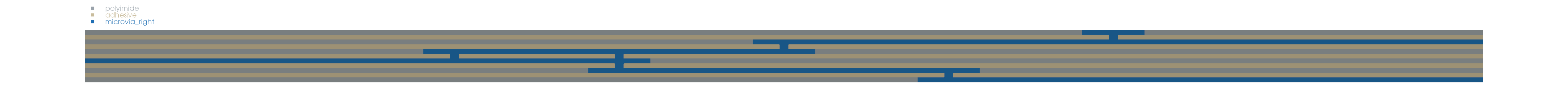}
    \caption{}
    \label{fig:coupon_side_all}
  \end{subfigure}
  \\[0.6em]
  \begin{subfigure}[t]{\linewidth}
    \centering
    \includegraphics[width=\linewidth]{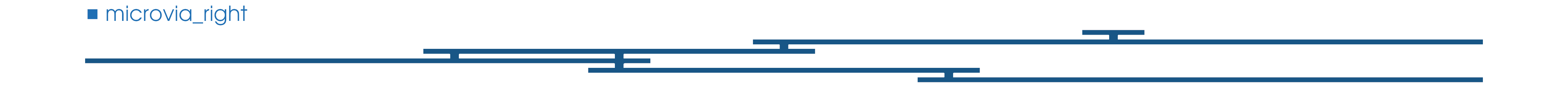}
    \caption{}
    \label{fig:coupon_side_copper}
  \end{subfigure}
  \caption{Section through the axis of a microvia column, over the full coupon length: (a) all material sections, with the polyimide and adhesive layers between the copper planes; (b) the copper alone, showing the staggered conducting path formed by the microvias and their half-connectors.}
  \label{fig:coupon_side}
\end{figure}

The coupon is a plate of $5600 \times 1130 \times 210\,\mu$m built from five polyimide--adhesive layer pairs separating six copper planes. Two heating lines run along its edges and two columns of five staggered microvias each connect consecutive copper planes, joined by half-connectors into one conducting path per column. Fig. \ref{fig:coupon_side} shows a cut through the axis of a microvia column, with and without the dielectric layers: The conducting path steps down one layer at each microvia, so that a single chain spans the whole stack.

\begin{figure}[H]
  \centering
  \begin{subfigure}[t]{0.52\linewidth}
    \centering
    \includegraphics[width=\linewidth]{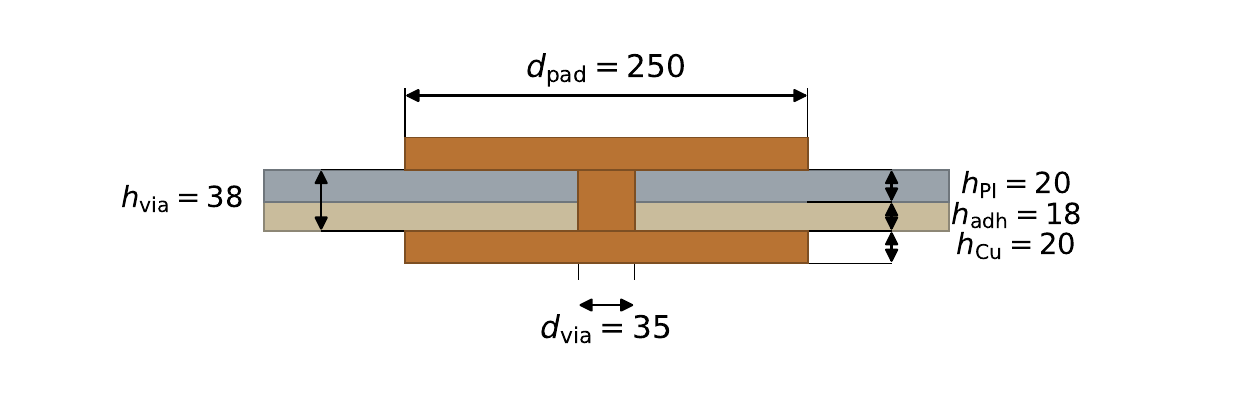}
    \caption{}
    \label{fig:microvia_dims}
  \end{subfigure}
  \hfill
  \begin{subfigure}[t]{0.44\linewidth}
    \centering
    \includegraphics[width=\linewidth]{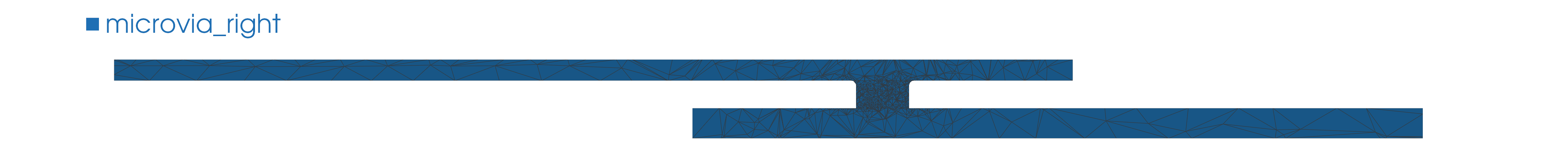}
    \caption{}
    \label{fig:microvia_mesh}
  \end{subfigure}
  \caption{Single microvia unit: (a) nominal dimensions of the barrel, the capture pads and the surrounding layers, in $\mu$m; (b) the discretization of the same region, sectioned through the via axis.}
  \label{fig:microvia_geometry}
\end{figure}

Figure \ref{fig:microvia_geometry} gives the dimensions of a single microvia unit and the corresponding discretization. A capture pad of diameter $250\,\mu$m sits on each of the two copper planes the via connects, and the plated barrel of diameter $35\,\mu$m crosses the $20\,\mu$m polyimide and $18\,\mu$m adhesive layers between them. The copper planes are $20\,\mu$m thick. The mesh is refined towards the barrel, where the current density and the plastic strain concentrate.

\section*{Funding}
This work was supported by the Swiss Innovation Agency \textit{Innosuisse} [project number 105.293 IP-ENG].

\section*{Author contributions: CRediT}

\textbf{Rui Barreira}: conceptualization, investigation, formal analysis, methodology, software, validation, visualization, writing – original draft, writing – review and editing. \textbf{Nils Koltzenburg}: writing – review and editing. \textbf{Selcuk Mentese}: funding acquisition, resources. \textbf{Robin Wieland}: data curation. \textbf{Uwe Kramer}: data curation. \textbf{Aathuran Rajeswaran}: data curation.  \textbf{Bekim Berisha}: methodology, supervision, funding acquisition, resources. 

\section*{Acknowledgements}

The authors are thankful to Mr. Raphael Pérot for the fruitful discussions. The authors also thank the AIMM lab for the use of their experimental facilities.

\section*{Declaration of generative AI and AI-assisted technologies in the manuscript preparation process}
During the preparation of this work the authors used the Claude Opus 5.5 model in order to draft select paragraphs. After using this tool, the authors reviewed and edited the content as needed and take full responsibility for the content of the published article.

\bibliographystyle{elsarticle-harv}
\bibliography{cas-refs}

\end{document}